%% file: 0.1_main.tex
\documentclass[11pt]{amsart}

\usepackage{graphicx}
\usepackage{overpic} 

\usepackage{tikz}
\usetikzlibrary {arrows.meta}
\usetikzlibrary{decorations.markings}

\usepackage{float} 

\usepackage[utf8]{inputenc}
\usepackage[T1]{fontenc}
\usepackage[main=english, ngerman]{babel}
\usepackage[a4paper, left=2.5cm, right=2.5cm, top=2.5cm, bottom=2.5cm]{geometry}

\usepackage{amsmath}
\usepackage{amsthm}

\usepackage{mdframed} 

\usepackage{extarrows}
\usepackage{amssymb, mathtools}

\usepackage{graphicx}
\graphicspath{{./X pictures/}}

\usepackage{csquotes}
\usepackage[style=alphabetic]{biblatex}
\usepackage{hyperref}

\usepackage[all]{hypcap} 

\usepackage{enumitem}

\newtheorem{lemma}{Lemma}[subsection]
\newtheorem{theorem}[lemma]{Theorem}
\newtheorem{proposition}[lemma]{Proposition}
\newtheorem{corollary}[lemma]{Corollary}

\newtheorem{theoremalpha}{Theorem}

\theoremstyle{definition} 
\newtheorem{definition}[lemma]{Definition}
\newtheorem{remark}[lemma]{Remark}
\newtheorem{example}[lemma]{Example}
\newtheorem{notation}[lemma]{Notation}
\newtheorem{claim}[lemma]{Claim}

\newcommand{\Gp}[2]{
     \left\langle \, #1 \, \middle| \, #2 \, \right\rangle
    }
\newcommand{\mo}{^{-1}} 

\DeclareMathOperator{\St}{St}
\DeclareMathOperator{\supp}{supp}
\DeclareMathOperator{\Sym}{Sym}
\DeclareMathOperator{\Area}{Area}
\DeclareMathOperator{\CLF}{CLF}

\DeclareMathOperator{\CAT}{CAT}
\DeclareMathOperator{\std}{std}
\DeclareMathOperator{\inn}{inn}
\DeclareMathOperator{\out}{out}

\tikzset{
  diagram arrow/.style={
    postaction={decorate},
    decoration={
      markings,
      mark=at position 0.58 with {\arrow{Stealth[length=1.6mm]}}
    }
  }
}

\tikzset{
  diagram arrow long/.style={
    postaction={decorate},
    decoration={
      markings,
      mark=at position 0.5 with {\arrow{Stealth[length=1.6mm]}}
    }
  }
}

\counterwithin*{equation}{lemma}

\title{The geometry of the conjugacy problem for T-RAAGs}
\date{}
\author{Marius Streiff}
\address{Marius Streiff: Technische Universität Berlin, Institut für Mathematik, Berlin, Germany}
\email{streiff@campus.tu-berlin.de}

\begin{document}
    
\begin{abstract}
    In this article, we study conjugacy in twisted right-angled Artin groups (T-RAAGs) using van Kampen and annular diagrams, and the structure of their dual curves. We present two solutions to the conjugacy problem in T-RAAGs, one for words over the standard generating set and one for words over the set of syllables. The solutions are given by implementable algorithms and rely on a conjugacy criterion for elements in T-RAAGs. We then show that the conjugator length function of T-RAAGs is linear. 
\end{abstract}
\maketitle

\vspace{-0.9cm}

\section{Introduction}
\input{0.2_Introduction}

\section{Preliminaries} \label{subsec1.1}
\input{1.1_Definitions_and_basic_results}

\section{Conjugacy problem} \label{subsec1.3}
\input{1.2_Conjugacy_problem}

\section{Conjugator length function} \label{subsec1.4}
\input{1.3_Conjugator_length_function}

\printbibliography

\end{document}

%% file: 0.2_Introduction.tex
In this article, we investigate the conjugacy problem in \emph{twisted right-angled Artin groups} (or T-RAAGs), which are a generalization of right-angled Artin groups (RAAGs). For a finite simple graph $\Gamma$, a \emph{right-angled Artin group} $A(\Gamma)$ is defined by the presentation where the vertices of the graph serve as generators, and a commutator relation is added for any two generators if and only if the corresponding vertices in the graph are adjacent. We generalize the concept of a RAAG by generalizing the defining graph: instead of considering only finite simple graphs, we allow finite mixed graphs to serve as defining graphs. A \emph{mixed graph} is a graph with no loops or multiple edges, in which each edge is either undirected or directed and pointing toward one of the vertices. A mixed graph with no directed edges is a simple graph.

We take the vertices of the mixed graph to be generators of our group, and for every undirected edge in the graph, we add a commutator relation. Furthermore, for every directed edge connecting two vertices $v$ and $w$ and terminating at $w$, we add a \emph{Klein relation}, that is $v w v w^{-1} = 1$, to the set of relations. The group obtained in this way is called a \emph{twisted right-angled Artin group} (T-RAAG). If the graph contains no directed edges, then the group defined by it is a RAAG.

The concept of a \emph{twisted Artin group} was introduced by Clancy and Ellis \cite{ClancyEllis2010twistedartingroups}; this class of groups also appears in an article by Pride \cite{Pride1986OnTitsConjectureandOtherQuestionsConcerningArtinandGeneralizedArtinGroups} as a subclass of generalized Artin groups. Further information on T-RAAGs can be found, for instance, in the work of Foniqi \cite{foniqiartinandtwistedartingroups,foniqi2024twistedrightangledartingroups}. In contrast to RAAGs, T-RAAGs were studied only relatively recently and far less is known about them.

There are many other ways to generalize RAAGs. For instance, given a finite simple graph $\Gamma$ and a family of groups indexed by the vertices of the graph, the \emph{graph product} of these groups is defined as the quotient of their free product by the normal subgroup generated by all commutators of elements $g$ and $h$, where $g$ and $h$ belong to groups associated with adjacent vertices. If all the groups assigned to these vertices are infinite cyclic groups, then the graph product corresponds to the RAAG based on the graph $\Gamma$. \\

In the first part of this article, we give a new and geometric solution to the conjugacy problem in T-RAAGs. As T-RAAGs are $\CAT(0)$ groups \cite[Corollary 4.2.11]{streiff2026wordproblemintraags} as well as biautomatic \cite[Theorem 4.6]{crowe2025conjugacyproblemtraags}, it is known that for a pair of conjugate elements of fixed length there exists a conjugator of exponential length \cite[Theorem 1.12]{BridsonHaefliger1999}, \cite[Proposition 14.2.2]{rees2022developmenttheoryautomaticgroups}, which in turn shows that the conjugacy problem in T-RAAGs is solvable. However, our proof includes a concrete conjugacy criterion (Theorem \ref{theoremalphaF}) rather than a bound on a shortest conjugator.

Theorem \ref{theoremalphaF}, together with a proof, has been stated in an article by Foniqi and Crowe \cite[Proposition 3.4]{crowe2025conjugacyproblemtraags} and to the best of our knowledge, no other proof has been found so far. However, we see problems in the proof in this article \cite{crowe2025conjugacyproblemtraags} that we are yet unsure of how to fix. At the time of writing, we are in an ongoing discussion with the author regarding this. For the main issue, see Remark \ref{remwhyiscyclicallyreduceddefinedasitis}. Our proof, on the other hand, is very different from the proof by Foniqi and Crowe, and gives a geometric perspective, rather than a combinatorial or algebraic one. 
Of course, the geometric results we prove, such as Proposition \ref{propcompleteclassificationofdualcurvesinsmalldiagramsoverq}, are also interesting by themselves and might be useful for further investigations concerning, for example, suitable generalizations of T-RAAGs.

The primary geometric tool we will need are \emph{diagrams}; planar $2$-complexes whose $2$-cells are squares and triangles (a precise definition can be found in Section \ref{subsec1.1}). Note that in an earlier article by the author \cite{streiff2026wordproblemintraags}, diagrams were used to solve the word problem in T-RAAGs. Now, in both articles, we consider two distinct presentations for a T-RAAG $T(\Gamma)$ (associated with a finite mixed graph $\Gamma$), denoted by $\mathcal{Q}_{\std}$ and $\mathcal{Q}$, respectively. Depending on the chosen group presentation, the diagrams consist either solely of squares or of both squares and triangles. These two geometric (diagrammatic) perspectives correspond to whether one interprets representatives of group elements as words over the standard generators and their inverses $V^\pm$ or as words over the set of syllables $S = \{v^n \; | \; v \in V, \; n \in \mathbb{Z}_{\neq 0}\}$. The former approach is standard when working with RAAGs \cite{CrispGodelleWiest2009}, while the latter is more frequently employed in the context of graph products of groups \cite{genevois2019geometryvankampendiagrams}. Since theorems concerning words in $V^\pm$ are often easier to prove, yet also serve as a foundation for proofs involving words in $S$, and because theorems regarding words in $S$ are frequently more powerful, we examine both perspectives in this article to provide a more comprehensive picture.

The most important tool for studying diagrams are \emph{dual curves}. For a diagram $D$ over $\mathcal{Q}$, a \emph{dual curve} is a subset $\alpha \subset D$ that is minimal (with respect to inclusion) and satisfies the following three conditions:
    \begin{enumerate}[label=(\roman*), font=\normalfont]
        \item For every edge $e \subset D$, the intersection $\alpha \cap e$ is either empty or consists of the midpoint of $e$; furthermore, there is at least one edge in $D$ whose intersection with $\alpha$ is non-empty.
        \item If, for a square $C \subset D$, $\alpha$ contains the midpoint of an edge of $C$, then it also contains the segment within $C$ that connects this midpoint to the midpoint of the opposite edge.
        \item If, for a triangle $T \subset D$, $\alpha$ contains the midpoint of an edge of $T$, then it contains the three segments that connect the midpoint of $T$ to the midpoints of all its edges.
    \end{enumerate}
For the technical details regarding this definition, see Section \ref{subsec1.1}.
The use of dual curves to understand the geometry of diagrams in the context of the conjugacy problem originates from an article by Genevois \cite{genevois2019geometryvankampendiagrams} concerning graph products of groups.

Studying dual curves in \emph{annular diagrams} (these are diagrams such that their complement in $\mathbb{R}^2$ has exactly two connected components) over $\mathcal{Q}_{\std}$ leads to a classification of the dual curves in these diagrams. We then use this result to give a solution to the conjugacy problem in Theorem \ref{theoremalphaE}. A word over $V^\pm$ is called \emph{reduced} if no two \emph{letters} (elements of $V^\pm$) within it can be joined. This means there is no sequence of commutation relations $ab=ba$ or Klein relations $ab=ba^{-1}$ involving letters $a$ and $b$ that can be applied to the word in such a way that a letter and its inverse end up positioned directly next to each other. The application of these relations is referred to as \emph{letter shuffling}. We further say that a word over $V^\pm$ is \emph{cyclically reduced} if all its cyclic permutations are reduced. Also, a \emph{full conjugate preserving $\varphi$-cyclic permutation} refers to conjugating a word by one (standard) generator such that it can be shuffled past every letter in the word and does not get inverted when doing so. The conjugacy criterion for words over $V^\pm$ is then given by the following theorem.

\begin{theoremalpha}[Theorem \ref{thmweakconjugacycriterion}]
\label{theoremalphaE}
    Let $w,v \in (V^\pm)^*$ be cyclically reduced words. Then $w$ and $v$ represent conjugate elements in $T(\Gamma)$ if and only if there exists a finite sequence $w = w_1, \dots, w_m = v$ of cyclically reduced words, such that each pair $(w_i,w_{i+1})$, for $1 \leq i \leq m-1$, is related via 
    \begin{enumerate}[label=(\roman*), font=\normalfont]
        \item letter shuffling, or
        \item a cyclic permutation, or
        \item a full conjugate preserving $\varphi$-cyclic permutation.
    \end{enumerate}
\end{theoremalpha}
By switching from words over $V^\pm$ to words over $S$ and from diagrams over $\mathcal{Q}_{\std}$ to diagrams over $\mathcal{Q}$, we are able to derive Theorem \ref{theoremalphaF}. Note that Theorem \ref{theoremalphaF} implies Theorem \ref{theoremalphaE}. The main ingredient for proving the former is, as before, a classification of the dual curves that can occur in a certain type of annular diagram.

\begin{theoremalpha}[Theorem \ref{thmconjugacycriterion}]
\label{theoremalphaF}
    Let $w,v \in S^*$ be cyclically reduced words. Then $w$ and $v$ represent conjugate elements in $T(\Gamma)$ if and only if there exists a finite sequence $w = w_1,\dots,w_m = v$ of cyclically reduced words, such that each pair $(w_i,w_{i+1})$, for $1 \leq i \leq m-1$, is related via
    \begin{enumerate}[label=(\roman*), font=\normalfont]
        \item syllable shuffling,
        \item a cyclic permutation, or
        \item a full conjugate preserving $\varphi$-cyclic permutation.
    \end{enumerate}
\end{theoremalpha}
A word over $S$ is called \emph{reduced} if no two syllables can be joined; that is, there is no sequence of commutation relations $a^n b^m = b^m a^n$ or Klein relations $a^n b^m = b^m a^{(-1)^m n}$ that can be applied to the word in such a way that, ultimately, two syllables of the same (standard) generator end up positioned directly next to each other. The application of these commutator and Klein relations is referred to as \emph{syllable shuffling}.
A cyclically reduced word over $S$ is then also defined a bit differently than a cyclically reduced word over $V^\pm$. A word over $S$ is cyclically reduced if all cyclic permutations are reduced and there does not exist a syllable of word length at least $2$ that can be shuffled past every other syllable in the word and gets inverted when doing so. For details on why this additional condition is necessary, see Remark \ref{remwhyiscyclicallyreduceddefinedasitis}.
\\

After giving a solution to the conjugacy problem in T-RAAGs, we also want to measure the complexity of the conjugacy problem, in the sense that we want to compute the \emph{conjugator length function} of T-RAAGs. If $G$ is a group generated by a finite generating set $S \subset G$, then the conjugator length function of $G$ (with respect to $S$) is given by
$$
\CLF_{G,S} : \mathbb{N} \to \mathbb{N}; \; n \mapsto \max_{a,b \in G, \; |a|_S + |b|_S \leq n} \quad \min_{c\in G, \; cac \mo = b} |c|_S,
$$ 
where $|x|_S$ denotes the length of a shortest word over $S^\pm$ that represents $x \in G$. 
The conjugator length function can be viewed as a measure of the difficulty of the conjugacy problem in $G$ in the following sense: If a group $G$ has a solvable word problem, the conjugator length function of $G$ is recursive if and only if the conjugacy problem in this group is solvable \cite{belk2022conjugatorlengththompsonsgroups}. By recursive, we mean that there exists an algorithm (or, more formally, a total Turing machine) that computes the function.

The conjugator length function has been estimated for many classes of groups, for example, it was shown to be linear in hyperbolic groups \cite[Lemma 10]{Lysenok1990} and at most exponential in $\CAT(0)$ groups \cite[Theorem 1.12]{BridsonHaefliger1999} and biautomatic groups \cite[Proposition 14.2.2]{rees2022developmenttheoryautomaticgroups}. In RAAGs, the conjugator length function also has been shown to be linear \cite[Corollary 6.5]{genevois2019geometryvankampendiagrams}. To the best of our knowledge, the best estimate currently known for the conjugator length function of T-RAAGs is an exponential bound, which follows from the fact that T-RAAGs are $\CAT(0)$ and biautomatic, as mentioned above. 
We prove the following theorem, which immediately implies that the conjugator length function of T-RAAGs is linear.

\begin{theoremalpha}[Theorem \ref{thmshortestconjugatorintraags}]
\label{theoremalphaG}
    If two elements $a,b \in T(\Gamma)$ are conjugate, there exists an element $c \in T(\Gamma)$ satisfying $cac \mo = b$ such that 
    $$|c|_V \leq (3/2 + |V|/2) (|a|_V + |b|_V) + |V|.$$
\end{theoremalpha}
\noindent
\textbf{Outline.} The structure of the article is as follows. In Section \ref{subsec1.1}, we introduce the notation and fundamental results that are required in later chapters. Among other things, we define T-RAAGs, diagrams, dual curves, and a function on words that captures inversions that may arise when reordering syllables. We also review results on the word problem in T-RAAGs and dual curves in van Kampen diagrams over $\mathcal{Q}_{\std}$ and $\mathcal{Q}$, respectively. In Section \ref{subsec1.3}, we first develop our understanding of dual curves in annular diagrams over $\mathcal{Q}_{\std}$ so that we can prove Theorem \ref{theoremalphaE}. We then classify all dual curves in certain annular diagrams over $\mathcal{Q}$ in order to prove Theorem \ref{theoremalphaF}. Section \ref{subsec1.4} is then devoted to the computation of the conjugator length function of T-RAAGs. In the first and second subsections, we show that it suffices to consider a certain kind of conjugate elements to bound the length of a shortest conjugator. In the third subsection, we consider these kind of elements and finish by proving Theorem \ref{theoremalphaG}. \\

\noindent
\textbf{Statement about AI usage.} No AI tools were used to prove results, formulate hypotheses, or generate examples.
No AI tools were used for any aspect of writing or revising this article. \\

\noindent
\textbf{Acknowledgements.} This project originated from the authors Master’s thesis at Heidelberg University. He thanks Petra Schwer for supervising the thesis. Furthermore, the author thanks Paula Conrad, Islam Foniqi, and Anthony Genevois for helpful discussions, as well as Laura Ciobanu and Islam Foniqi for their comments.

%% file: 1.1_Definitions_and_basic_results.tex
In this section, we give the basic definitions we will need in the later chapters; we therefore follow the earlier article by the author mentioned in the introduction \cite{streiff2026wordproblemintraags}.
We also review some results from this article that will be needed later.

\subsection{Notation}

We denote the set of natural numbers, including $0$, by $\mathbb{N}$; thus, $\mathbb{N} = \{0, 1, 2, 3, \dots\}$.

For a set $A$, let $A^*$ be the corresponding free monoid, that is, the set of all words over $A$, including the empty word $\epsilon$. For a word $w \in A^*$, we denote its length, i.e., the number of letters it consists of, by $l(w)$.

For a subset $X$ of a group, we define $X^\pm = X \sqcup X^{-1}$, where $X^{-1} = \{ x^{-1} \mid x \in X \}$. Our groups are given by presentations $G = \Gp{S}{R}$; every $g \in G$ can be written as a word over $S^\pm$.

For a group $G = \Gp{S}{R}$ and words $u, v \in (S^\pm)^*$, we use $u = v$ to denote the equality of the words, $u =_G v$ to denote the equality of the group elements represented by $u$ and $v$, and $u \sim v$ to indicate that the words $u$ and $v$ represent conjugate elements in $G$. A cyclic permutation of a word $w = w_1 \dots w_n$ over a given alphabet is a word of the form $w_{i+1} \dots w_n w_1 \dots w_i$ for some $i \in \{1, \dots, n-1\}$. For a group element $g$ in $G = \Gp{S}{R}$, we define the length of $g$, denoted by $|g|_S$, as the length of a shortest word over $S^\pm$ that represents the element $g$, i.e.,
$$
|g|_S = \min\{ l(w) \mid w \in (S^\pm)^*, \; w =_G g \}.
$$ 
If $S$ is fixed or clear from the context, we write $|g|$. We use $g = h$ to denote the equality of the group elements $g$ and $h$.

A simple graph is an ordered pair $(V, E)$, where $V$ is a set (the set of vertices of the graph) and $E$ is a subset of the power set of $V$ (the set of edges of the graph), such that every element in $E$ contains exactly two elements. The term 'simple' means that there are neither multiple edges (no element appears twice in the power set of $V$) nor loops (no element in the power set of $V$ contains the same vertex twice). Since the elements of $E$ are sets rather than ordered pairs, the edges of $(V,E)$ are undirected.

A (oriented) path in $(V, E)$ is a sequence of vertices $x_0, x_1, \dots, x_n$ such that the vertices $x_i$ and $x_{i+1}$ are adjacent, for every $i \in \{0, \dots, n-1\}$. We denote this path as $(x_0, \dots, x_n)$; its length is the natural number $n$. A path $(x_k, \dots, x_l)$ with $0 \leq k \leq l \leq n$ is called a subpath of $(x_0, \dots, x_n)$. If the endpoints $x_0$ and $x_n$ are identical, the path is called a (oriented) $n$-cycle.

A graph is said to be connected if any two vertices are joined by a path. The distance $d(x, y)$ between two vertices $x$ and $y$ in a connected graph is the smallest natural number $n$ for which there exists a path of length $n$ from $x$ to $y$; such a path is called a geodesic. We also consider paths within the $1$-skeleton of a $2$-complex; in this case, we refer to the subset of the $2$-complex corresponding to the sequence of vertices as a path as well. 

A segment is a topological space that is homeomorphic to the closed interval $[0,1]$.

\subsection{Twisted right-angled Artin groups}

Right-angled Artin groups are defined by a finite simple graph as follows.

\begin{definition}[Right-angled Artin group]
    Let $\Gamma = (V,E)$ be a finite simple graph. Then 
    $$
    A(\Gamma) = \Gp{V}{aba^{-1}b^{-1} \text{ if } \{a,b\} \in E}               
    $$
    is the \emph{right-angled Artin group (RAAG)} based on $\Gamma$.
\end{definition}

To generalize RAAGs to T-RAAGs, one generalizes the concept of the defining finite simple graph and works with mixed graphs instead.

\begin{definition}[Mixed graph]
    A \emph{mixed graph} $\Gamma$ is a quintuple $\Gamma = (V, E, D, o, t)$, where $V$ is the set of vertices and $E$ is the set of edges of a simple graph $\bar{\Gamma} = (V, E)$, which we refer to as the \emph{underlying graph}. Furthermore, $D \subset E$ is the set of \emph{directed edges} of $\Gamma$, and the mappings $o: D \to V$ and $t: D \to V$ specify the \emph{origin} and the \emph{terminus}, respectively, of a directed edge. For $e = \{x, y\} \in D$, we require $o(e), t(e) \in \{x, y\}$ and $o(e) \neq t(e)$.  
\end{definition}

\begin{notation}
Let $\Gamma = (V,E,D,o,t)$ be a mixed graph.
    \begin{enumerate}[label=(\roman*), font=\normalfont]
        \item If $e = \{x,y\}$ is an undirected edge, that is, $e \in E \setminus D$, we write $e = [x,y] = [y,x]$.
        \item If $e = \{x,y\}$ is a directed edge, that is, $e \in D$, we write $e = [o(e),t(e) \rangle$. In this case, either $e = [x,y \rangle$ or $e = [y,x \rangle$.
    \end{enumerate}
    Geometrically, we represent the edges $[x,y]$ and $[x,y\rangle$, respectively, as follows:
    
    $$
    \begin{tikzpicture}
        \draw (0,0) -- (2,0);
        \filldraw (0,0) circle (2pt) node[anchor=east]{$x$};
        \filldraw (2,0) circle (2pt) node[anchor=west]{$y$};
    \end{tikzpicture} \qquad
    \begin{tikzpicture}
        \draw [-{Stealth[length=2mm]}] (0,0) -- (1.1,0);
        \draw (1,0) -- (2,0);
        \filldraw (0,0) circle (2pt) node[anchor=east]{$x$};
        \filldraw (2,0) circle (2pt) node[anchor=west]{$y$};
    \end{tikzpicture}
    $$
\end{notation}

We can now introduce the main class of groups that we will be interested in in this article.

\begin{definition}[Twisted right-angled Artin group]
    \label{deftraags}
    Let $\Gamma = (V,E,D,o,t)$ be a finite mixed graph. Then
    $$
    T(\Gamma) = \Gp{V}{aba^{-1}b^{-1} \text{ for } [a,b] \in E \quad \text{and} \quad abab^{-1} \text{ for } [a,b\rangle \in E}
    $$
    is the \emph{twisted right-angled Artin group (T-RAAG)} based on $\Gamma$. Relations of the first type are called \emph{commutator relations}, and relations of the second type are called \emph{Klein relations}.
\end{definition}

\begin{remark}
    If $D = \emptyset$, then $\Gamma$ has no directed edges; consequently, $T(\Gamma)$ contains only commutator relations and is therefore a right-angled Artin group (RAAG).
\end{remark}

\begin{example}
    Let $\Gamma_1$ and $\Gamma_2$ be given as follows:
    $$
    \begin{tikzpicture}
        \node[text width=2cm, anchor=west, right] at (-6.5,0.86)
        {$\Gamma_1 =$};
        \draw (-4,0.86) -- (-3,0.86);
        \draw [-{Stealth[length=2mm]}] (-5,0.86) -- (-3.9,0.86);
        \filldraw (-5,0.86) circle (2pt) node[anchor=north]{$a_1$};
        \filldraw (-3,0.86) circle (2pt) node[anchor=north]{$b_1$};
        \node[text width=2cm, anchor=west, right] at (-1.5,0.86)
        {$\Gamma_2 =$};
        \draw (1,0) -- (2,0);
        \draw (2,0) -- (1,1.73); 
        \draw (1,1.73) -- (0,0);
        \draw [-{Stealth[length=2mm]}] (0,0) -- (1.1,0);
        \filldraw (0,0) circle (2pt) node[anchor=north]{$a_2$};
        \filldraw (2,0) circle (2pt) node[anchor=north]{$b_2$};
        \filldraw (1,1.73) circle (2pt) node[anchor=south]{$c_2$};
     \end{tikzpicture} 
    $$
    Then $T(\Gamma_1)$ is isomorphic to the fundamental group of the Klein bottle; that is,
    $$
    T(\Gamma_1) = \Gp{a_1, b_1}{a_1b_1a_1b_1^{-1}} \quad \text{ and } \quad T(\Gamma_2) \cong T(\Gamma_1) \times \mathbb{Z}.$$
\end{example}

\begin{remark}
    For RAAGs, the isomorphism problem has been solved \cite{dromsisomorphismproblemraags}. Two RAAGs are isomorphic if and only if their defining graphs are isomorphic.
    This is not the case for T-RAAGs; Blumer and Weigel \cite[Observation 6.3]{blumerweigelcat0} provide an example of two non-isomorphic mixed graphs that define isomorphic groups. To date, the isomorphism problem for T-RAAGs has only been solved for a proper subclass -- the so-called 'Droms T-RAAGs' \cite{blumer2025dromstheoremstwistedrightangled} -- rather than in full generality.
\end{remark}

\subsection{Diagrams}

We now introduce a geometric tool for investigating the word problem and the conjugacy problem in a group that is given by a presentation.
    
\begin{definition}[Diagram]
    Let $\mathcal{P} = \Gp{X}{R}$ be a group presentation, and let $D$ be a finite $2$-complex embedded in the Euclidean plane $\mathbb{R}^2$.
    \begin{enumerate}[label=(\roman*), font=\normalfont]
        \item Given a set $\Lambda$, we say that the edges of $D$ are \emph{labeled by elements of $\Lambda$} if there exists a mapping $\lambda$ (not necessarily injective or surjective) from the set of edges of $D$ to the set $\Lambda$. For an edge $e$ of $D$, we refer to $\lambda(e) \in \Lambda$ as the \emph{label} of $e$.
        \item We say that the edges of $D$ are \emph{oriented} if they are labeled by elements from the set $\{(v,u) \mid v \text{ and } u \text{ are the two endpoints of an edge of } D\}$, such that the label of an edge contains its endpoints.
    \end{enumerate}
    Now, suppose the edges of $D$ are oriented and labeled by elements from $X$. An oriented path $\gamma$ in the $1$-skeleton of $D$ can be written as a concatenation $e_1^{\epsilon_1} \dots e_n^{\epsilon_n}$, where each $e_i$ is an edge, and $\epsilon_i = 1$ if the orientation of $e_i$ aligns with the order of its two endpoints as they appear in $\gamma$, and $\epsilon_i = -1$ otherwise. \begin{enumerate}[resume, label=(\roman*), font=\normalfont]
        \item The word that \emph{labels} the path $\gamma$ is $\lambda(e_1)^{\epsilon_1} \dots \lambda(e_n)^{\epsilon_n}$.
        \item If, for every 2-cell $F$ of $D$, the word describing the shortest oriented path along the boundary of $F$ (given an arbitrary base point and an arbitrary orientation) is a cyclic permutation of a relation from $R$, or the inverse of such a cyclic permutation, then $D$ is a \emph{diagram} over $\mathcal{P}$.
        \item The \emph{area} of a diagram $D$ is the number of its $2$-cells; we denote it by $\Area(D)$.
        \item The \emph{boundary} of $D$ is the intersection of $D$ with the closure of $\mathbb{R}^2 \setminus D$.
        \item A \emph{subdiagram} of a diagram $D$ is a subcomplex of $D$ in which every edge is labeled and oriented the same way as it is in $D$. As $D$ is a diagram, any subdiagram is also a diagram.
    \end{enumerate}
\end{definition}

We now define a class of diagrams that encode words which are trivial in the group defined by the presentation $\mathcal{P}$.

\begin{definition}[Van Kampen diagram]
Let $\mathcal{P} = \Gp{X}{R}$ be a group presentation.
    \begin{enumerate}[label=(\roman*), font=\normalfont]
        \item A \emph{van Kampen diagram} over $\mathcal{P}$ is a simply connected diagram $D$ over $\mathcal{P}$ with a distinguished vertex on its boundary.
        \item A \emph{boundary cycle} of a van Kampen diagram $D$ is an oriented cycle $\alpha$ of minimal length in the $1$-skeleton of $D$ that contains all edges of the boundary of $D$ and does not self-intersect. That is: if $e$ and $e'$ are consecutive edges of $\alpha$, with $e$ ending at a vertex $v$, then $e^{-1}$ and $e'$ are adjacent in the cyclically ordered set of all edges of $D$ starting at $v$.
        \item The \emph{label} of the boundary of a van Kampen diagram $D$ is the word that labels the boundary cycle of $D$, starting at the distinguished vertex of $D$ and proceeding clockwise around $D$.
    \end{enumerate}
\end{definition}

The connection between van Kampen diagrams and the word problem is explicitly set out by the following statement.

\begin{proposition}[{\cite[Theorem V.1.1 and Lemma V.1.2]{lyndonschuppcombinatorialgrouptheory}}]
\label{propvankampendiagramifftrivial}
    Let $\mathcal{P} = \Gp{X}{R}$ be a presentation of a group $G$, and let $w \in (X^{\pm})^*$ be a non-empty word. Then $w = 1$ in $G$ if and only if there exists a van Kampen diagram over $\mathcal{P}$ whose boundary is labeled by $w$.
\end{proposition}

Analogously, one can define a type of diagram that provides a criterion for whether two words in the group defined by the presentation $\mathcal{P}$ are conjugate.

\begin{definition}[Annular diagram]
    Let $\mathcal{P} = \Gp{X}{R}$ be a group presentation.
    \begin{enumerate}[label=(\roman*), font=\normalfont]
        \item An \emph{annular diagram over $\mathcal{P}$} is a diagram $D$ over $\mathcal{P}$ such that $\mathbb{R}^2 \setminus D$ has exactly two connected components, with a fixed vertex designated in each connected component of its boundary.
        \item The \emph{inner boundary} (respectively, \emph{outer boundary}) of $D$, denoted by $\partial_{\inn} D$ (respectively, $\partial_{\out} D$), is the intersection of $D$ with the bounded (respectively, unbounded) connected component of $\mathbb{R}^2 \setminus D$.
        \item An (oriented) cycle of minimal length (which does not intersect itself) that contains all edges of the outer (respectively, inner) boundary of $D$ is called an \emph{outer} (respectively, \emph{inner}) \emph{boundary cycle of $D$}.
        \item The \emph{labeling} of the boundary of $D$ is the ordered pair $(w_1, w_2)$, where $w_1$ is the word labeling the inner boundary cycle of $D$, starting at the fixed inner vertex of $D$ and proceeding clockwise, and $w_2$ is the word labeling the outer boundary cycle of $D$, starting at the fixed outer vertex of $D$ and proceeding clockwise.
    \end{enumerate}
\end{definition}

The connection between annular diagrams and the conjugacy problem is explicitly set out by the following statement.

\begin{proposition}[{\cite[Lemmas V.5.1 and V.5.2]{lyndonschuppcombinatorialgrouptheory}}]
    \label{propannulardiagramiffconjugate}
    Let $\mathcal{P} = \Gp{X}{R}$ be a presentation of a group $G$ and $w_1,w_2 \in (X^\pm)^*$ two non-empty words. Then $w_1$ and $w_2$ define conjugate elements in $G$ if and only if there exists an annular diagram over $\mathcal{P}$ whose boundary is labeled by $(w_1,w_2)$.
\end{proposition}

\begin{example}
    Let $\mathcal{P} = \Gp{a,b,c}{aba\mo b\mo, bcbc\mo b\mo c\mo}$. Then a diagram, a van Kampen diagram, and an annular diagram over $\mathcal{P}$ are given by $\Delta_1$, $\Delta_2$, and $\Delta_3$, respectively, in Figure \ref{fig:diagrams}. The boundary label of $\Delta_2$ and $\Delta_3$ is $cc b c b^{-1} b^{-1} a bb aa b^{-1} b^{-1} a^{-1} a^{-1} a^{-1} c^{-1} b^{-1}$ and $(bbbb, b c b c b^{-1} c^{-1} bb)$, respectively.
    \begin{figure}[htbp]
        \centering
        \begin{minipage}[t]{0.49\textwidth}
            \vspace{0.6cm}
            \input{X_pictures/X3_diagram_basic_example}
        \end{minipage}
        \hfill
        \begin{minipage}[t]{0.49\textwidth}
            \vspace{0pt}
            \input{X_pictures/X1_van_Kampen_diagram_basic_example}
            \vspace{0.2cm}
            \input{X_pictures/X2_annular_diagram_basic_example}
        \end{minipage}
        \vspace{-0.6cm}
        \caption{A diagram $\Delta_1$, a van Kampen diagram $\Delta_2$, and an annular diagram $\Delta_3$ over $\mathcal{P}$. The $2$-cells are color-coded according to the relation to which they belong. The orientation of an edge is indicated by an arrow pointing toward the vertex that appears second in the corresponding ordered pair.}
        \label{fig:diagrams}
    \end{figure}
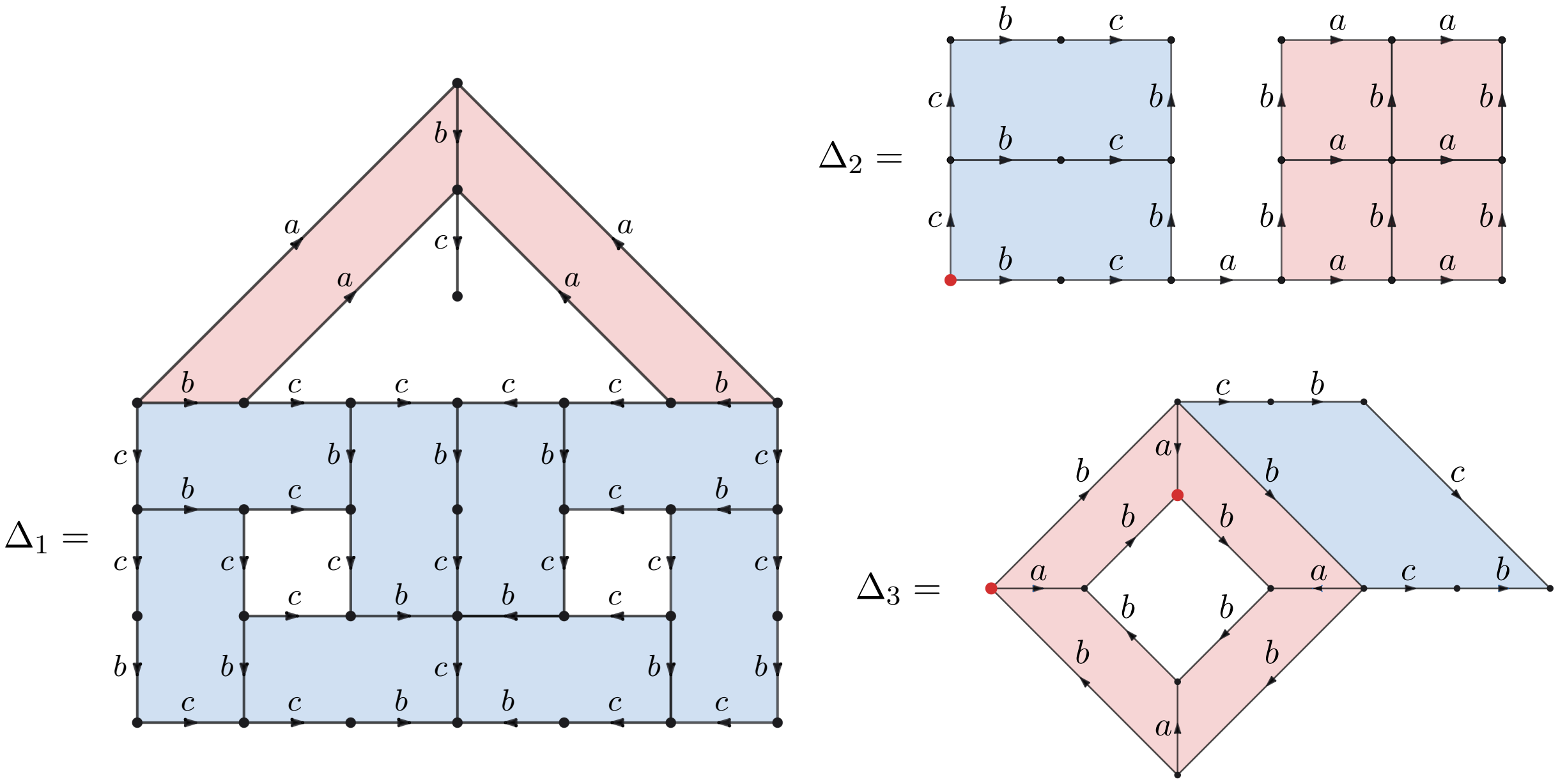
\end{example}


\subsection{Dual curves}

Unless otherwise stated, let $\Gamma = (V,E,D,o,t)$ be a finite mixed graph throughout the remainder of this article.

From this section onwards, we work with diagrams based on two different presentations of a T-RAAG. The first presentation is the one given in Definition \ref{deftraags}; we denote this presentation by $\mathcal{Q}_{\std}$. The second presentation is provided below.

\begin{notation}
    We define the following presentation. We write $v^{-n}$ for $(v^n) \mo$.
    $$
    \mathcal{Q} = \Gp{v^n \quad \text{for each} \; v \in V, \; n \in \mathbb{N}_+}{
    \begin{aligned}
        & u^n v^m u^{-n} v^{-m} \quad \text{for all} \; n,m \in \mathbb{N}_+ \quad \text{if} \; [u,v] \in E, \\
        & u^n v^m u^{(-1)^{m+1} n} v^{-m} \quad \text{for all} \; n,m \in \mathbb{N}_+ \quad \text{if} \; [u,v\rangle \in E, \\
        & v^k v^l v^{-(k+l)} \quad \text{for all} \; k,l \in \mathbb{N}_+
    \end{aligned}
    }
    $$
    Unless otherwise specified, a 'generator' of $T(\Gamma)$ refers not to a generator in $\mathcal{Q}$, but in $\mathcal{Q}_{\std}$.
\end{notation}

\begin{remark}
    One can verify that the above presentation defines a T-RAAG that is canonically isomorphic to the T-RAAG defined by $\mathcal{Q}_{\std}$.
\end{remark}

\begin{remark}
    The reason we work with two different presentations is to take advantage of the benefits of both. On one hand, it is easier to work with $\mathcal{Q}_{\std}$, since the $2$-cells in the diagrams over $\mathcal{Q}_{\std}$ are always squares ($2$-cells bounded by $4$ edges), in contrast to $\mathcal{Q}$, where the $2$-cells can be either squares or triangles ($2$-cells bounded by $3$ edges). On the other hand, it will turn out that $\mathcal{Q}$ allows us to obtain somewhat stronger results.
\end{remark}

In the following, when providing definitions concerning diagrams, we shall simply write $\mathcal{Q}$, as diagrams over $\mathcal{Q}_{\std}$ represent a special case of diagrams over $\mathcal{Q}$.

Since the $2$-cells in a diagram $D$ over $\mathcal{Q}$ are always squares or triangles, we can assume that the underlying $2$-complex of $D$, denoted by $\bar{D}$, is constructed by identifying the edges and vertices of unit squares $C = [0,1]^2$, edges of length $1$ (i.e., $e = [0,1]$), and equilateral triangles with edge length $1$. Consequently, it is meaningful to refer to the midpoint of an edge or the midpoint of a triangle within $\bar{D}$. On this basis, one can define the following tool that serves in the study of diagrams over $\mathcal{Q}$.

\begin{definition}[Dual curve]
    Let $D$ be a diagram over $\mathcal{Q}$, and let $\bar{D}$ be the underlying $2$-complex. A \emph{dual curve of $\bar{D}$} is a subset $\alpha \subset \bar{D}$ that is minimal (with respect to inclusion) and satisfies the following three conditions:
    \begin{enumerate}[label=(\roman*), font=\normalfont]
        \item For every edge $e \subset \bar{D}$, the intersection $\alpha \cap e$ is either empty or consists of the midpoint of $e$; furthermore, there exists at least one edge in $\bar{D}$ whose intersection with $\alpha$ is non-empty.
        \item If, for a square $C \subset \bar{D}$, $\alpha$ contains the midpoint of an edge of $C$, then $\alpha$ also contains the shortest segment connecting this midpoint to the midpoint of the opposite edge.
        \item If, for a triangle $T \subset \bar{D}$, $\alpha$ contains the midpoint of an edge of $T$, then $\alpha$ also contains the three shortest segments connecting the midpoint of $T$ to the midpoints of all its edges.
    \end{enumerate}
    The image of $\alpha$ under the embedding of $\bar{D}$ into $\mathbb{R}^2$ is also referred to as a \emph{dual curve}.

    A dual curve (or a subset thereof) \emph{crosses} a given edge, square, triangle, or dual curve (or a subset thereof) if the intersection of the dual curve with the respective object, that is, the edge, square, triangle, or dual curve, is non-empty. The \emph{length} of a dual curve is the number of $2$-cells that it crosses. An \emph{arc} of a dual curve $\gamma$ is a connected component of the complement (within $\gamma$) of the set of all centers of triangles contained in $\gamma$.
\end{definition}

Although we have defined dual curves for both the underlying $2$-complex and the embedded $2$-complex, we will primarily work with the latter.

\begin{figure}[htbp]
    \centering
    \input{X_pictures/X4_dual_curves_1}
    \input{X_pictures/X5_dual_curve_2}
    \vspace{-0.5cm}
    \caption{Dual curves in a diagram $\Delta_1$ over $\mathcal{Q}$ and a diagram $\Delta_2$ over $\mathcal{Q}_{\std}$.}
    \label{fig:dualcurves}
\end{figure}
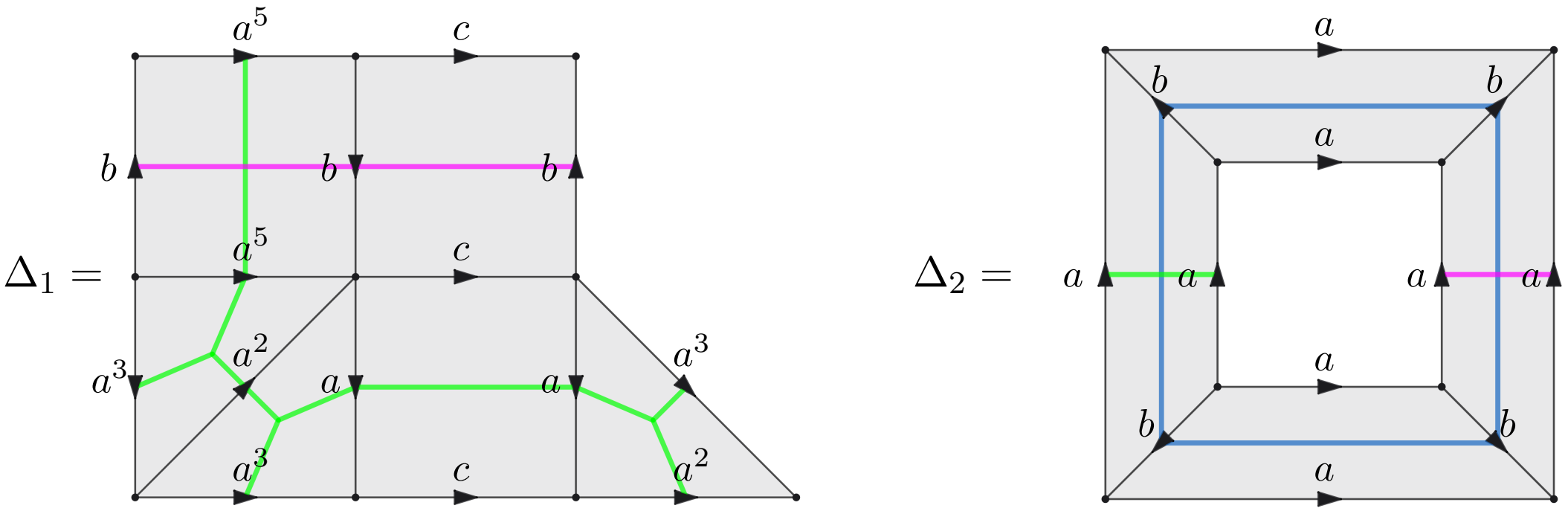

We now assemble some fundamental facts about dual curves in a diagram $D$ over $\mathcal{Q}$.

\begin{lemma}[{\cite[Lemma 2.4.4]{streiff2026wordproblemintraags}}]
    \label{lemedgescrossedbydualcurve}
    Let $D$ be a diagram over $\mathcal{Q}$. If two edges of $D$ are crossed by the same dual curve, then they are labeled with the same generator in $\mathcal{Q}$ (up to the exponent). If they are crossed by the same arc, then they are labeled with the same generator in $\mathcal{Q}$.
\end{lemma}

Lemma \ref{lemedgescrossedbydualcurve} justifies the following definition:

\begin{definition}[Label of a dual curve]
    \label{deflabelofadualcurve}
    Let $D$ be a diagram over $\mathcal{Q}$. The \emph{label of a dual curve} is the vertex $v$ of $\Gamma$ such that all edges crossed by the dual curve are labeled with a (non-zero) power of the generator $v$. The \emph{label of an arc} of a dual curve is $v^n$, where $v \in V$ and $n \in \mathbb{N_+}$, with $v^n$ being the label of every edge crossed by that arc.
\end{definition}

\begin{lemma}[{\cite[Lemma 2.4.6]{streiff2026wordproblemintraags}}]
    \label{lemtransversedualcurves}
    Let $D$ be a diagram over $\mathcal{Q}$. If two dual curves of $D$ cross, then they are labeled with two adjacent vertices of $\Gamma$.
\end{lemma}

\begin{corollary}
    \label{cordualcurvesdontselfintersect}
    Any dual curve of a diagram $D$ over $\mathcal{Q}$ cannot self-intersect.
\end{corollary}

We can now formulate our first significant result regarding the structure of dual curves in the special case of diagrams over $\mathcal{Q}_{\std}$.

\begin{corollary}[{\cite[Corollary 2.4.8]{streiff2026wordproblemintraags}}]
    \label{cordualcurvesintraags}
    Let $D$ be a diagram over $\mathcal{Q}$ such that the only $2$-cells in $D$ are squares. Then every dual curve in $D$ is a circle or a segment (i.e. homeomorphic to one). In particular, every dual curve in a diagram over $\mathcal{Q}_{\std}$ is a circle or a segment.
\end{corollary}

It now makes sense to define the following:

\begin{definition}[Types of dual curves]   
    If $\alpha$ is a dual curve in a diagram $D$ over $\mathcal{Q}$, and if $\alpha$ is a circle or a segment, then $\alpha$ is referred to as a \emph{circle-like dual curve} or a \emph{segment-like dual curve}, respectively.
\end{definition}

The next step in the study of van Kampen diagrams and annular diagrams over $\mathcal{Q}$, as well as their dual curves, is to introduce the following moves, which allow the diagrams to be modified without changing their boundary.

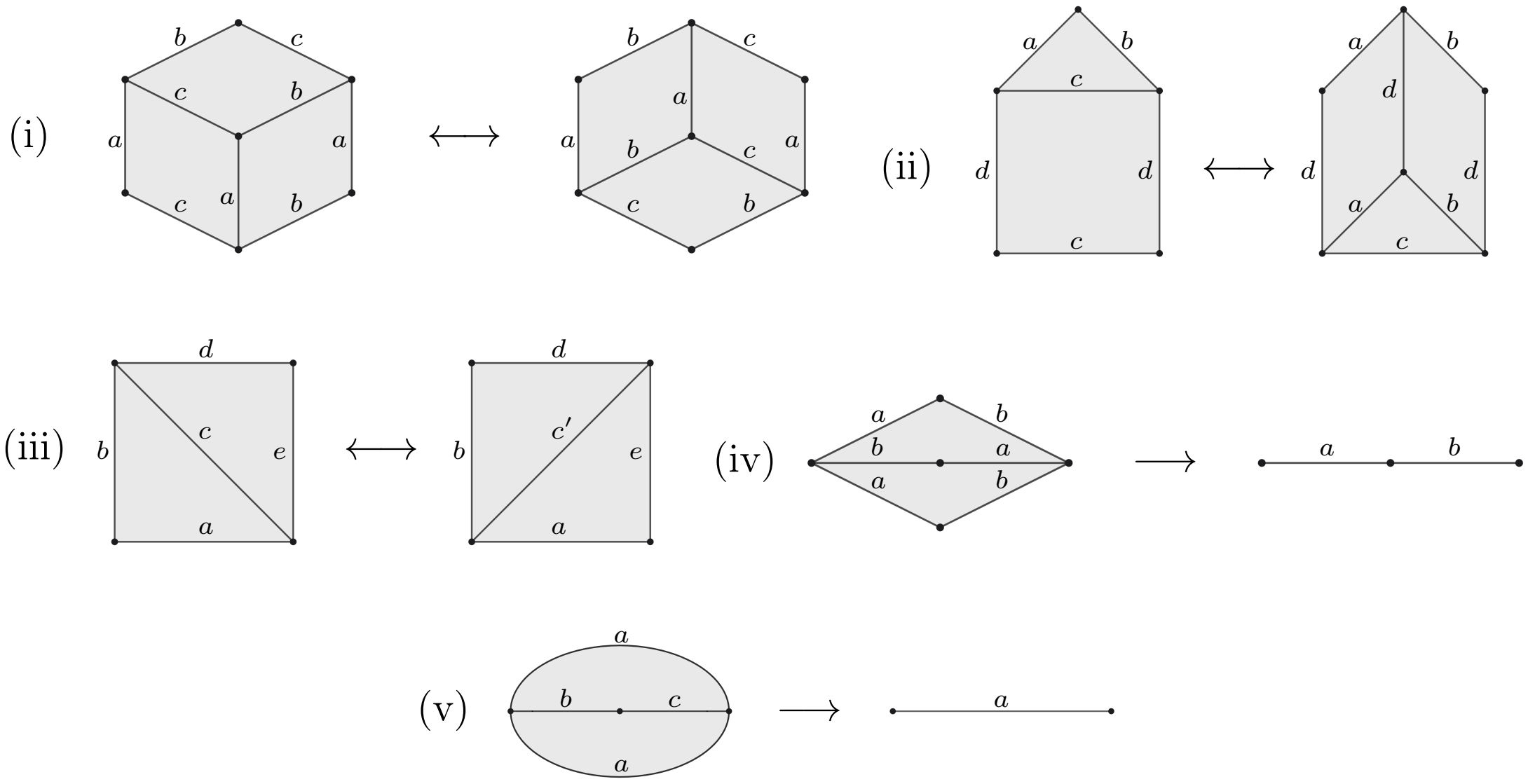
\begin{figure}[htbp]
    \centering
    \input{X_pictures/X6_hexagonal_move}
    \input{X_pictures/X7_pentagonal_move}
    \input{X_pictures/X8_flip}
    \input{X_pictures/X9_square_reduction}
    \input{X_pictures/X10_triangle_reduction}
    \caption{Five moves one can perform in a diagram over $\mathcal{Q}$.}
    \label{fig:hexagonalpentagonaletcmoves}
\end{figure}

\begin{lemma}[{\cite[Lemma 2.4.10]{streiff2026wordproblemintraags}}]
\label{lemmovesindiagrams}
    Let $D$ be a diagram over $\mathcal{Q}$. If $D$ contains a subdiagram $D'$ that corresponds to the diagram on the left-hand side of Figure \ref{fig:hexagonalpentagonaletcmoves} (i), (ii), (iii), (iv), or (v), where the edges may have any orientation and labeling (consistent with the definition of a diagram), then $D'$ can be replaced by the diagram shown on the right-hand side of Figure \ref{fig:hexagonalpentagonaletcmoves} (i), (ii), (iii), (iv), or (v), respectively. In cases (i)–(iii), these moves can also be performed in the reverse direction.
    
    The result of such an operation is, in turn, a diagram over $\mathcal{Q}$. Applying one of these operations to a van Kampen diagram or an annular diagram yields a van Kampen diagram or an annular diagram, respectively, with the same boundary labeling.
\end{lemma}

\begin{definition}[Moves in diagrams over $\mathcal{Q}$]
    Let $D$ be a diagram over $\mathcal{Q}$. An operation as shown in Figure \ref{fig:hexagonalpentagonaletcmoves} (i) is called a \emph{hexagonal move}. An operation as in (ii) is called a \emph{pentagonal move}, one as in (iii) a \emph{flip}, one as in (iv) a \emph{square reduction}, and one as in (v) a \emph{triangle reduction}.
\end{definition}

\begin{remark}
\label{remdeletesubdiagramswithlabelw1...wnwn^-1...w1^-1}
    Cases (iv) and (v) are just useful special cases of the following observation: If a van Kampen (sub)diagram $D_1$ over $\mathcal{Q}$ has the word $w_1 \dots w_n w_n^{-1} \dots w_1\mo $ (or a cyclic permutation of it) as boundary label, it can be replaced by the diagram $D_1'$ that consists only of the edges (and vertices) corresponding to the subpath of the boundary cycle, labeled by $w_1 \dots w_n$.  
    
    Also, if an annular (sub)diagram $D_2$ has the boundary label $(w_1 \dots w_n, w_1 \dots w_n)$, it can be replaced by the annular diagram $D_2'$ which consists only of the edges (and vertices) in the outer (or equivalently inner) boundary of $D_1$.
    For an application of this, see Lemma \ref{lemdualcurvesoftypeiii}.
\end{remark}

These moves, together with Corollary \ref{cordualcurvesdontselfintersect} and \ref{cordualcurvesintraags} can then be used to prove the following four results.

\begin{proposition}[{\cite[Lemma 2.2]{wisestructureofgroupswithquasiconvexhierarchy}}]
    \label{propminimaldiagrams}
    Let $D$ be a van Kampen diagram whose only $2$-cells are squares. If $D$ contains two dual curves that intersect twice, or contains a circle-like dual curve, then there exists a van Kampen diagram $D'$ obtained from $D$ via a finite sequence of hexagonal moves and square reductions such that the following hold:
    \begin{enumerate}[label=(\roman*), font=\normalfont]
        \item $D$ and $D'$ have the same boundary label,
        \item $\Area(D') \leq \Area(D) - 2$, and
        \item pairs of edges on the boundary of $D'$ that are crossed by a common dual curve of $D'$ are precisely those pairs of edges on the boundary of $D$ that are crossed by a common dual curve of $D$.
    \end{enumerate}
\end{proposition}

\begin{corollary}[{\cite[Corollary 2.3]{wisestructureofgroupswithquasiconvexhierarchy}}]
    \label{corminimaldiagrams}
    If $D$ is a van Kampen diagram over $\mathcal{Q}$ in which the only $2$-cells are squares, and $D$ has minimal area among all such diagrams with the same boundary as $D$, then $D$ can contain neither a circle-like dual curve nor two dual curves that intersect each other twice.
\end{corollary}

Reducing the number of triangles instead of the number of squares yields the following.

\begin{proposition}[{\cite[proof of Proposition 3.2.4]{streiff2026wordproblemintraags}}]
    \label{propnohomtrivcircleoverq}
    Let $D$ be a diagram over $\mathcal{Q}$ that contains a dual curve $\gamma$ crossing a triangle, and which contains a homotopically trivial embedded circle (within $D$). Then there exists a diagram $D'$, obtained from $D$ through a finite sequence of flips and triangle reductions, such that the following hold:
    \begin{enumerate}[label=(\roman*), font=\normalfont]
        \item $D$ and $D'$ have the same boundary label,
        \item $\Area(D') \leq \Area(D) - 2$, and
        \item pairs of edges on the boundary of $D'$ that are crossed by a common dual curve of $D'$ are precisely those pairs of edges on the boundary of $D$ that are crossed by a common dual curve of $D$.
    \end{enumerate}
\end{proposition}

\begin{corollary}[{\cite[Proposition 3.2.4]{streiff2026wordproblemintraags}}]
    \label{cornohomtrivcircleoverq}
    Let $D$ be a diagram over $\mathcal{Q}$ that contains a minimal number of triangles among all diagrams with the same boundary label. Let $\gamma$ be a dual curve in $D$. If $\gamma$ crosses a triangle, it cannot contain a (within $D$) homotopically trivial embedded circle.
\end{corollary}


\subsection{Words}

We now turn our attention to words and normal forms in T-RAAGs. The central concept here is that of a \emph{reduced word}. Much like in the previous section, where we examined diagrams with respect to two different presentations, we now consider two types of words: words over $(V^\pm)^*$ and words over the set of powers of the generators. We refer to the former as words over \emph{letters}, and the latter as words over \emph{syllables}.
We begin with words over $(V^\pm)^*$.

\begin{notation}
    For $v \in V$ we write $\langle v \rangle$ for the set $\{v^a \, | \, a \in \mathbb{Z}_{\neq 0}\}$.
\end{notation}

\begin{definition}[Star of a vertex]
     Let $v \in V$ and $A \subset V$.
     \begin{enumerate}[label=(\roman*), font=\normalfont]
        \item We define 
        $$
        \St(v) = \left\{u \in V \,|\, \{u,v\} \in E\right\} \cup \{ v\} \quad \text{and} \quad \St(A) = \bigcap_{v\in A} \St(v).
        $$ 
        \item Let further $S_v = \bigcup_{v \in \St(v)} \langle v \rangle$ and $S_A = \bigcup_{v \in \St(A)} \langle v \rangle$.
     \end{enumerate}
\end{definition}

\begin{definition}[Words over $V^\pm$]
    Any element $g \in T(\Gamma)$ can be written as a word over $V^\pm$: 
    $$
    g =_{T(\Gamma)} v_1 \dots v_n \in (V^\pm)^*
    $$
    Each $v_i \in V^\pm$ is called a \emph{letter}. The number of letters in the word $w = v_1 \dots v_n$ is called the \emph{word length}; it is denoted by $l(w)$.
    \begin{enumerate}[label=(\roman*), font=\normalfont]
        \item The \emph{support} of $w$ is defined as 
        $$
        \supp(w) = \{v \in V \, | \, \text{ there is an }i \in \{1,\dots,n\} \text{ such that }v_i = v^\epsilon \text{ for an } \epsilon \in \{-1,1\}\}.
        $$ 
        \item For $1 \leq i < j \leq n$, we say letters $v_i$ and $v_j$ \emph{can be joined} if 
        \begin{enumerate}[label=(\alph*), font=\normalfont]
            \item we have $\{u_i\} = \supp(v_i) = \supp(v_j) = \{u_j\}$ for $u_i = u_j \in V$, and
            \item we have $u_k \in \St(u_i)$ for every $k \in \{i + 1, \dots ,j - 1\}$, and
            \item the cardinality of 
            $$
            \{k \; | \; k \in \{i+1,...,j-1\}, \; \{u_k,u_i\} \in D, \text{ and } o( \{u_k,u_i\}) = u_i \}
            $$ 
            is odd if $v_i = v_j$ and even if $v_i = v_j \mo$.
        \end{enumerate}
        \item The word $w$ is \emph{reduced} if it is empty or if no two letters in it can be joined.
    \end{enumerate}
\end{definition}

However, we do not wish to consider only words over $V^\pm$; at times, we want to group generators into words over \emph{syllables}:

\begin{definition}[Words over $S$]
    \label{defsyllables}
    Any $g \in T(\Gamma)$ can be written as a word over $S := \bigcup_{v\in V} \langle v \rangle$: 
    $$
    g =_{T(\Gamma)} w_1 \dots w_n \in S^*
    $$ 
    where each $w_i = v_i^{a_i}\in \langle v_i \rangle$ for some $v_i \in V$, $a_i \in \mathbb{Z}_{\neq 0}$.
    Each $w_i \in S$ is called \emph{syllable}. The number of syllables in the word $w = v_1 \dots v_n$ is called the \emph{syllable length}; it is denoted by $\lambda(w)$.
    \begin{enumerate}[label=(\roman*), font=\normalfont]
        \item We define the \emph{support} of $w$ as 
        $$
        \supp(w) = \{v \in V \, | \, \text{ there is an }i \in \{1,\dots,n\} \text{ such that }w_i = v^a \text{ for an }a \in \mathbb{Z}_{\neq 0}\}.
        $$ 
        \item For $1 \leq i < j \leq n$, syllables $w_i$ and $w_j$ \emph{can be joined} if $\supp(w_i) = \supp(w_j)$ and for every $k \in \{i + 1, \dots ,j - 1\}$ we have $\supp(w_k) \subset \St(\supp(w_i))$.
        \item The word $w = w_1 \dots w_n \in S^*$ is \emph{reduced} if it is empty or if no syllables in it can be joined.
    \end{enumerate}
\end{definition}

\begin{remark}
\label{rem(red)wordsovervvs(reduced)wordsovers}
    The notions of a reduced word over $V^\pm$ and $S$ are not equivalent: The word $aba$ in the free abelian group generated by $a$ and $b$ is reduced as a word over $\{a,b\}^\pm$ but cannot be written as a reduced word over $\langle a \rangle \cup \langle b \rangle$ (unless one applies commutator or Klein relations).
    
    On the other hand, the (canonical) word over $V^\pm$ that can be obtained from a reduced word over $S$ by splitting every syllable into its standard generators is reduced.
    
    When we write $l(w)$ for $w \in S^*$, we mean the word length of the corresponding canonical word over $V^\pm$. The support of a word does not depend on whether we view the word as a word over $V^\pm$ or $S$. Unless it is clear from the context, we will always specify whether we are working with words over $V^\pm$ or $S$.
\end{remark}

We now define a function that tracks the changing powers of generators within a word as syllables move past one another, i.e. when we apply commutation relations $a^n b^m =_{T(\Gamma)} b^m a^n$ or Klein relations $a^n b^m =_{T(\Gamma)} b^m a^{(-1)^m n}$, where $a,b \in V$ and $n,m \in \mathbb{Z}_{\neq 0}$. This function was first defined in an article by Foniqi and Crowe \cite[Definition 2.19]{crowe2025conjugacyproblemtraags}.

\begin{definition}[The function $\varphi_u$]
    \label{defphitraags}
    Let $v \in V$.
    \begin{enumerate}[label=(\roman*), font=\normalfont]
        \item Define $\varphi_v: \St(v)^{\pm 1} \rightarrow \St(v)^{\pm 1}$, so that for $x \in \St(v)$ and $\epsilon \in \{-1,1\}$, we map 
        $$ x^\epsilon \mapsto
        \begin{cases}
            x^\epsilon & \text{if } x = v, \text{ or } [v,x] \in E, \text{ or } [v,x \rangle \in E \\
            x^{-\epsilon} & \text{if } [x,v \rangle \in E.
        \end{cases}$$
        Further, define $\varphi_{v \mo} := \varphi_v$.
        \item If $w = x^a = (x^{\epsilon})^{|a|} \in \langle x \rangle$ for $x \in \St(v)$, $a \in \mathbb{Z}_{\neq 0}$ and $\epsilon \in \{-1,1\}$, define 
        $$
        \varphi_{v} = \varphi_{v^{-1}} : \langle x \rangle \rightarrow \langle x \rangle, \quad w \mapsto (\varphi_{v}(x^\epsilon))^{|a|}.
        $$
        Further, if $w = w_1 \dots w_n \in S_v^*$, define $$\varphi_{v} = \varphi_{v^{-1}} : S_v^* \rightarrow S_v^*, \quad w \mapsto \varphi_{v}(w_1) \dots \varphi_{v}(w_n).$$
        \item If now $u = v^a = (v^\epsilon)^{|a|} \in \langle v \rangle$ for $a \in \mathbb{Z}_{\neq 0}$ and $\epsilon \in \{-1, 1\}$, define 
        $$
        \varphi_u: S_v^* \rightarrow S_v^*, \quad w \mapsto \underbrace{(\varphi_{v^\epsilon} \circ \dots \circ \varphi_{v^\epsilon})}_{|a| \text{ times}} (w) .
        $$
        Finally, if $u = v_1 \dots v_n \in S^*$, and $S_{\supp(u)} \neq \emptyset$, define 
        $$
        \varphi_u: S_{\supp(u)}^* \rightarrow S_{\supp(u)}^*, \quad w \mapsto (\varphi_{v_1} \circ \dots \circ \varphi_{v_n})(w).
        $$
        \item We say $\varphi_{u}(w)$ \emph{is defined} if $w \in S_{\supp(u)}^*$ for words $u,w \in S^*$.
    \end{enumerate}
\end{definition}

\begin{remark}
    The condition $w \in S_{\supp(u)}^*$ is equivalent to the following: 
    For all pairs $(s,t)$ with $s \in \supp(u)$ and $t \in \supp(w)$, either $\{s,t\} \in E$ or $s=t$ holds.
    Since this condition is symmetric, it is also equivalent to $u \in S_{\supp(w)}^*$; thus, $\varphi_{u}(w)$ is defined if and only if $\varphi_{w}(u)$ is.
\end{remark}

\begin{remark}
    \label{remphiforwordsovervpm}
    If we identify $v^1 \in S$ with $v \in V^\pm$ and $v^{-1} \in S$ with $v^{-1} \in V^\pm$, we see that $V^\pm \subset S$. By virtue of this inclusion, any word over $V^\pm$ can be interpreted as a word over $S$. In other words, every word over $V^\pm$ can be viewed as a word over $S$ in which each syllable consists of a single generator or its inverse.
    In particular, the mapping $\varphi$ for words over letters can be understood as a special case of the mapping $\varphi$ for words over syllables. We shall make use of this, without, however, explicitly restating the definition of $\varphi$. Specifically, the following lemma also applies to words over $V^\pm$.
\end{remark}

\begin{lemma}[{\cite[Lemma 2.5.8]{streiff2026wordproblemintraags}}]
\label{lemvarphidoesitsjob}
    Let $u,v \in S^*$ be words such that $\varphi_{u}(v)$ and $\varphi_{v}(u)$ are defined. Then 
    $
    uv =_{T(\Gamma)} \varphi_{u}(v) \varphi_{v}(u).
    $
\end{lemma}

\begin{remark}
    \label{rempropertiesofphi}
    Note that for words $w_1 \dots w_n$, $v_1 \dots v_m, u_1 \dots u_k \in S^*$ such that the following expressions are defined and for $\sigma \in \Sym(n)$, $\varphi$ satisfies the following properties:
    \begin{enumerate}[label=(\roman*), font=\normalfont]
        \item $\varphi_{\varphi_{u_1 \dots u_k}(w_1 \dots w_n)}(v_1 \dots v_m) = \varphi_{w_1 \dots w_n}(v_1 \dots v_m)$
        \item $\varphi_{w_1 \dots w_n}^2(v_1 \dots v_m) = v_1 \dots v_m$
        \item $\varphi_{w_1 \dots w_n}(v_1 \dots v_m) =\varphi_{w_{\sigma(1)} \dots w_{\sigma(n)}}(v_1 \dots v_m)$
    \end{enumerate}
\end{remark}

\begin{definition}[Shuffling of syllables]
    We define $\cong$ as the equivalence relation on words over $S$ generated by
    $$
    w_1\dots w_{i-1} w_i w_{i+1} w_{i+2} \dots w_r \cong w_1 \dots w_{i-1} \varphi_{w_i}(w_{i+1}) \varphi_{w_{i+1}}(w_i) w_{i+2} \dots w_r,
    $$
    provided that $\varphi_{w_i}(w_{i+1})$ and $\varphi_{w_{i+1}}(w_i)$ are defined. We refer to this relation as \emph{shuffling of syllables}.
    The same relation, applied instead to words over $V^\pm$ (see Remark \ref{remphiforwordsovervpm}), is referred to as \emph{shuffling of letters}.
\end{definition}

\subsection{Previous results} \label{subsec1.2}

In this subsection we collect some results about diagrams over $\mathcal{Q}_{\std}$ and $\mathcal{Q}$ as well as the word problem in T-RAAGs. We start with the results about diagrams.

\begin{lemma}[{\cite[Lemma 3.1.1]{streiff2026wordproblemintraags}}]
    \label{lemreducedwordsovervindiagrams}
    Let $D$ be a van Kampen diagram over $\mathcal{Q}_{\std}$. Let $\sigma$ be a subpath of the boundary cycle of $D$ that is labeled by a reduced word. Then every dual curve of $D$ intersects the path $\sigma$ at most once.
\end{lemma}

The lemma can also be reformulated for reduced words over $S$.

\begin{lemma}[{\cite[Lemma 3.2.1]{streiff2026wordproblemintraags}}]
    \label{lemreducedwordsindiagramsoverq}
    Let $D$ be a van Kampen diagram over $\mathcal{Q}$. Let $\sigma$ be a subpath of the boundary cycle of $D$ that is labeled by a reduced word. Then every dual curve of $D$ intersects the path $\sigma$ at most once.
\end{lemma}

Keeping these two perspectives, one can state the following theorems, first for words over $V^\pm$ and then for words over $S$.

\begin{theorem}[{\cite[Theorem 3.1.2]{streiff2026wordproblemintraags}}]
\label{thmreducedminimalwordlength}
    Let $w \in (V^\pm)^*$ be a word representing $g \in T(\Gamma)$. Then $w$ is reduced if and only if it has minimal word length among all words that represent $g$.
\end{theorem}

\begin{corollary}
\label{corwordproblemintraagsoverv}
    The word problem for T-RAAGs is solvable.
\end{corollary}
\begin{proof}
    Let $w = v_1 \dots v_n \in (V^\pm)^*$ be a word representing an element $g \in T(\Gamma)$. Iteratively join letters that can be joined, as well as freely reduce. Since each of these steps reduces the word length by $2$, the process terminates after a finite number of steps. This yields a reduced word $w'$ that represents $g$. By Theorem \ref{thmreducedminimalwordlength}, it follows that $l(w') = 0$ if and only if $g =_{T(\Gamma)} 1$.
\end{proof}

Theorem \ref{thmreducedminimalwordlength} can also be extended to obtain the following.

\begin{theorem}[{\cite[Theorem 3.1.4]{streiff2026wordproblemintraags}}]
\label{thmreducedwordsintraagsgeneratorshuffle}
    Every element $g \in T(\Gamma)$ can be represented by a reduced word $w = v_1 \dots v_n \in (V^\pm)^*$. Furthermore, if two reduced words $u, v \in (V^\pm)^*$ represent the same element $g$, then one word can be obtained from the other through a finite sequence of letter shuffles. In particular, $l(u) = l(v)$ holds.
\end{theorem}


As mentioned above, it is also possible to state the analogous theorems for words over $S$.

\begin{theorem}[{\cite[Theorem 3.2.7]{streiff2026wordproblemintraags}}]
\label{thmreducedminimalsylllength}
    Let $w \in S^*$ be a word representing $g \in T(\Gamma)$. Then $w$ is reduced if and only if it has minimal syllable length among all words that represent $g$.
\end{theorem}

\begin{corollary}
\label{corwordproblemintraags}
    The word problem for T-RAAGs is solvable.
\end{corollary}
\begin{proof}
    The algorithm functions exactly as in the previous corollary, with the difference that we shuffle, join, and delete syllables, rather than letters. Furthermore, we join any two consecutive syllables that share the same support into a single syllable. Theorem \ref{thmreducedminimalsylllength} then provides the necessary criterion for determining when a word in $T(\Gamma)$ is equal to $1$.
\end{proof}

The following can be found in the thesis by Foniqi \cite[Theorem 3.4.13]{foniqiartinandtwistedartingroups} and in an article by the author \cite{streiff2026wordproblemintraags}. In the former, the theorem is proven working with the words, whereas in the latter, the theorem is proven using van Kampen diagrams and the dual curves in them. 

\begin{theorem}[{\cite[Theorem 3.2.9]{streiff2026wordproblemintraags}}]
\label{thmreducedwordsintraagssyllshuffle}
    Every element $g \in T(\Gamma)$ can be represented by a reduced word $w = w_1 \dots w_n \in S^*$. Furthermore, if $u, v \in S^*$ are two reduced words representing the same element $g$, then one word can be obtained from the other through a finite sequence of syllable shuffles. In particular, $l(u) = l(v)$ and $\lambda(u) = \lambda(v)$ hold.
\end{theorem}

%% file: X_pictures/X3_diagram_basic_example.tex
\begin{overpic}[width=\linewidth]{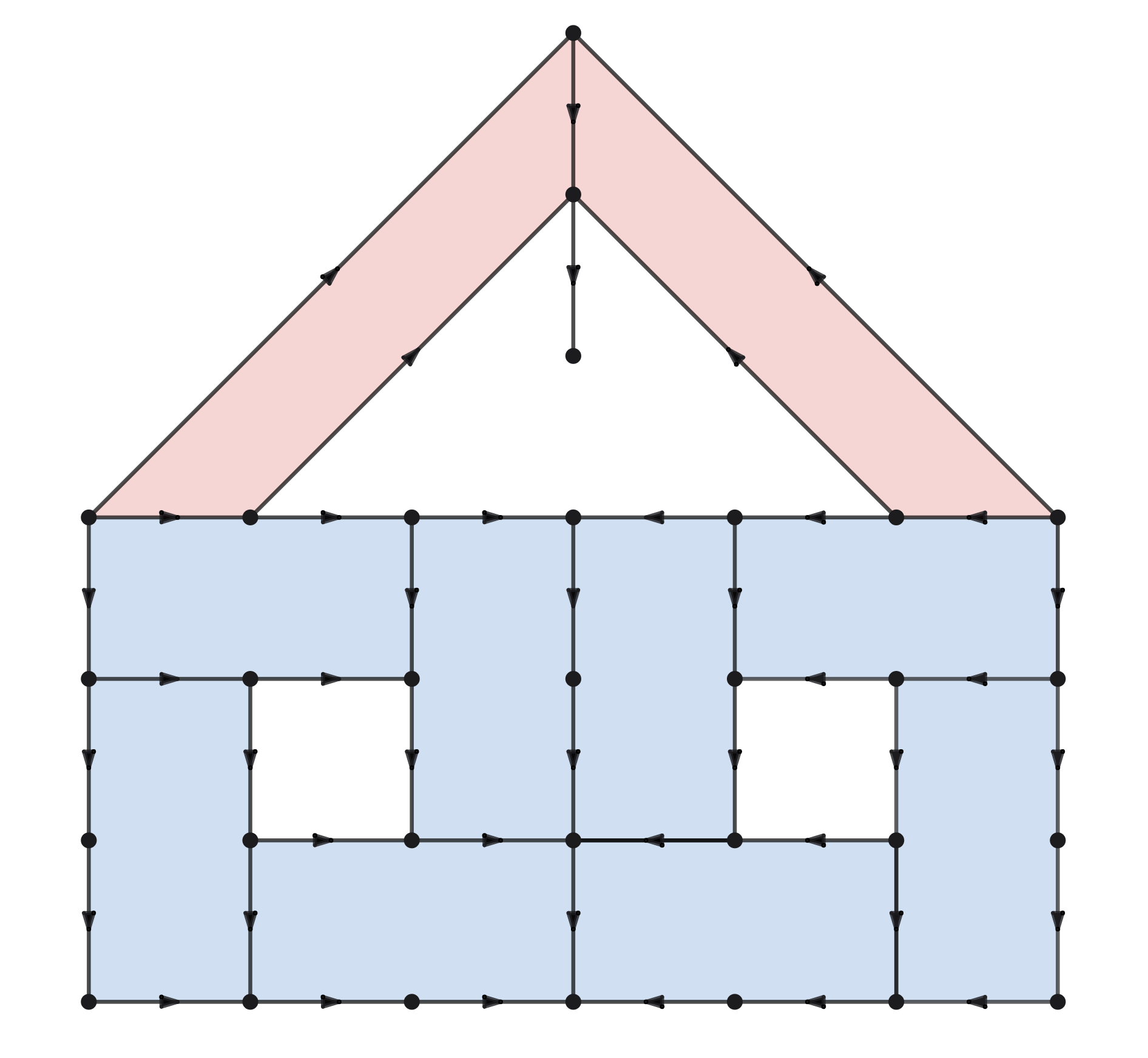}
            \put(-10, 28){$\Delta_1 = $}

            \put(13.4, 6.5){\footnotesize $c$}
            \put(27.5, 6.5){\footnotesize $c$}
            \put(41.6, 6.5){\footnotesize $b$}
            \put(55.7, 6.5){\footnotesize $b$}
            \put(69.8, 6.5){\footnotesize $c$}
            \put(83.9, 6.5){\footnotesize $c$}

            \put(4.5, 11){\footnotesize $b$}
            \put(18.6, 11){\footnotesize $b$}
            \put(46.8, 11){\footnotesize $c$}
            \put(75, 11){\footnotesize $b$}
            \put(89.1, 11){\footnotesize $b$}

            \put(27.5, 20.5){\footnotesize $c$}
            \put(41.6, 20.5){\footnotesize $b$}
            \put(55.7, 20.5){\footnotesize $b$}
            \put(69.8, 20.5){\footnotesize $c$}

            \put(4.5, 25){\footnotesize $c$}
            \put(18.6, 25){\footnotesize $c$}
            \put(32.7, 25){\footnotesize $c$}
            \put(46.8, 25){\footnotesize $c$}
            \put(60.9, 25){\footnotesize $c$}
            \put(75, 25){\footnotesize $c$}
            \put(89.1, 25){\footnotesize $c$}

            \put(13.4, 34.5){\footnotesize $b$}
            \put(27.5, 34.5){\footnotesize $c$}
            \put(69.8, 34.5){\footnotesize $c$}
            \put(83.9, 34.5){\footnotesize $b$}

            \put(4.5, 39){\footnotesize $c$}
            \put(32.7, 39){\footnotesize $b$}
            \put(46.8, 39){\footnotesize $b$}
            \put(60.9, 39){\footnotesize $b$}
            \put(89.1, 39){\footnotesize $c$}

            \put(13.4, 48.5){\footnotesize $b$}
            \put(27.5, 48.5){\footnotesize $c$}
            \put(41.6, 48.5){\footnotesize $c$}
            \put(55.7, 48.5){\footnotesize $c$}
            \put(69.8, 48.5){\footnotesize $c$}
            \put(83.9, 48.5){\footnotesize $b$}

            \put(27, 69.5){\footnotesize $a$}
            \put(34, 62.5){\footnotesize $a$}
            \put(64, 62.5){\footnotesize $a$}
            \put(71, 69.5){\footnotesize $a$}
            \put(46.8, 81.5){\footnotesize $b$}
            \put(46.8, 67.5){\footnotesize $c$}

        \end{overpic}

%% file: X_pictures/X1_van_Kampen_diagram_basic_example.tex
\begin{overpic}[width=\linewidth]{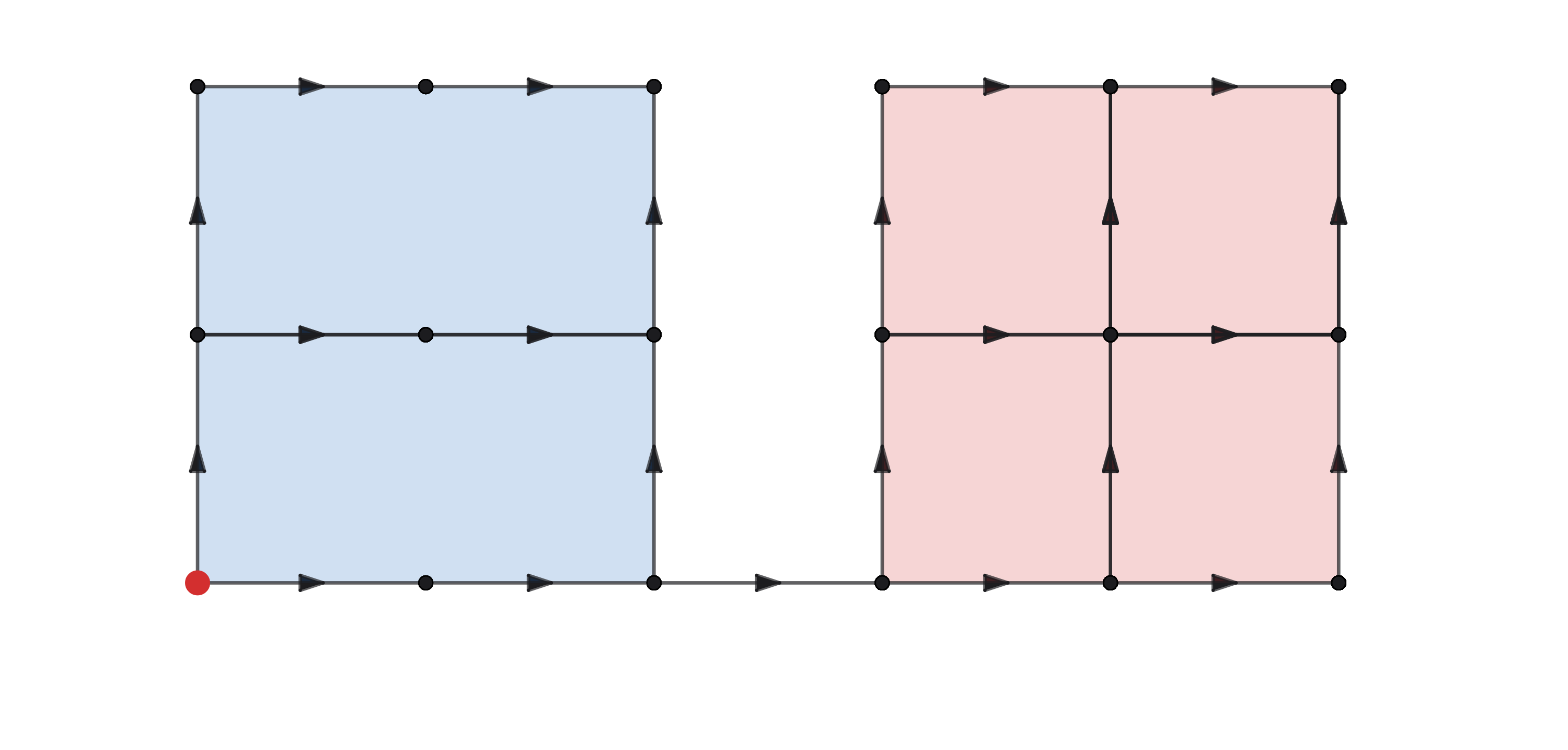}
            \put(-5, 25.5){$\Delta_2 = $}
            
            \put(18.8,12){\small $b$}
            \put(18.8,27.9){\small $b$}
            \put(18.8,43.7){\small $b$}
            
            \put(33.4,12){\small $c$}
            \put(33.4,27.9){\small $c$}
            \put(33.4,43.7){\small $c$}

            \put(48,12){\small $a$}
            
            \put(62.5,12){\small $a$}
            \put(62.5,27.9){\small $a$}
            \put(62.5,43.7){\small $a$}
            
            \put(77,12){\small $a$}
            \put(77,27.9){\small $a$}
            \put(77,43.7){\small $a$}
            
            \put(9.5,17.7){\small $c$}
            \put(9.5,33.5){\small $c$}

            \put(38.7,17.7){\small $b$}
            \put(38.7,33.5){\small $b$}

            \put(53.3,17.7){\small $b$}
            \put(53.3,33.5){\small $b$}

            \put(67.8,17.7){\small $b$}
            \put(67.8,33.5){\small $b$}

            \put(82.3,17.7){\small $b$}
            \put(82.3,33.5){\small $b$}
        \end{overpic}

%% file: X_pictures/X2_annular_diagram_basic_example.tex
\begin{overpic}[width=\linewidth]{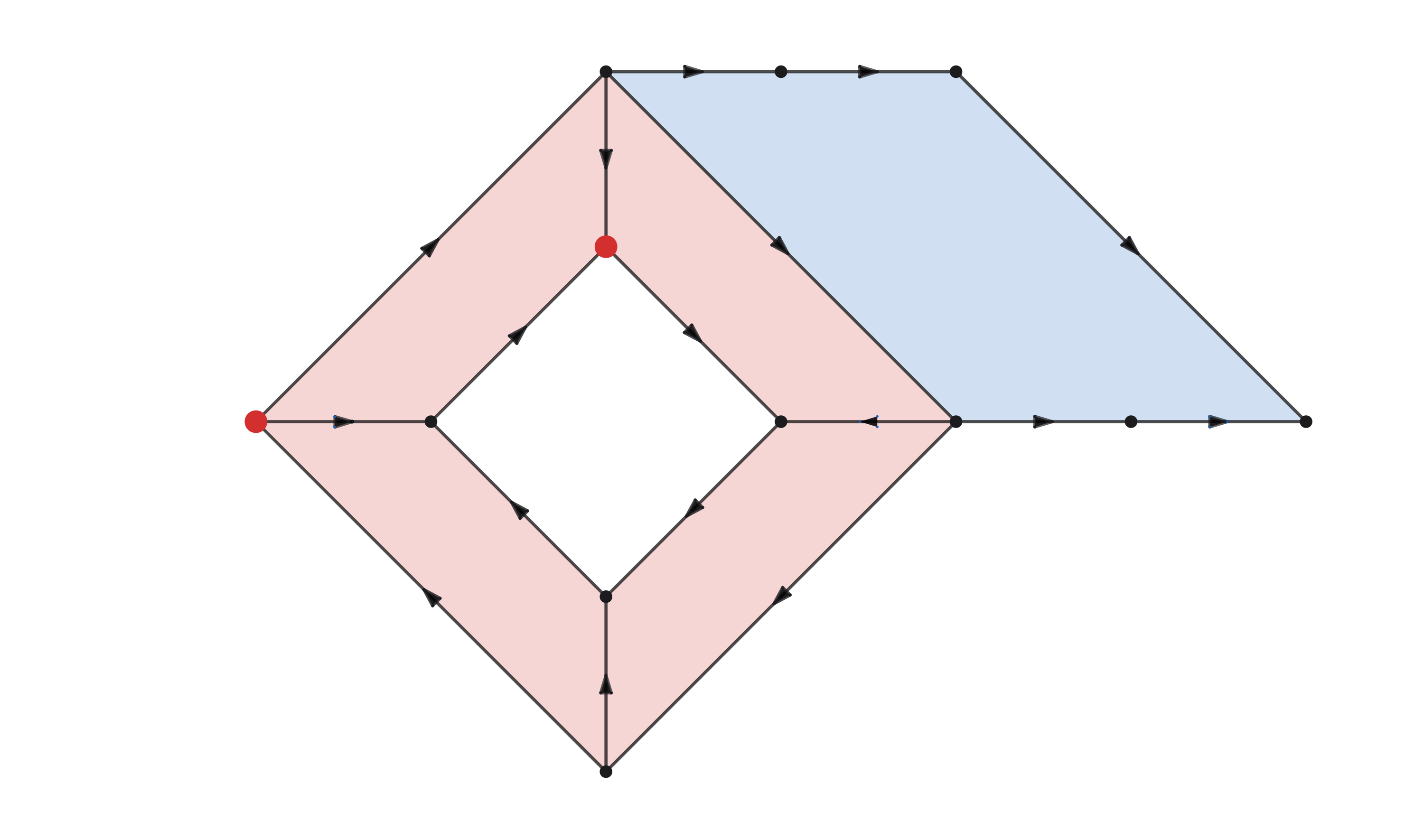}
            \put(0, 28){$\Delta_3 = $}
            
            \put(29, 19.5){\small $b$}
            \put(29, 43.5){\small $b$}
            \put(54, 19.5){\small $b$}
            \put(54, 43.5){\small $b$}

            \put(78.5, 43.5){\small $c$}

            \put(35, 25.5){\small $b$}
            \put(35, 37.5){\small $b$}
            \put(48, 25.5){\small $b$}
            \put(48, 37.5){\small $b$}

            \put(23, 30.5){\small $a$}
            \put(60, 30.5){\small $a$}
            \put(72, 30.5){\small $c$}
            \put(84.5, 30.5){\small $b$}

            \put(47.5, 55){\small $c$}
            \put(60, 55){\small $b$}

            \put(39.5, 47){\small $a$}
            \put(39.5, 10){\small $a$}
        \end{overpic}

%% file: X_pictures/X4_dual_curves_1.tex
\begin{overpic}[width=0.49\textwidth]{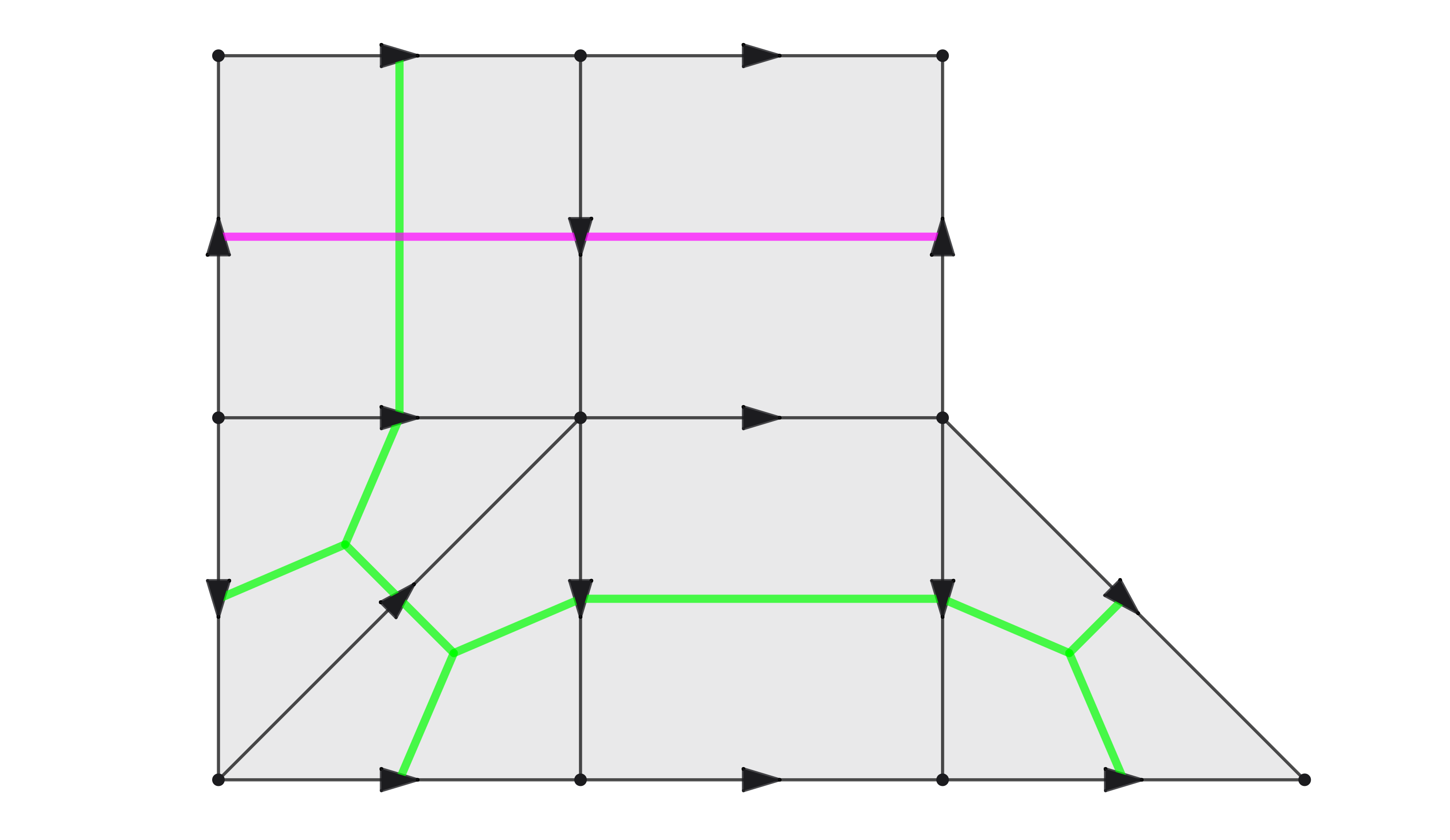}
            \put(0, 28){$\Delta_1 = $}

            \put(26, 6){\small $a^3$}
            \put(51, 6){\small $c$}
            \put(76, 6){\small $a^2$}
            
            \put(10, 16){\small $a^3$}
            \put(26, 19){\small $a^2$}
            \put(36, 16){\small $a$}
            \put(61, 16){\small $a$}
            \put(76, 19){\small $a^3$}

            \put(26, 31){\small $a^5$}
            \put(51, 31){\small $c$}

            \put(11, 40){\small $b$}
            \put(36, 40){\small $b$}
            \put(61, 40){\small $b$}

            \put(26, 56){\small $a^5$}
            \put(51, 56){\small $c$}

        \end{overpic}

%% file: X_pictures/X5_dual_curve_2.tex
\begin{overpic}[width=0.49\textwidth]{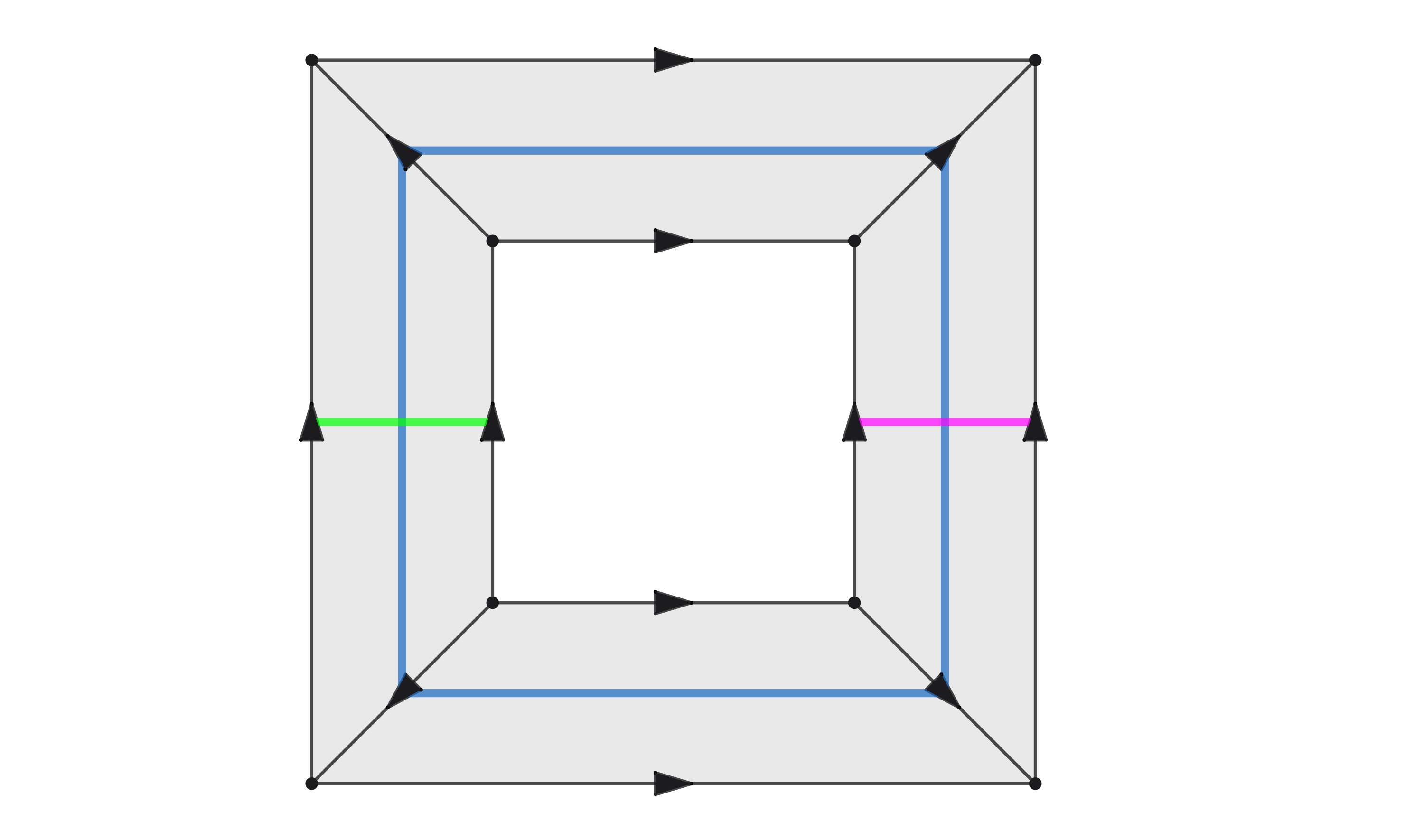}
            \put(0, 28){$\Delta_2 = $}
            
            \put(17, 28){\small $a$}
            \put(30, 28){\small $a$}
            \put(56, 28){\small $a$}
            \put(69, 28){\small $a$}

            \put(45.5, 6){\small $a$}
            \put(45.5, 18.5){\small $a$}
            \put(45.5, 44){\small $a$}
            \put(45.5, 56.5){\small $a$}

            \put(25.5, 11){\small $b$}
            \put(27, 50){\small $b$}
            \put(66.5, 11){\small $b$}
            \put(65, 50){\small $b$}
        \end{overpic}

%% file: X_pictures/X6_hexagonal_move.tex
\begin{overpic}[width=0.49\textwidth]{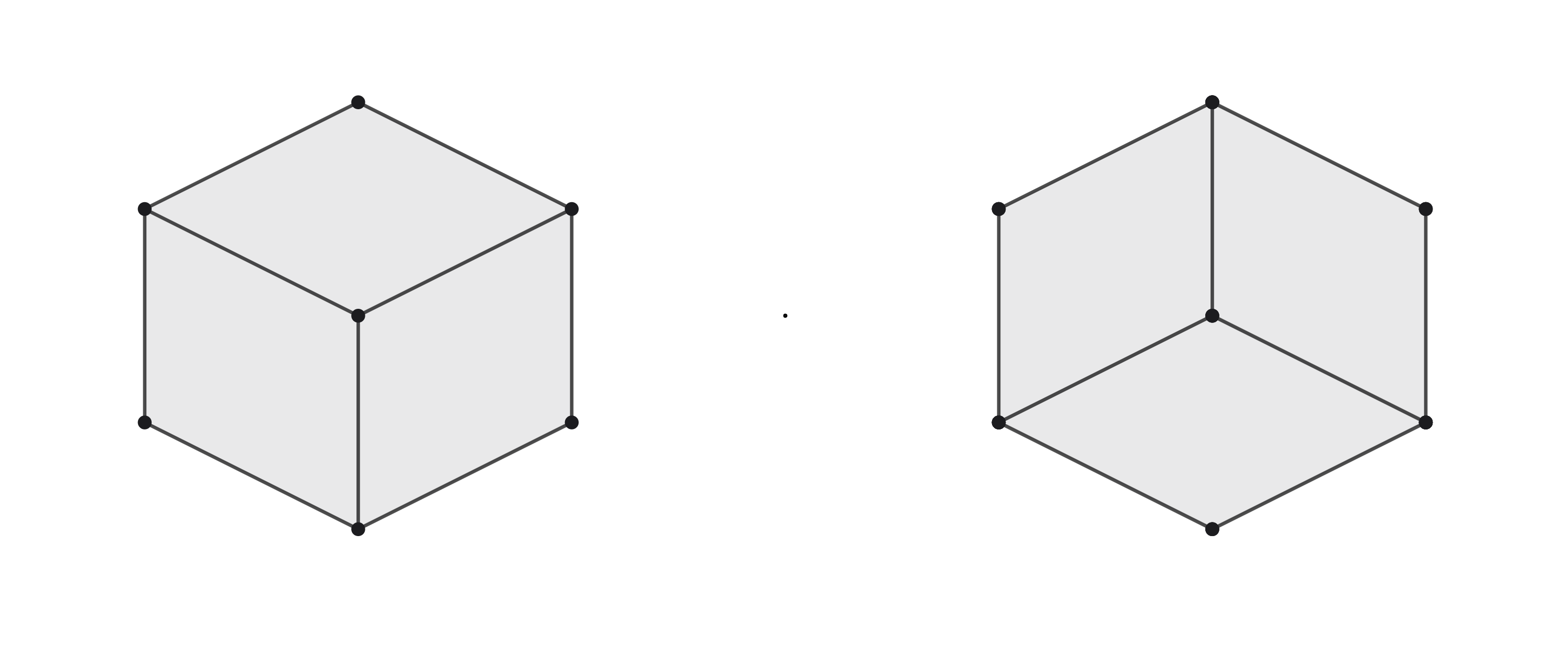}
            \put(-5, 20.8){(i)}
            \put(45.5, 20.9){$\longleftrightarrow$}

            \put(7, 20.8){\tiny $a$}
            \put(20.5, 14){\tiny $a$}
            \put(34, 20.8){\tiny $a$}
            
            \put(15, 33){\tiny $b$}
            \put(29, 33){\tiny $c$}
            
            \put(15, 26.5){\tiny $c$}
            \put(29, 26.5){\tiny $b$}
            
            \put(15, 13){\tiny $c$}
            \put(29, 13){\tiny $b$}

            \put(61.5, 20.8){\tiny $a$}
            \put(75, 26){\tiny $a$}
            \put(88.5, 20.8){\tiny $a$}
            
            \put(69.5, 33){\tiny $b$}
            \put(83.5, 33){\tiny $c$}
            
            \put(69.5, 19.5){\tiny $b$}
            \put(83.5, 19.5){\tiny $c$}
            
            \put(69.5, 13){\tiny $c$}
            \put(83.5, 13){\tiny $b$}
\end{overpic}

%% file: X_pictures/X7_pentagonal_move.tex
\begin{overpic}[width=0.4\textwidth]{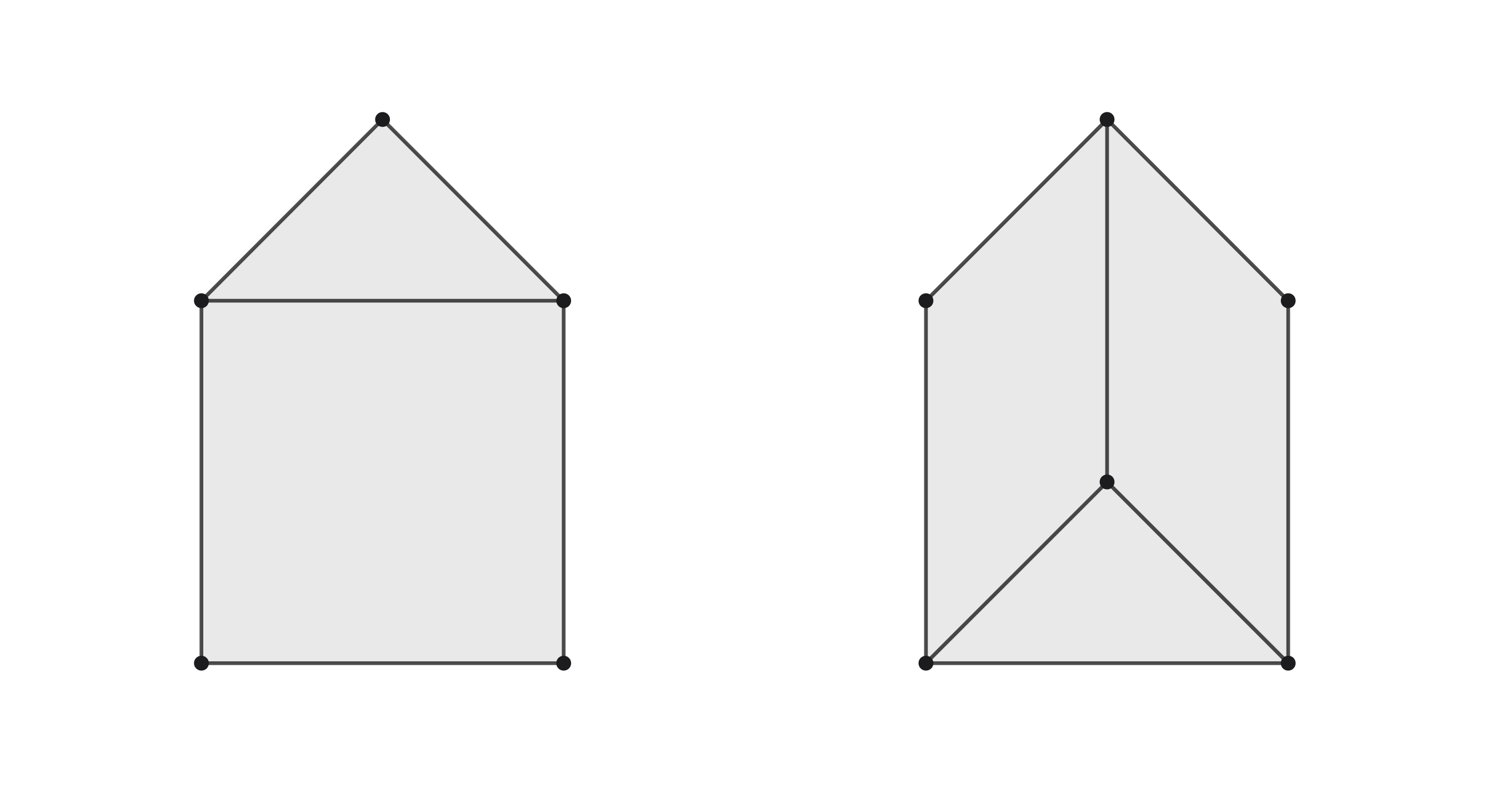}
            \put(-4, 20.8){(ii)}
            \put(43.5, 20.8){$\longleftrightarrow$}

            \put(10, 20.8){\tiny $d$}
            \put(34, 20.8){\tiny $d$}
            \put(24, 10.5){\tiny $c$}
            \put(17, 40){\tiny $a$}
            \put(31.5, 40){\tiny $b$}

            \put(24, 34.5){\tiny $c$}

            \put(58, 20.8){\tiny $d$}
            \put(82, 20.8){\tiny $d$}
            \put(72, 10.5){\tiny $c$}
            \put(65, 40){\tiny $a$}
            \put(79.5, 40){\tiny $b$}
            
            \put(70, 32.8){\tiny $d$}
            \put(65, 16){\tiny $a$}
            \put(79.5, 16){\tiny $b$}
\end{overpic}

%% file: X_pictures/X8_flip.tex
\begin{overpic}[width=0.4\textwidth]{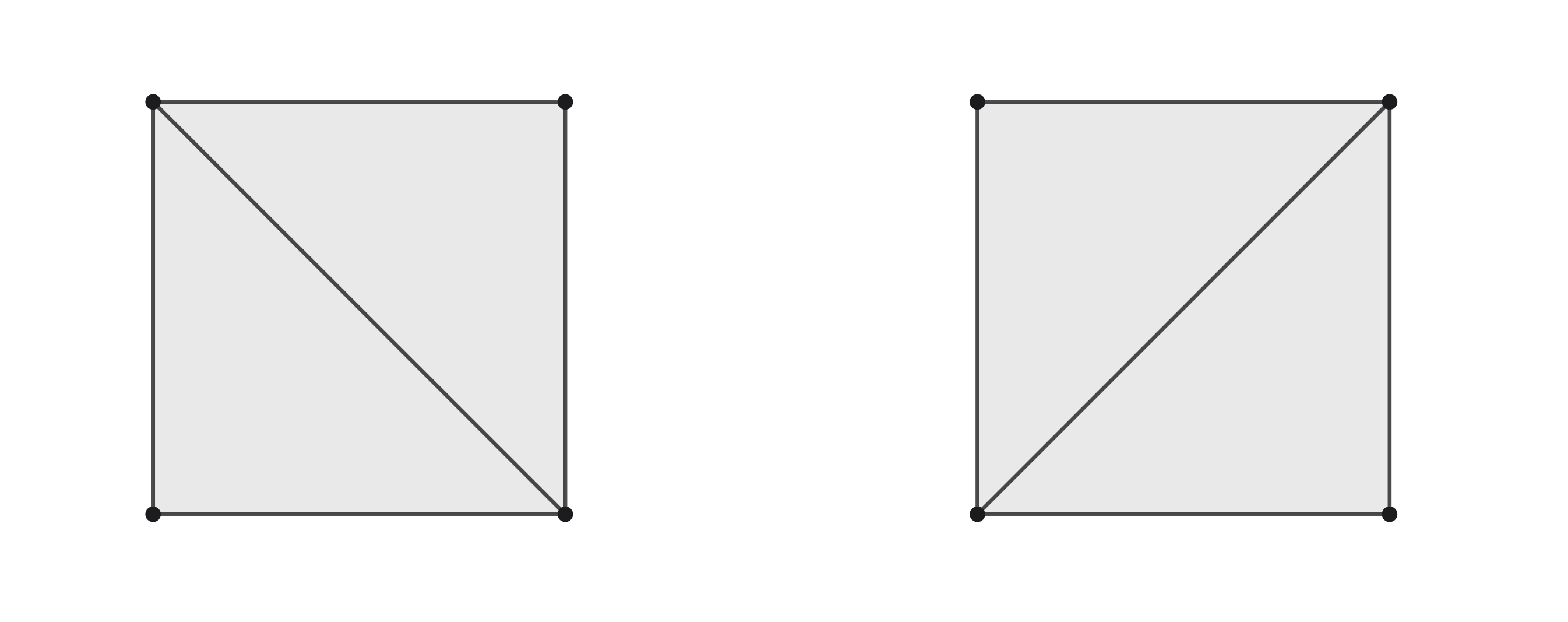}
            \put(-7, 19){(iii)}
            \put(43.5, 19){$\longleftrightarrow$}

            \put(7, 19){\tiny $b$}
            \put(33, 19){\tiny $e$}

            \put(22, 34){\tiny $d$}
            \put(22, 8){\tiny $a$}

            \put(22, 22){\tiny $c$}

            \put(59.5, 19){\tiny $b$}
            \put(85.5, 19){\tiny $e$}

            \put(74, 34){\tiny $d$}
            \put(74, 8){\tiny $a$}

            \put(74, 22){\tiny $c'$}
\end{overpic}

%% file: X_pictures/X9_square_reduction.tex
\begin{overpic}[width=0.49\textwidth]{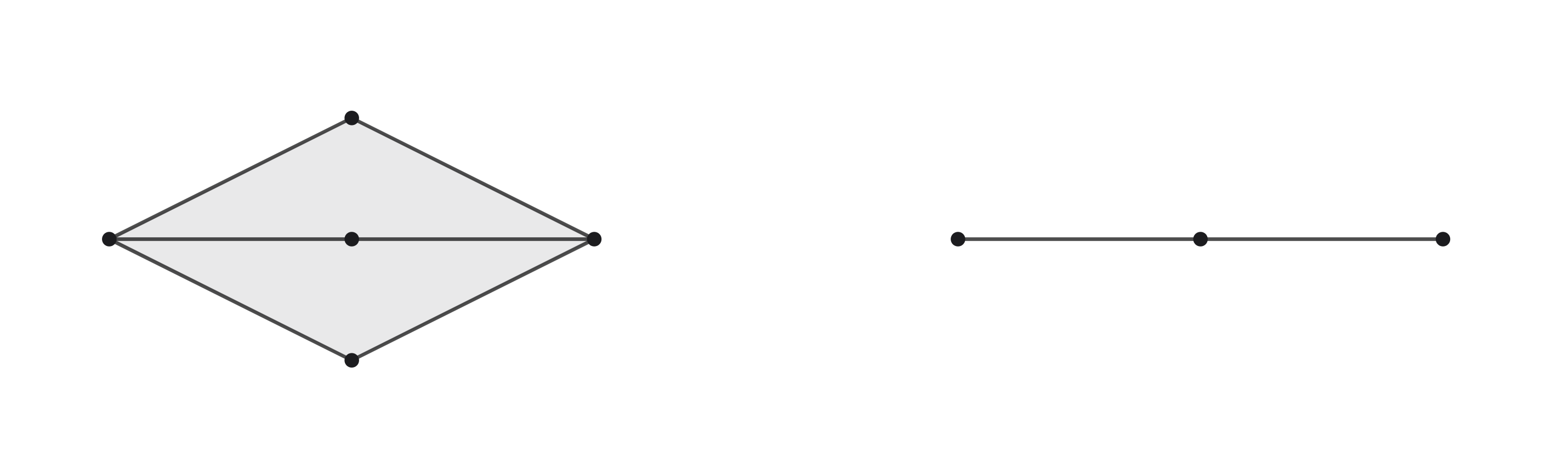}
            \put(-5, 14){(iv)}
            \put(45.5, 14){$\longrightarrow$}

            \put(14, 20){\tiny $a$}
            \put(14, 16){\tiny $b$}
            \put(14, 12){\tiny $a$}

            \put(29, 20){\tiny $b$}
            \put(29, 16){\tiny $a$}
            \put(29, 12){\tiny $b$}

            \put(68, 16){\tiny $a$}
            \put(83.5, 16){\tiny $b$}
\end{overpic}

%% file: X_pictures/X10_triangle_reduction.tex
\begin{overpic}[width=0.4\textwidth]{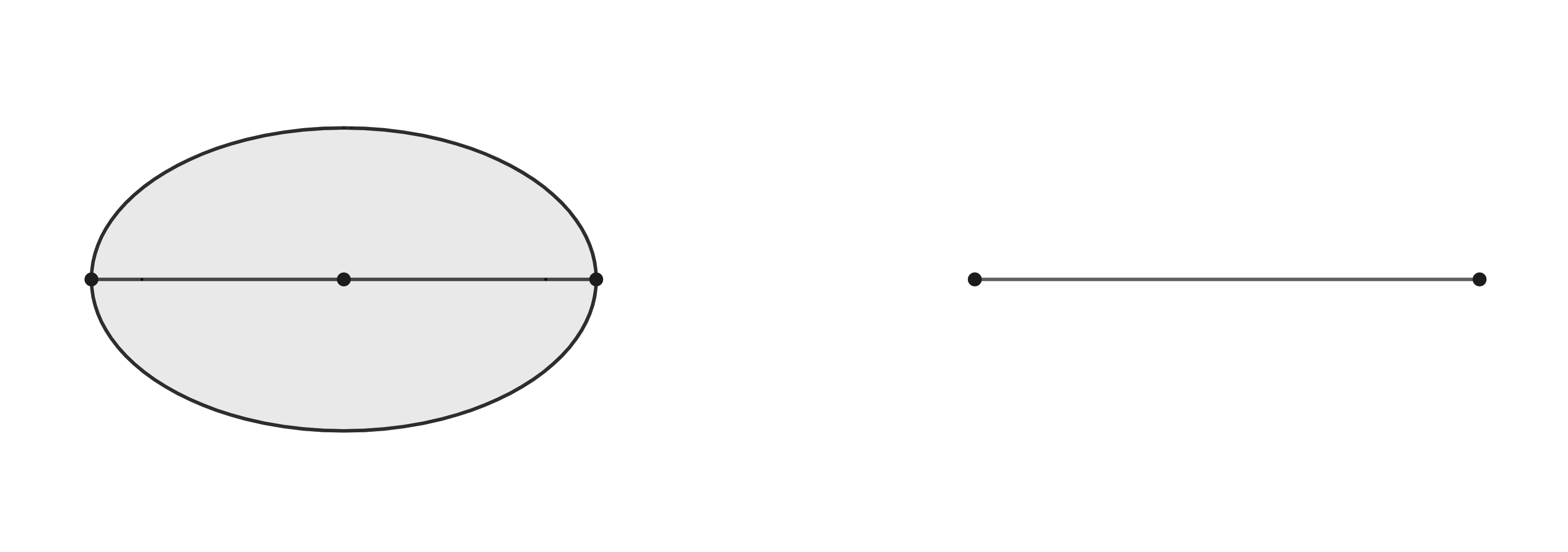}
            \put(-8, 16){(v)}
            \put(45, 16){$\longrightarrow$}

            \put(13, 18){\tiny $b$}
            \put(29, 18){\tiny $c$}
            \put(21, 27.5){\tiny $a$}
            \put(21, 8.5){\tiny $a$}

            \put(77, 18){\tiny $a$}
\end{overpic}

%% file: 1.2_Conjugacy_problem.tex
In this section, we discuss a concrete solution to the conjugacy problem in T-RAAGs. We will first give a solution for words over $V^\pm$ and then over $S$.

\subsection{\texorpdfstring{A solution to the conjugacy problem using $\mathcal{Q}_{\std}$}{A solution to the conjugacy problem using Qstd}}
\label{subsection3.1conjugacyproblemoverqstd}

We consider a special case of a word being reduced. We not only allow joining syllables and free reduction but also cyclic permutation.

\begin{definition}[Cyclically reduced word over $V^\pm$]
    \label{defcyclicallyreduced}
    Let $w \in (V^\pm)^*$ be a word. Then $w$ is \emph{cyclically reduced} if all cyclic permutations of $w$ are reduced. We say an element $g \in T(\Gamma)$ is \emph{cyclically reduced with respect to $V^\pm$} if either $g = 1$, or there exists a reduced word over $V^\pm$ representing $g$ which is cyclically reduced.
\end{definition}

For the next lemma, we follow a proof in an article by Foniqi and Crowe \cite[Lemma 3.2]{crowe2025conjugacyproblemtraags}.

\begin{lemma}
\label{lemallreducedwordsarecyclicallyreduced}
    Let $g \in T(\Gamma)$ and let $w = v_1 \dots v_n \in (V^\pm)^*$ be a reduced word representing $g$. If $w$ is cyclically reduced, then all reduced words representing $g$ are cyclically reduced.
\end{lemma}
\begin{proof}
    Suppose $w$ is cyclically reduced. Let $i \in \{1, \dots, n-1\}$ be chosen such that $(v_{i}, v_{i+1})$ can be shuffled, that is, $v_{i}v_{i+1} =_{T(\Gamma)} \varphi_{v_{i}}(v_{i+1})\varphi_{v_{i+1}}(v_{i})$. 
    To simplify the notation, we write $\varphi_{v_{i}}(v_{i+1}) = v'_{i+1}$ and $\varphi_{v_{i+1}}(v_{i}) = v'_{i}$. Consider the word 
    $$
    w' = v_{1}\dots v_{i-1}v'_{i+1}v'_{i}v_{i+2}\dots v_{n} =_{T(\Gamma)} w.
    $$
    Let $w'' \in (V^\pm)^*$ be a cyclic permutation of $w'$. There are three cases to examine:
    \begin{enumerate}[label=(\roman*), font=\normalfont]
        \item $w'' = v_{j+1}\dots v_{i-1}v'_{i+1}v'_{i}v_{i+2}\dots v_{n}v_{1}\dots v_{j}$, where $j < i$, 
        \item $w'' = v'_{i}v_{i+2}\dots v_{n}v_{1}\dots v_{i-1}v'_{i+1}$, and
        \item $w'' = v_{j+1}\dots v_{n}v_{1}\dots v_{i-1}v'_{i+1}v'_{i}v_{i+2}\dots v_{j}$, where $j > i$.
    \end{enumerate}
    If (i) holds, $w''$ can be rewritten as follows:
    \[ v = v_{j+1}\dots v_{i-1}v_{i}v_{i+1}v_{i+2}\dots v_{n}v_{1}\dots v_{j},
    \]
    which represents a cyclic permutation of $w$. Since $v$ is reduced by assumption, $w''$ must also be reduced, this follows from Theorem \ref{thmreducedminimalwordlength}. Case (iii) can be proven analogously.
    
    For (ii), we first note that the subword $v_{i+2} \dots  v_{n} v_{1} \dots v_{i-1}$ is reduced by assumption. Suppose $w''$ were not reduced. First, assume that the letter $v'_{i}$ could be joined with some letter $v_{k}$ for $k \in \{i+2, \dots, n\}$. If this were the case, then the letters $v_{i}$ and $v_{k}$ could have already been joined within $w$, which contradicts our assumption that $w$ is reduced. Similarly, suppose $v'_{i}$ could be joined with some letter $v_{l}$ for $l \in \{1, \dots, i-1\}$. Consider the word
    $$
    p = v_{i}v_{i+1}\dots v_{n}v_{1}\dots v_{i-1}.
    $$
    Our assumption implies that the letters $v_{i}$ and $v_{l}$ could be joined within $p$, a cyclic permutation of $w$. Since $w$ is cyclically reduced, $p$ is also reduced, which again leads to a contradiction.
    
    An analogous argument shows that the letter $v'_{i+1}$ cannot be joined with any letter $v_{s}$ (where $s \in \{1, \dots, i-1, i+2, \dots, n\}$). Furthermore, the letters $v'_{i}$ and $v'_{i+1}$ cannot be joined; for otherwise they would have the same support, meaning $v_i = v_i'$ and $v_{i+1} = v_{i+1}'$, and they could be joined in $v_{i+1} \dots v_n v_1 \dots v_i$ (a cyclic permutation of $w$). This also leads to a contradiction.

    We have thus shown that the property of being cyclically reduced is preserved under letter shuffling. Consequently, according to Theorem \ref{thmreducedwordsintraagsgeneratorshuffle}, all reduced words representing $g$ are cyclically reduced. 
\end{proof}

In particular, for an element in $T(\Gamma)$, it is equivalent to say that some and that any reduced word over $V^\pm$ representing $g$ is cyclically reduced.

The following lemma and definition are formulated for words over $S$ but can also be understood for words over $V^\pm$ by Remark \ref{remphiforwordsovervpm}.

\begin{lemma}
\label{lemFCPphicyclicpermutation}
    Let $w, v \in S^*$ be words such that $\varphi_v(w)$ and $\varphi_w(v)$ are defined. Then $\varphi_w(v) = v$ implies that $w \sim \varphi_v(w)$.
\end{lemma}
\begin{proof}
    We have that $vwv \mo =_{T(\Gamma)} \varphi_v(w) \varphi_w(v) v\mo = \varphi_v(w) v v\mo  =_{T(\Gamma)} \varphi_v(w).$
\end{proof}

\begin{remark}
    Note that the reverse implication of the lemma does not necessarily hold. Take, for example, the mixed graph $\Gamma$ to be the star on six vertices and so that all edges are undirected but one edge is oriented from the center of the star to the leaf. Take as generators $s$ for the vertex in the center and generators $a,b,c,d,e$ for the leafs. Now consider the words $w = abcde$ and $v = s$. Then $\varphi_v(w)$ and $\varphi_w(v)$ are defined and $w = \varphi_{v}(w)$, so in particular $w \sim \varphi_{v}(w)$. But we also have $\varphi_w(v) = \varphi_{abcde}(s) = s^{-1} = v^{-1}$.
\end{remark}

In RAAGs it is well known \cite[Lemma 2.9]{CrispGodelleWiest2009} that two cyclically reduced words are conjugate if and only if they differ by a sequence of letter shuffles and cyclic permutations. We will see that for T-RAAGs, there is the following third way in which two elements can be conjugate. It has first been defined in an article by Crowe and Foniqi \cite[Lemma 2.29]{crowe2025conjugacyproblemtraags}.

\begin{definition}[FCP $\varphi$-cyclic permutation]
    \label{deffcpphicyclilcpermutation}
    Let $u, v \in S^*$. We say that $u$ is a \emph{full conjugation preserving (FCP) $\varphi$-cyclic permutation of $v$} if there exists an $s \in V$ such that $u = \varphi_s(v)$ and $\varphi_v(s) = s$. In particular, by Lemma \ref{lemFCPphicyclicpermutation}, the relation $v \sim u$ holds.
\end{definition}

\begin{example}
    Consider $T(\Gamma) = \Gp{a,b}{abab^{-1}}$. Then we have 
    $$
    bab^{-1} = \varphi_b(a) \varphi_a(b) b^{-1} = a \mo b b \mo = a \mo,
    $$
    so $a$ is conjugate to its inverse. In fact, this holds for all powers of $a$ in $T(\Gamma)$: It is $\varphi_b(a^n) = a^{-n}$ and $\varphi_{a^n}(b) = b$, so $a^n$ is an FCP $\varphi$-cyclic permutation of its inverse for all $n \in \mathbb{Z}$.
\end{example}

For the rest of the subsection we will consider words over $V^\pm$. We start by studying dual curves in diagrams over $\mathcal{Q}_{\std}$.

\begin{proposition}
    \label{propdualcurvesinannulardiagrams}
    Let $w,v \in (V^\pm)^*$ be cyclically reduced words that are conjugate in $T(\Gamma)$. Let further $D$ be a minimal-area annular diagram over $\mathcal{Q}_{\std}$ with boundary label $(w,v)$. Then every dual curve in $D$ is either a segment-like dual curve intersecting both $\partial_{\out}D$ and $\partial_{\inn}D$, or a circle-like dual curve that is not homotopically trivial in $D$ and does not intersect another circle-like dual curve.
\end{proposition}
\begin{proof}
    It follows from Proposition \ref{propannulardiagramiffconjugate} that such a diagram exists. We also know from Corollary \ref{cordualcurvesintraags} that dual curves in diagrams over $\mathcal{Q}_{\std}$ are either segment-like or circle-like. For an illustration of the following arguments, see Figure \ref{fig:dualcurvesinannulardiagrams}. 

\begin{figure}[H]
    \centering
    \input{X_pictures/X24_cutting_a_diagram_a}
    \raisebox{3mm}{\input{X_pictures/X25_cutting_a_diagram_b}}
    \hspace{-0.35cm}
    \raisebox{2.5mm}{\input{X_pictures/X26_cutting_a_diagram_c}}
    \caption{The three ways to cut the annular diagram $D$ to obtain a contradiction in the proof of Proposition \ref{propdualcurvesinannulardiagrams}. Here we have $w = w'$ and $v = v'$.}
    \label{fig:dualcurvesinannulardiagrams}
\end{figure}
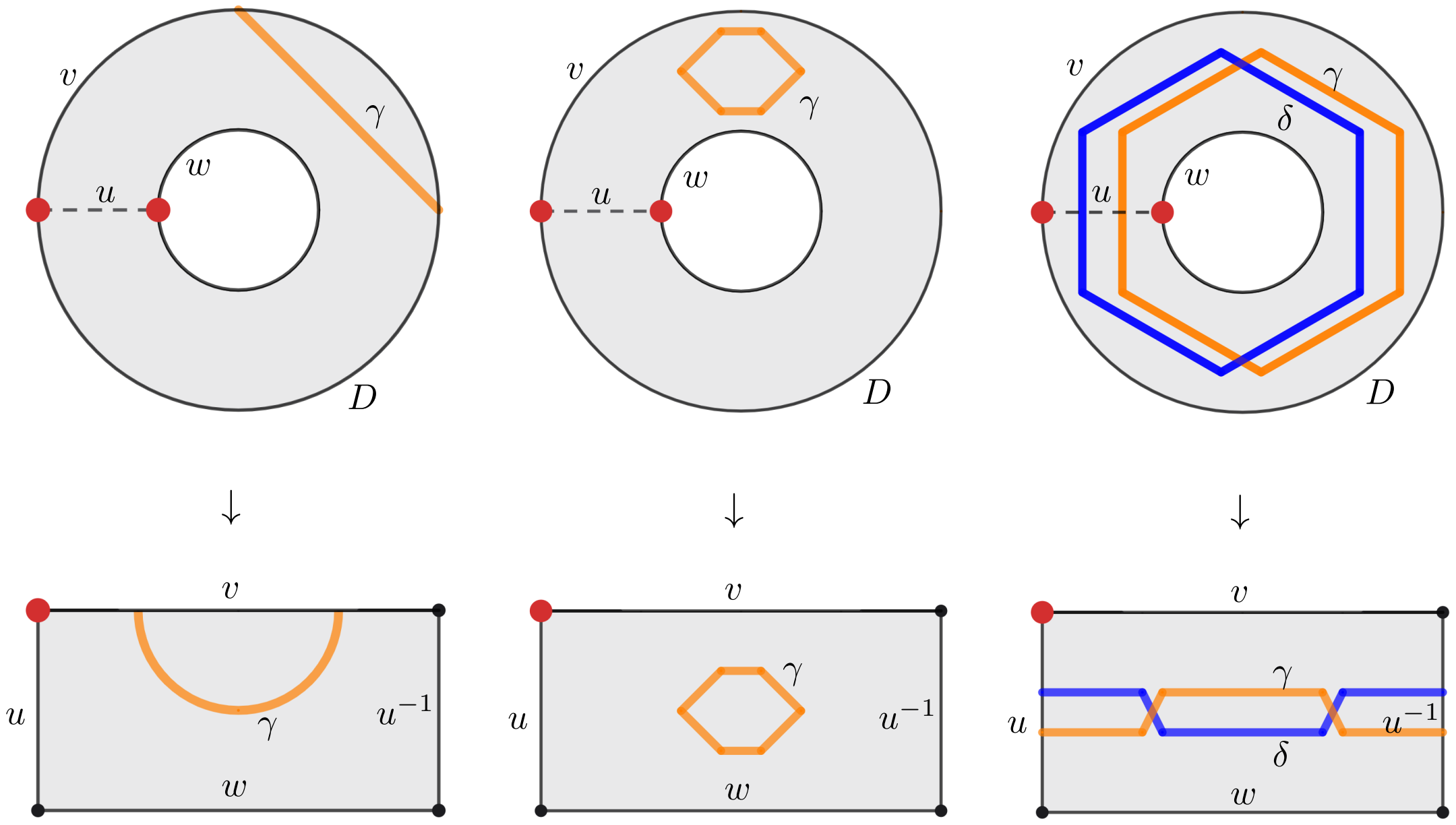
    
    First, consider a segment-like dual curve $\gamma$ in $D$. 
    \begin{claim}
        $\gamma$ cannot intersect $\partial_{\inn}D$ or $\partial_{\out}D$ twice.
    \end{claim}
    Without loss of generality, we may assume that $\gamma$ intersects $\partial_{\out}D$ twice. Then, $\gamma$ splits $\partial_{\out}D$ into two components $C_1,C_2$. By Corollary \ref{cordualcurvesdontselfintersect} $\gamma$ does not self intersect, hence we can apply the Jordan Curve Theorem, to obtain that $\mathbb{R}^2 \setminus (\gamma \cup C_i)$ for $i \in \{1,2\}$ contains exactly two path-connected components. Choose $i$ such that one of these path-connected components is contained in $D$ and contains both a vertex in $\partial_{\out}D$ in its boundary and every vertex in  $\partial_{\inn}D$. Hence, there exists a (continuous) path $\beta$ in $D$ that connects a vertex in $\partial_{\out}D$ to a vertex in $\partial_{\inn}D$ and does not cross $\gamma$. To see that we can choose this path to be in the $1$-skeleton of $D$ call the edges in the $1$-skeleton of $D$ \emph{forbidden} if they are crossed by $\gamma$ and \emph{allowed} else. We want to modify $\beta$ in every square of $D$ that it crosses such that it lies in the $1$-skeleton of $D$ and does not cross $\gamma$, i.e., it does not cross the midpoint of a forbidden edge. We call the new (continuous) path $\beta'$.
    
    Now, let $C$ be a square crossed by $\beta$. If $C$ does not contain a forbidden edge, we can choose one of the two segments in the boundary of $C$ that connect the two points where $\beta$ intersects the boundary of $C$ to be our new path $\beta'$ in this square. Note that by the definition of a dual curve, the only case left is when $C$ contains two forbidden edges. In this case $\beta$ cannot cross the two (opposite) allowed edges, as otherwise it would cross $\gamma$. So, if $\beta$ crosses a forbidden edge and an allowed edge or two forbidden edges, we choose the new part of $\beta'$ in $C$ to be the segment in the boundary of $C$ that (connects the two points where $\beta$ intersects the boundary of $C$ and) does not cross $\gamma$. This is possible because $\beta$ does not cross $\gamma$. It also follows from this fact that for two squares that share a forbidden edge that is crossed by $\beta$, the part of $\beta'$ that is contained in these two squares cannot cross $\gamma$. Hence, $\beta'$ lies in the $1$-skeleton of $D$ and does not cross $\gamma$. Thus, the path in the $1$-skeleton of $D$ defined by the vertices of $D$ that are crossed by $\beta'$ does not contain a forbidden edge and hence also does not cross $\gamma$, and intersects $\partial_{\inn}D$ and $\partial_{\out}D$ at a vertex.
    
    If we now cut the annular diagram along this path (i.e., we define a new diagram that is the same as $D$ but such that the squares that share an edge in the path are not identified along those edges), we obtain a minimal-area van Kampen diagram with boundary label $v'u\mo w'u$ for $u$ the word that reads along the chosen path and $v',w'$ cyclic permutations of $v$ and $w$, respectively. Further, this diagram contains a dual curve that intersects either the part of the boundary labeled by $w'$ or the part labeled by $v'$ twice. But as $w$ and $v$ are cyclically reduced, this contradicts Lemma \ref{lemreducedwordsovervindiagrams}. Hence, all segment-like dual curves intersect $\partial_{\out}D$ and $\partial_{\inn}D$ precisely once. 
    \\
    
    Now, assume that $\gamma$ is a circle-like dual curve. First, we want to see that $\gamma$ cannot be homotopically trivial. 
    By the Jordan Curve Theorem the complement of $\gamma$ in $\mathbb{R}^2$ contains exactly two path-connected components $B_1,B_2$. As $\gamma$ is homotopically trivial, one of the path-connected components contains both $\partial_{\out}D$ and $\partial_{\inn}D$. Hence, there exists a (continuous) path $\beta$ in either $B_1$ or $B_2$  that connects a vertex in $\partial_{\out}D$ to a vertex in $\partial_{\inn}D$ and does not cross $\gamma$. Clearly, we can choose $\beta$ to lie in $D$. Analogously to the proof of the preceding claim, we can transform $\beta$ into a path defined by vertices in the $1$-skeleton of $D$ that does not cross $\gamma$.
    Like before, we obtain a minimal-area van Kampen diagram that contains a circle, contradicting Corollary \ref{corminimaldiagrams}. \\
    
    Finally, we want to see that $\gamma$ cannot intersect another circle-like dual curve $\delta$. Assume that this was the case. Then there have to be at least two crossings. Hence, there exists a homotopically trivial circle $A$ embedded in $\gamma \cup \delta$. Analogously to the proof of the preceding claim, we can choose a path in the $1$-skeleton of $D$ that connects $\partial_{\inn}D$ to $\partial_{\out}D$ and does not intersect $A$. We obtain a minimal-area van Kampen diagram that contains two dual curves that intersect twice contradicting Corollary \ref{corminimaldiagrams}. This finishes the proof.
\end{proof}

\begin{figure}[H]
    \centering
    \includegraphics[scale=1]{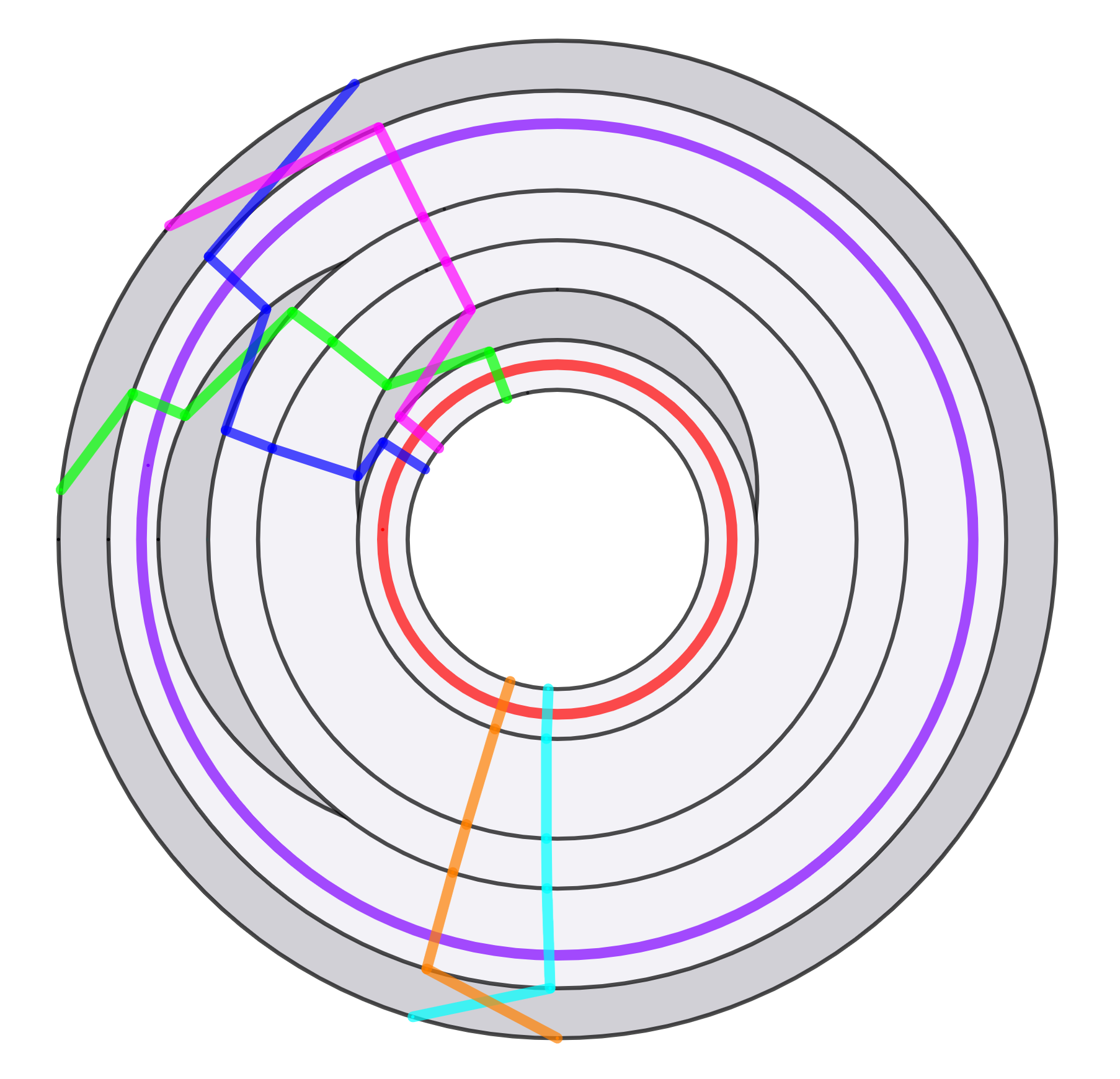}
    \caption{Some segment-like and circle-like dual curves in an annular diagram over $\mathcal{Q}_{\std}$ like in the proof of Theorem \ref{thmweakconjugacycriterion}. The darker grey regions are the annular subdiagrams of first type, the others the ones of second type. For a more concrete example over $\mathcal{Q}$ see Figure \ref{fig:exampleannulardiagramoverQ}.}
    \label{fig:exampleforthemaintheorem}
\end{figure}

\begin{theorem}[Conjugacy criterion for words over $V^\pm$]
    \label{thmweakconjugacycriterion}
    Let $w,v \in (V^\pm)^*$ be cyclically reduced words. Then $w$ and $v$ represent conjugate elements in $T(\Gamma)$ if and only if there exists a finite sequence $w = \Tilde{w}_1,\Tilde{w}_2,\dots,\Tilde{w}_m = v$ of cyclically reduced words, such that each pair $(\Tilde{w}_i,\Tilde{w}_{i+1})$, for $1 \leq i \leq m-1$, is related via 
    \begin{enumerate}[label=(\roman*), font=\normalfont]
        \item letter shuffling, or
        \item a cyclic permutation, or
        \item a full conjugate preserving $\varphi$-cyclic permutation.
    \end{enumerate}
    In particular, if this is the case, then $l(w) = l(v)$ and $\supp(w) = \supp(v)$.
\end{theorem}
\begin{proof}
    If two words are obtained from each other by letter shuffling, they define the same element in $T(\Gamma)$, in particular, they are in the same conjugacy class in $T(\Gamma)$. If two words are obtained from each other by a cyclic permutation, say for $\Tilde{w}_i = w_1 \dots w_n$ and some $i \in \{1,\dots,m-1\}$ we have $\Tilde{w}_{i+1} = w_{j+1} \dots w_n w_1 \dots w_{j}$, then $(w_1 \dots w_j) \Tilde{w}_{i+1} (w_1 \dots w_j) \mo = \Tilde{w}_{i}$, hence the represented elements are conjugate. If two words are obtained from each other by an FCP $\varphi$-cyclic permutation, then the represented elements are conjugate as well by Lemma \ref{lemFCPphicyclicpermutation}. This shows the backward direction. \\
    
    Now let $w$ and $v$ represent conjugate elements in $T(\Gamma)$. Then there exists a minimal-area annular diagram $D$ with boundary label $(w,v)$ by Proposition \ref{propannulardiagramiffconjugate}. By Proposition \ref{propdualcurvesinannulardiagrams} every dual curve in $D$ is either a segment-like dual curve intersecting both $\partial_{\out}D$ and $\partial_{\inn}D$, or a circle-like dual curve that is not homotopically trivial in $D$ and does not intersect another circle-like dual curve. So each square in $D$ contains either a crossing of two segment-like dual curves connecting $\partial_{\inn}D$ and $\partial_{\out}D$, or a crossing of a homotopically non-trivial circle with such a segment-like dual curve. Hence, $D$ decomposes as a union of annular subdiagrams that either contain precisely one homotopically non-trivial circle-like dual curve and are minimal (with respect to inclusion) with this property, or that contain only squares at which two segment-like dual curves (that connect $\partial_{\inn}D$ and $\partial_{\out}D$) cross. We will call them of first type and of second type, respectively. See Figure \ref{fig:exampleforthemaintheorem} for an illustration. For the subdiagrams of first type, we choose the inner fixed vertex to be the outer fixed vertex of the subdiagram whose outer boundary is the inner boundary of the subdiagram of first type. We choose the outer fixed vertex to be the vertex that is connected by one edge to the inner fixed vertex. For the subdiagrams of second type, we will define the fixed vertex in the proof of the claim below.
    
    Now, to obtain the sequence of words we are searching for, we start at one boundary, say $\partial_{\inn}D$. If the annular subdiagram that is most inside, say $D_1$, is of the first type, $\Tilde{w}_2$ (which is the label of $\partial_{\out}D_1$) differs from $w = \Tilde{w}_1$ by an FCP $\varphi$-cyclic permutation with conjugating element being the label of the circle-like dual curve. Furthermore, we claim the following.
    \begin{claim}
        If $D_1$ is of second type, the two words differ by a sequence of letter shuffles and possibly some cyclic permutations.
    \end{claim} 
    We want to order the crossings, hence the squares, such that the sequence of crossings corresponds to a sequence of letter shuffles and cyclic permutations in $\Tilde{w}_1$ that results in $\Tilde{w}_2$.
    
    We start by picking a crossing, hence a square, such that two adjacent edges of the square lie in $\partial_{\inn}D_1$, so they correspond to two consecutive letters $u_i$, $u_{i+1}$ of $\Tilde{w}_1 = u_1 \dots u_i u_{i+1} \dots u_n$. We claim that such a square always exists.
    
    Consider a crossing of two dual curves $\alpha_1$ and $\alpha_2$. If it does not satisfy the desired property, there are two cases to consider. Either the segment contained in $\alpha_1$ that connects the square where $\alpha_1$ and $\alpha_2$ cross to $\partial_{\inn}D_1$ crosses $\alpha_2$ or not.
    
    In the first case, replace the crossing in consideration by the one that is nearer to $\partial_{\inn}D_1$ (with respect to the number of squares crossed by $\alpha_1$). As the number of squares crossed by $\alpha_1$ is finite, eventually we will end up in the second case.
    
    In the second case, we can cut $D_1$ along a path in the $1$-skeleton as in Proposition \ref{propdualcurvesinannulardiagrams} to obtain a van Kampen diagram in which $\alpha_1$ and $\alpha_2$ cross and then (after intersecting some squares) cross the subpath of the boundary of the van Kampen diagram that corresponds to $\partial_{\inn}D_1$, say $\sigma$. If the crossing of $\alpha_1$, $\alpha_2$ does not satisfy the desired property, there are, say $k \in \mathbb{N}_+$ edges in $\sigma$ that lie between the two edges in $\sigma$ that are crossed by $\alpha_1$ and $\alpha_2$. Now each of these edges corresponds to a dual curve that has to cross either $\alpha_1$ or $\alpha_2$. By switching to one of these dual curves and either $\alpha_1$ or $\alpha_2$, the number $k$ always strictly decreases, so at some point we reach the desired square.
    
    Now, consider the subdiagram $D_{1,1}$ of $D_1$ that is exactly the same as $D_1$ but does not contain the chosen square. If the vertex that gets removed (Note that there is always exactly one vertex that gets removed.) was the fixed inner vertex of $D_1$, set the fixed inner vertex of $D_{1,1}$ to be the vertex in $\partial_{\inn}D_{1,1}$ that is not contained in $\partial_{\inn}D_1$ (Note that this vertex always exists and is unique.). 
    Then $D_{1,1}$ is an annular diagram with inner boundary label $u_1 \dots u_{i-1} \varphi_{u_{i}}(u_{i+1}) \varphi_{u_{i+1}}(u_i) u_{i+2} \dots u_n$ that still contains only squares at which two segment-like dual curves (that connect $\partial_{\inn}D_{1,1}$ and $\partial_{\out}D_{1,1}$) cross. Hence, we can iterate this procedure, until $D_{1,j}$ has area $0$ for some $j$. We obtain the sequence of crossings we searched for. Note that $i=n$ is of course also possible, hence the inner boundary label of $D_{1,1}$ might also be $\varphi_{u_1}(u_n) u_2 \dots u_{n-1} \varphi_{u_n}(u_1)$.
    
    Now note that removing a crossing where we do not have to reset the fixed inner vertex corresponds to one letter shuffle. Removing a crossing where we have to reset the fixed inner vertex corresponds to a cyclic permutation, followed by one letter shuffle, followed by a cyclic permutation. This shows the claim. \\
    
    By doing so for every annular subdiagram, we obtain a sequence of words that differ by an FCP $\varphi$-cyclic permutation or a sequence of letter shuffles and cyclic permutations. If the fixed outer vertex of the outermost annular subdiagram is not the fixed outer vertex of $D$, we have to perform a final cyclic permutation to obtain $\Tilde{w}_m = v$.
    
    It remains to show that the words in the sequence are all cyclically reduced but this is clear as being cyclically reduced is preserved under letter shuffling (by Lemma \ref{lemallreducedwordsarecyclicallyreduced}), cyclic permutation (as a composition of two cyclic permutations is again a cyclic permutation), and FCP $\varphi$-cyclic permutations (as this does not change the order of the letters and if one letter gets inverted, every letter with the same support gets inverted). This finishes the proof.
\end{proof}

\begin{remark}
    Note that if $T(\Gamma) = A(\Bar{\Gamma})$, that is, if $T(\Gamma)$ is a RAAG, then FCP $\varphi$-cyclic permutations have no effect on words; in other words, $\varphi_s(w) = w$ holds for every $s \in V$ for which $\varphi_s(w)$ is defined. This result is, in particular, consistent with the well-known fact mentioned above that, in RAAGs, two cyclically reduced elements are conjugate to each other if and only if one can be transformed into the other through a finite sequence of commutations (i.e. letter shuffle) and cyclic permutations.
\end{remark}

\begin{corollary}
\label{corconjugacyproblemsolvablewords}
    The conjugacy problem in T-RAAGs is solvable.
\end{corollary}
\begin{proof}
    Given two words $u = u_1 \dots u_n,$ $v = v_1 \dots v_m \in (V^\pm)^*$, we can use the algorithm in the proof of Corollary \ref{corwordproblemintraagsoverv} to reduce them. We can now do the same for all cyclic permutations of $w$ and $v$ until they are cyclically reduced. As the word length decreases with each reduction step, this algorithm terminates at some point. We can now compute the set of all words that differ from $w$ by a sequence of letter shuffles, cyclic permutations, and FCP $\varphi$-cyclic permutations. This set is finite because the number of possible permutations of the letters and their inverses is finite. If $v$ is in this set, $w$ and $v$ represent conjugate elements, if not, they do not.
\end{proof}


\subsection{\texorpdfstring{A solution to the conjugacy problem using $\mathcal{Q}$}{A solution to the conjugacy problem using Q}}
\label{subsection3.2conjugacyproblemoverq}

Now we want to follow the same strategy as in the preceding subsection to solve the conjugacy problem in T-RAAGs, but this time working with words over $S$, so using the presentation $\mathcal{Q}$. We start by defining notions analogous to those introduced at the beginning of the last subsection.

\begin{definition}[Cyclically reduced word over $S$]
\label{defcyclicallyreducedovers}
    Let $w = w_1 \dots w_n \in S^*$ be a word. 
    \begin{enumerate}[label=(\roman*), font=\normalfont]
        \item A \emph{floating syllable} of $w$ is a syllable $w_i$ of $w$ such that $\supp(w) \subset \St(\supp(w_i))$.
        \item The word $w$ is called \emph{cyclically reduced} if all cyclic permutations of $w$ are reduced and $w$ satisfies the following condition:
        For every floating syllable $w_i$ of $w$ with $l(w_i) \geq 2$ we have $\varphi_{w_1 \dots w_{i-1} w_{i+1} \dots w_n}(w_i) = w_i.$
        \item We say an element $g \in T(\Gamma)$ is \emph{cyclically reduced} if either $g = 1$, or there exists a reduced word over $S$ representing $g$ which is cyclically reduced.
    \end{enumerate} 
\end{definition}

\begin{remark}
    Recall that by Remark \ref{rem(red)wordsovervvs(reduced)wordsovers} a reduced word over $S$ is reduced over $V^\pm$ whereas the other direction does not work in general. We see something similar for cyclically reduced words and elements: 
    Consider a cyclically reduced word $w$ over $S$. Write it as a word $w'$ over $V^\pm$ by splitting every syllable into its standard generators. Assume there is a sequence of letter shuffles that would join two letters. Then also the syllables in $w$ that contain these letters could be joined, a contradiction. Hence, $w'$ is reduced. Now, assume there is a cyclic permutation of $w'$ such that two letters can be joined. If the letters are in different syllables, then this contradicts the fact that these syllables cannot be joined in a cyclic permutation of $w$ as before. If the letters are in the same syllable, the only relevant case is when we cyclically permute $w'$ such that some of the letters in a syllable end up at the beginning and some at the end of the new word. But then, if the two letters can be joined, this contradicts the second property of a word over $S$ being cyclically reduced. Hence, $w'$ is cyclically reduced.
    
    The other direction does not work in general: Consider the word $aba$ in the free group on two generators $a$ and $b$. Then this word is cyclically reduced as a word over $V^\pm$ but not as a word over $S$. 
    The above argument and the example also show that if an element in $T(\Gamma)$ is cyclically reduced, then it is cyclically reduced with respect to $V^\pm$, but in general not vice versa.
\end{remark}

\begin{remark}
\label{remwhyiscyclicallyreduceddefinedasitis}
    In an article by Crowe and Foniqi \cite{crowe2025conjugacyproblemtraags} a cyclically reduced word over $S$ is defined as a word over $S$ such that all cyclic permutations are reduced. This definition is inspired by an analogous notion for graph products of groups \cite{Ferov2016} and seems to be the definition that corresponds to the one given in Definition \ref{defcyclicallyreduced} for words over $V^\pm$. But this is not the case, as can be seen from the following concrete example:
    
    Let $\Gamma$ be the mixed graph with three vertices $a,b,c$ and an undirected edge between $a$ and $b$ and a directed edge between $b$ and $c$ pointing at $c$. Then $w = ab^2c \in S^*$ is reduced and all cyclic permutations are reduced. But if we consider $w$ as a word over $V^\pm$ we can perform the following sequence of syllable shuffles and cyclic permutations to obtain a word with a smaller word length: 
    $$
    w = abbc =_{T(\Gamma)} babc \sim abcb =_{T(\Gamma)} abb^{-1} c =_{T(\Gamma)} ac 
    $$
    But this is not what we want, as otherwise a cyclically reduced word over $S$ would not necessarily be cyclically reduced as a word over $V^\pm$ as described in the preceding remark. Furthermore, cyclically reduced words that represent conjugate elements would not necessarily have the same word length or syllable length, which would also not match the results about the word problem, so Theorems \ref{thmreducedwordsintraagsgeneratorshuffle} and \ref{thmreducedwordsintraagssyllshuffle}, and the conjugacy criterion for words over $V^\pm$, so Theorem \ref{thmweakconjugacycriterion}. Note that this phenomenon does not appear in RAAGs or, more generally, in graph products.
    So, to prevent this from happening, we introduce the additional condition in Definition \ref{defcyclicallyreducedovers} (ii). As $\varphi_{ac}(b) = b \mo \neq b$, the word $ab^2c \in S^*$ is then no longer cyclically reduced.
\end{remark}

\begin{lemma}
    Let $g \in T(\Gamma)$, let $w = g_{1} \dots g_{n} \in S^*$ be a reduced word representing $g$. If $w$ is cyclically reduced, then all reduced words representing $g$ are cyclically reduced.
\end{lemma}
\begin{proof}
    Let $w$ be cyclically reduced. Then it follows analogously to Lemma \ref{lemallreducedwordsarecyclicallyreduced} that for every reduced word $w'$ representing $g$ and any cyclic permutation of it, no two syllables can be joined. Furthermore, we notice that the second property of a word over $S$ being cyclically reduced does not depend on the sign of the exponent or the order of the syllables. Hence, if we perform a sequence of syllable shuffles and then a cyclic permutation on $w$, the word stays cyclically reduced. This, together with Theorem \ref{thmreducedwordsintraagssyllshuffle}, shows the statement.
\end{proof}

Thus, for an element in $T(\Gamma)$ it is equivalent to say that some reduced word over $S$ representing $g$ is cyclically reduced and that all reduced words over $S$ representing $g$ are cyclically reduced.

As before, we now want to study dual curves in annular diagrams but this time over $\mathcal{Q}$. For the rest of this section $D$ will be such a diagram. Our aim is to classify all dual curves that can appear in $D$ if we propose some assumptions on $D$. For this we will step-by-step exclude some kinds of dual curves from our investigations. We start by an analogue to the first case in the proof of Proposition \ref{propdualcurvesinannulardiagrams}.

\begin{lemma}
\label{lemnodualcurveintersectstheboundarytwicesyllables}
    If the boundary labels of $D$ are cyclically reduced words $w,v \in S^*$, no dual curve intersects any of the boundary components twice.
\end{lemma}
\begin{proof}
    Without loss of generality, assume that $\gamma$ is a dual curve that intersects $\partial_{\out}D$ twice. Choose a segment in $\gamma$ that intersects $\partial_{\out}D$ twice. As in the proof of Proposition \ref{propdualcurvesinannulardiagrams} we can choose a path in the $1$-skeleton of $D$ that does not cross the segment and intersects both $\partial_{\inn}D$ and $\partial_{\out}D$. Note that the argument to find such a path if $D$ also contains triangles works analogously to the case where $D$ contains only squares. If we now cut the annular diagram along this path, we obtain a van Kampen diagram with boundary label $v'u \mo w'u$ for $u$ the word that reads along the chosen path. Further, this van Kampen diagram contains a dual curve that contains a segment that without loss of generality intersects the subpath of the boundary cycle labeled $w'$ twice. Hence, this van Kampen diagram contains a dual curve that intersects the subpath of the boundary cycle labeled $w'$ twice. But as $w$ is cyclically reduced, this contradicts Lemma \ref{lemreducedwordsindiagramsoverq}.
\end{proof}

\begin{lemma}
\label{lemnoembeddedhomotopicallytrivialcirclessyllables}
    Let $D$ contain a minimal number of triangles among all diagrams with the same boundary label. Then $D$ cannot contain a dual curve that contains an embedded homotopically trivial circle that crosses a triangle.
\end{lemma}
\begin{proof}
    Consider a dual curve with an embedded circle $C$ as described. Then, we can find a path (as in Proposition \ref{propdualcurvesinannulardiagrams}) in the $1$-skeleton of $D$ connecting $\partial_{\inn}D$ and $\partial_{\out}D$ such that the path does not intersect $C$. We obtain a van Kampen diagram that contains a minimal number of triangles among all diagrams with the same boundary label, and a dual curve containing a homotopically trivial circle which crosses a triangle, contradicting Corollary \ref{cornohomtrivcircleoverq}.
\end{proof}

We can now use this to obtain the first classification of all dual curves in annular diagrams over $\mathcal{Q}$ with cyclically reduced boundary label and a minimal number of triangles among all diagrams with this boundary label. The basic proof idea is inspired by an article by Genevois \cite[Claim 5.7]{genevois2019geometryvankampendiagrams}. We adjusted it for T-RAAGs and added details.

\begin{figure}[H]
    \centering
    \input{X_pictures/X29_types_of_dual_curves}
    \vspace{-0.25cm}
    \caption{The five types of dual curves described in Proposition \ref{propdualcurvesoverqwithminimalnumberoftriangles}.}
    \label{fig:typesofdualcurves}
\end{figure}
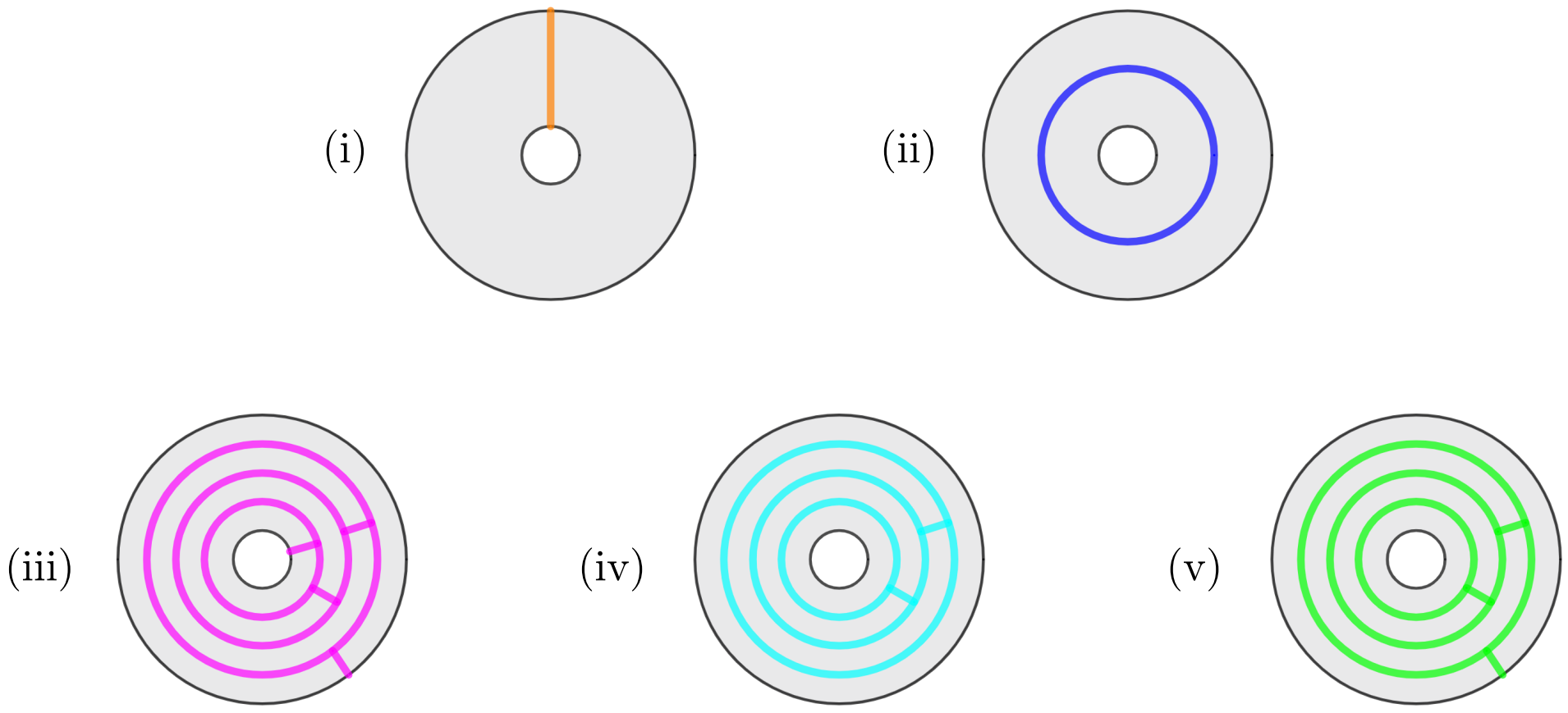

\begin{proposition}
\label{propdualcurvesoverqwithminimalnumberoftriangles}
    If $D$ contains a minimal number of triangles among all annular diagrams having the same boundary label, such that the words labeling the boundary of $D$ are cyclically reduced, then a dual curve in $D$ is one of the following:
    \begin{enumerate}[label=(\roman*), font=\normalfont]
        \item a segment-like dual curve intersecting $\partial_{\inn}D$ and $\partial_{\out}D$ exactly once,
        \item a circle-like dual curve,
        \item a disjoint union of $k$ embedded circles, each of them crossing exactly two triangles; together with $k + 1$ arcs linking two consecutive circles, the outermost circle to $\partial_{\out}D$ and the innermost circle to $\partial_{\inn}D$,
        \item a disjoint union of $k$ embedded circles, the innermost and outermost circle crossing exactly one triangle and each of the other circles crossing exactly two triangles; together with $k - 1$ arcs linking two consecutive circles,
        \item a disjoint union of $k$ embedded circles, either the innermost or the outermost circle crossing precisely one triangle and each of the other circles crossing precisely two triangles; together with $k$ arcs linking two consecutive circles and either the innermost circle to $\partial_{\inn}D$
        or the outermost circle to $\partial_{\out}D$,
    \end{enumerate}
    where $k \in \mathbb{N}_+$ in case (iii) and (v) and $k \in \mathbb{N}_{\geq 2}$ in case (iv). See Figure \ref{fig:typesofdualcurves} for a visualization of the five types of dual curves.
\end{proposition}
\begin{proof}
    Let $\gamma$ be a dual curve in $D$. If $\gamma$ crosses no triangles, it only crosses squares, so as in Corollary \ref{cordualcurvesintraags}, $\gamma$ is circle-like or segment-like. If it is segment-like, it follows from the fact that the boundary of $D$ is labeled by a cyclically reduced word and Lemma \ref{lemnodualcurveintersectstheboundarytwicesyllables} that $\gamma$ intersects $\partial_{\inn}D$ and $\partial_{\out}D$ precisely once. So, if $\gamma$ crosses no triangles, it is either of the form described in (i) or in (ii).
    
    Assume that $\gamma$ crosses a triangle. We define a finite (not necessarily simple) graph $\Gamma_\gamma = (V_\gamma, E_\gamma)$ as follows: We set the vertices to be the set of triangles crossed by $\gamma$ together with the set of edges on the boundary of $D$ that are crossed by $\gamma$. We further define the set of edges to be the set of arcs of $\gamma$. Note that by construction, $\Gamma_\gamma$ is planar, as by Corollary \ref{cordualcurvesdontselfintersect} a dual curve cannot self-intersect. Further, $\Gamma_\gamma$ is finite as annular diagrams are finite. Finally, every vertex in $\Gamma_\gamma$ has degree $1$ or $3$ by construction.
    \begin{claim}
        Two distinct embedded circles in $\gamma$ do not intersect.
    \end{claim}
    Assume, there exist two distinct embedded circles $C_1, C_2$ in $\gamma$ that intersect. Let $\Gamma_{C_1}$ and $\Gamma_{C_2}$ be the corresponding subgraphs of $\Gamma_\gamma$ defined by the two embedded circles. Then 
    $$
    \Gamma_{C_1 \cup C_2} = (V_{C_1 \cup C_2}, E_{C_1 \cup C_2}) := (V_{C_1} \cup V_{C_2}, E_{C_1} \cup E_{C_2})
    $$
    is a connected subgraph of $\Gamma_\gamma$ that is also finite, planar and such that every vertex has degree $1$, $2$ or $3$.
    In fact, as $C_1$ and $C_2$  are embedded, $\Gamma_{C_1}$ and $\Gamma_{C_2}$ and so $\Gamma_{C_1 \cup C_2}$ contain no vertex of degree $1$. As $C_1$ and $C_2$ are distinct but intersect, there has to exist at least one vertex of degree $3$, so we can replace every vertex of degree $2$ together with the two incident edges, by a single edge. Hence, we can assume that $\Gamma_{C_1 \cup C_2}$ is $3$-regular. Now Euler's formula yields 
    $$
    |V_{C_1 \cup C_2}| - |E_{C_1 \cup C_2}| + |F| = 2
    $$ 
    where $F$ is the set of faces, so the set of connected subsets of $\mathbb{R}^2$ bounded by $C_1 \cup C_2$.
    
    As $\Gamma_{C_1 \cup C_2}$ is $3$-regular, we have
    $
    3/2 |V_{C_1 \cup C_2}| = |E_{C_1 \cup C_2}|
    $ and so
    $$
    2 = |V_{C_1 \cup C_2}| - 3/2 |V_{C_1 \cup C_2}| + |F| = -1/2 |V_{C_1 \cup C_2}| + |F|
    \quad 
    \text{ or } 
    \quad
    |F| = 1/2 |V_{C_1 \cup C_2}| + 2.
    $$
    As $|V_{C_1 \cup C_2}|$ cannot be zero, $F$ has to be at least three. But as precisely one of the faces has to contain $\partial_{\inn} D$
    and precisely one of the faces has to contain $\partial_{\out} D$, there has to be one face that does not contain any boundary component. But then this face is bounded by another embedded circle, which is homotopically trivial, which contradicts Lemma \ref{lemnoembeddedhomotopicallytrivialcirclessyllables}. Hence, the claim follows.
    \begin{claim}
        $\gamma$ contains at least one embedded, homotopically non-trivial circle.
    \end{claim}
    Assume $\gamma$ contains no embedded circle. Then $\Gamma_\gamma$ is a tree which has precisely two leafs by Lemma \ref{lemnodualcurveintersectstheboundarytwicesyllables}. This contradicts the fact that $\gamma$ crosses a triangle. Hence, $\gamma$ has to contain an embedded circle and by Lemma $\ref{lemnoembeddedhomotopicallytrivialcirclessyllables}$ this circle has to be homotopically non-trivial. \\
    
    So $\gamma$ contains $k$ disjoint, embedded, homotopically non-trivial circles $C_1, \dots, C_k$, with $k \in \mathbb{N}_+$. Also, there are no other embedded circles: By Lemma \ref{lemnoembeddedhomotopicallytrivialcirclessyllables}, homotopically trivial circles cannot exist, and homotopically nontrivial circles are already in the list $C_1, \dots, C_k$. We may index the circles so that $C_i$ separates $C_j$ from $\partial_{\out} D$ for every $1 \leq i < j \leq n$. As dual curves are connected, there has to exist a connected subset $\gamma_i$ of $\gamma$ that intersects both $C_i$ and $C_{i+1}$ at a finite number of points, but no other embedded circle for $1 \leq i \leq k-1$. Assume there exists another such subset $\gamma_i'$. Then there exists a homotopically trivial circle, which is embedded in $C_i, C_{i+1}, \gamma_i$ and $\gamma_i'$, a contradiction. If $\gamma_i$ intersects $C_i$ or $C_{i+1}$ at more than one point, there is again a homotopically trivial circle, which is embedded in $C_i$ and $\gamma_i$ or $C_{i+1}$ and $\gamma_i$, a contradiction. If $\gamma_i$ now crosses a triangle, $\gamma_i$ has to contain at least three arcs. One of them crosses a triangle that is also crossed by $C_i$, the other crosses one crossed by $C_{i+1}$, and as the third one cannot cross one crossed by $C_i$ or $C_{i+1}$ it has to cross a triangle that is crossed by $\gamma_i$, yielding a circle that is embedded in $\gamma_i$, a contradiction. Hence, $\gamma_i$ is an arc, linking $C_i$ to $C_{i+1}$.
    
    It now follows from Lemma \ref{lemnodualcurveintersectstheboundarytwicesyllables} that $\gamma$ can only intersect $\partial_{\inn} D$ and $\partial_{\out} D$
    at most once. So, the only cases left to consider are $\gamma$ intersecting both boundary components once (case (iii)), no boundary component (case (iv)) and precisely one of the boundary components (case (v)), where case (iv) is only possible if $\gamma$ contains at least two embedded circles (otherwise $\gamma$ would cross no triangle). This finishes the proof.
\end{proof}

We now want to see that it actually suffices to consider even fewer types of dual curves. For this, we need the following lemma and definition.

\begin{lemma}[{\cite[Lemma 3.2.2]{streiff2026wordproblemintraags}}]
    \label{lemnumberofoddedgelabelsinatriangle}
    Let $\Delta$ be a triangle in a diagram $D$ over $\mathcal{Q}$. Then either all exponents of the labels on the edges of $\Delta$ are even, or exactly two of them are odd.
\end{lemma}

\begin{definition}[Relative orientation]
    \begin{enumerate}[label=(\roman*), font=\normalfont]
        \item Two opposite edges of a square, or two edges of a triangle in $D$, are \emph{oriented the same relative to the dual curve that crosses them} if one of them is oriented clockwise and the other counterclockwise.
        \item Two edges $e$ and $f$ that are intersected by a segment or arc contained in a dual curve are \emph{oriented the same relative to this segment or arc} if the total number of squares and triangles, which are intersected by the segment or arc and lie between $e$ and $f$ (with respect to the ordering induced by the segment), is even, given that the two edges intersected by the segment or arc are not themselves similarly oriented relative to the dual curve that intersects them.
        \item Two edges that are intersected by a circle embedded within a dual curve are \emph{oriented the same relative to the circle} if they are oriented the same relative to a segment contained within the circle that intersects both edges.
    \end{enumerate}
\end{definition}

Note that the third term does not depend on the chosen segment and is therefore well-defined. When the context makes it clear, we sometimes omit any explicit mention of the segment, arc, or circle relative to which the two edges are oriented. 

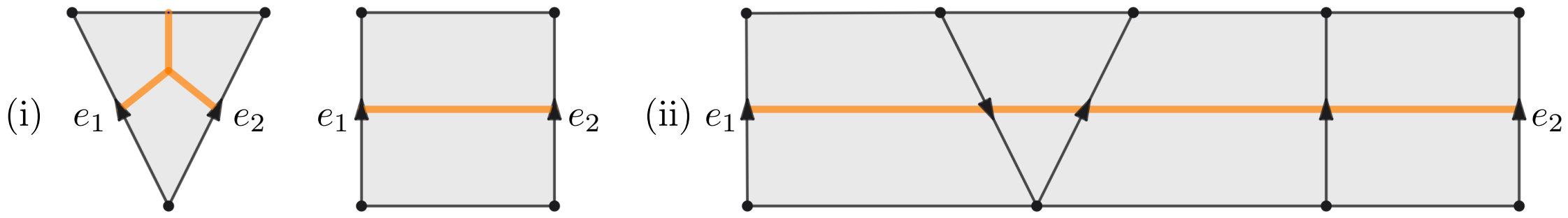
\begin{figure}[H]
    \centering
    \input{X_pictures/X30_oriented_the_same_relative_to}
    \caption{The edges $e_1$ and $e_2$ are oriented the same relative to the dual curve in orange.}
    \label{fig:oriented the same relative to}
\end{figure}

We will now prove that it suffices to consider even fewer types of dual curves than in the preceding Proposition \ref{propdualcurvesoverqwithminimalnumberoftriangles}.
We start by showing that, in case (iii), actually there only exist dual curves that contain exactly one embedded circle.

\begin{lemma}
\label{lemdualcurvesoftypeiii}
    Let $D$ contain a dual curve $\gamma$ of type (iii) in Proposition \ref{propdualcurvesoverqwithminimalnumberoftriangles} and a minimal number of triangles among all diagrams with the same boundary label such that the words labeling the boundary of $D$ are cyclically reduced. Then $\gamma$ contains precisely one embedded circle.
\end{lemma}
\begin{proof}
    Assume $\gamma$ contains more than one embedded circle. We want to see that in this case there is a diagram $D'$ having the same boundary label but containing fewer triangles, a contradiction.
    
    There are two cases to consider. Either the label of the arc of $\gamma$ that crosses $\partial_{\out}D$ is an odd power of a generator or an even one. By assumption, every circle embedded in $\gamma$ contains precisely two triangles, so it contains precisely two arcs. If now the label of the arc that crosses $\partial_{\out}D$ is an odd power, by Lemma \ref{lemnumberofoddedgelabelsinatriangle} precisely one of the labels of the arcs of the outermost circle is an odd power. So also the arc connecting the outermost to the second outermost circle is labeled by an odd power. Iteratively, we see that there is a segment contained in $\gamma$ that intersects $\partial_{\inn}D$ and $\partial_{\out}D$ once such that all the edges crossed by this segment are labeled by an odd power of a generator and all the edges crossed by $\gamma$ but not by the segment are labeled by an even power.
    
    If the label of the arc of $\gamma$ that crosses $\partial_{\out}D$ is an even power, there are two possibilities for each embedded circle. Either one of the arcs of the circle is labeled by an odd power, then the other arc is as well by Lemma \ref{lemnumberofoddedgelabelsinatriangle}. Or one of the arcs is labeled by an even power, then the other arc is also labeled by an even power by the same lemma. So in the second case, the arcs contained in the embedded circles are labeled (per circle) by an even or an odd power, and the arcs linking the circles to each other are labeled by an even power. \\
    
    Our goal now is to construct in both cases a new annular diagram $D'$ that has the same boundary label as $D$ but contains at most as many squares and fewer triangles. In both cases, we can, for each embedded circle, perform a sequence of pentagonal moves to obtain a diagram where the two triangles crossed by an embedded circle are adjacent (as illustrated in Figure \ref{fig:new square}).

    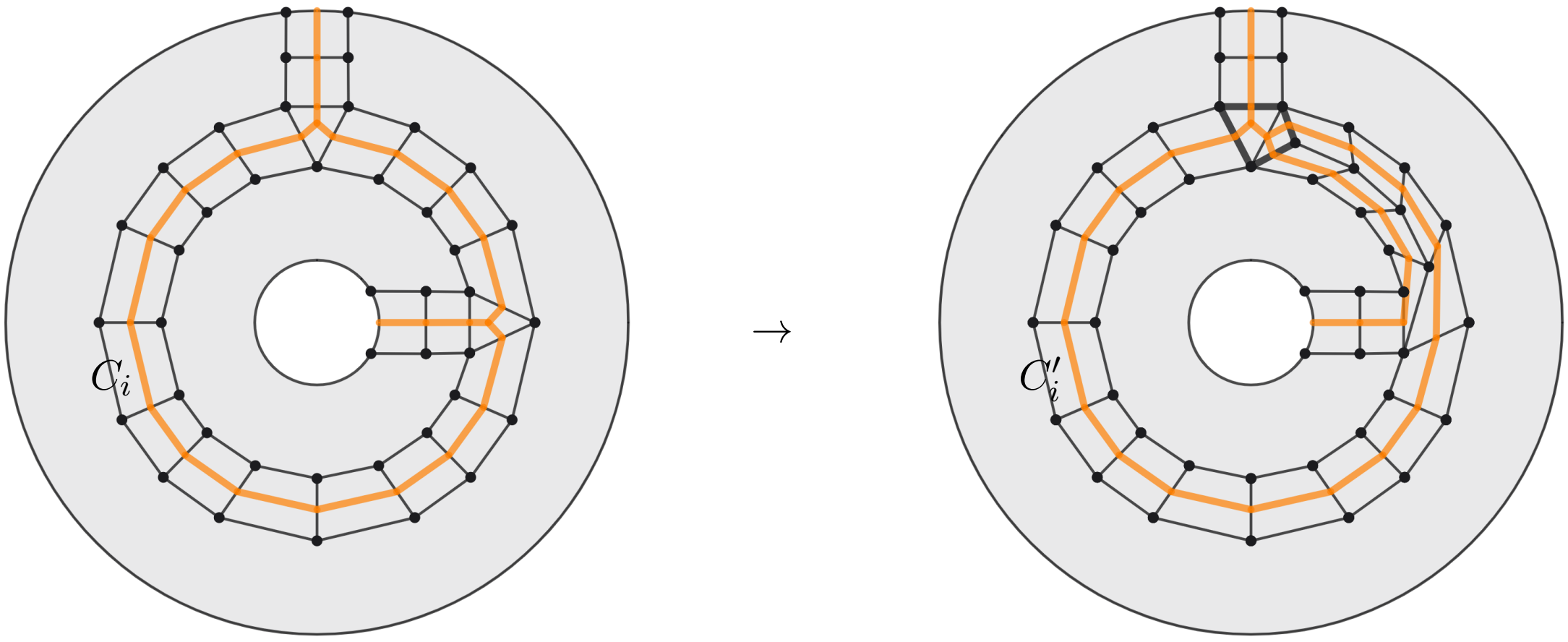
\begin{figure}[htbp]
        \centering
        \input{X_pictures/X31_new_square}
        \caption{Performing pentagonal moves to obtain the new square (marked with bold lines).}
        \label{fig:new square}
    \end{figure}
    
    In the first case, we perform them along the odd labeled arc, in the second case along the arc crossing fewer squares. Notice that if we interpret the two triangles as one square, we transformed $\gamma$ into a union of embedded (homotopically non-trivial) circles together with one segment that intersects $\partial_{\inn}D$ and $\partial_{\out}D$ once. The intersection of the embedded circles with the segment is precisely the union of all squares we obtained from two triangles. Also note that we do not replace the two triangles by a square but interpret them as one, as a priori we do not know whether the new square is a well-defined $2$-cell in a diagram over $\mathcal{Q}$. We will call the subdiagram that consists of the two triangles the 'new square', even though there might be some actual squares in the new diagram that did not exist in the old one. But they will not be of interest, so there will be no confusion. We call the new embedded circles $C_i'$.
    
    Now consider the first case.
    For a fixed new embedded circle $C_i'$ there are two statements to show. The first is that the edges of the squares crossed by the circle that are themselves not crossed by $\gamma$ are labeled the same for each square and oriented in the same direction relative to the dual curve crossing them. But this is clear by the definition of $\mathcal{Q}$ and the fact that the arcs we are considering are labeled by an even power of a generator.
    
    The second statement is that the two edges of the triangles crossed by $C_i'$ that themselves are not crossed by the circle are labeled the same and oriented in the same direction, relative to the dual curve crossing them (we consider the new square as a square). Observe that these two statements imply that the annular diagram that consists of all $2$-cells crossed by $C_i'$ has as boundary label (a cyclic permutation of) $(w_1 \dots w_n, w_1 \dots w_n)$. So by Remark \ref{remdeletesubdiagramswithlabelw1...wnwn^-1...w1^-1} we can replace every such subdiagram by the diagram that consists only of the $1$-cells that are contained in the outer boundary of the subdiagram. Notice that we delete two triangles and add at most as many squares that are crossed by the circle, but delete precisely as many squares that are crossed by the circle. See Figure \ref{fig:deleting arcs} for an illustration. 

    \begin{figure}[htbp]
        \centering
        \input{X_pictures/X34_deleting_arcs}
        \caption{We show that for each edge that an arrow is pointing at, the other edge the arrow points at is labeled and oriented the same (relative to the dual curve crossing both edges). It follows that we can delete the $2$-cells that are colored in dark grey.}
        \label{fig:deleting arcs}
    \end{figure}
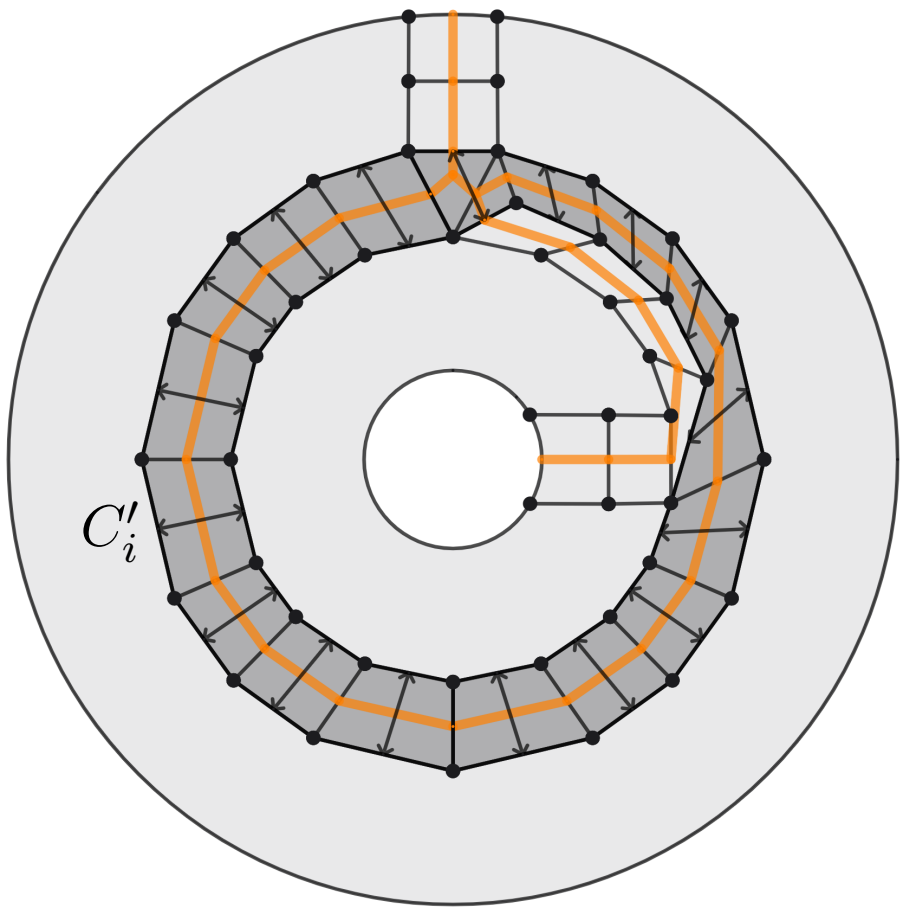
    
    It remains to show the second statement. For the second statement, we claim the following:
    \begin{claim}
    \label{clacircleinadualcurvevsshufflingaroundtheboundarylabel}
        The two edges of the new square (consisting of the two triangles) crossed by $C_i'$ are oriented in the same direction (relative to $C_i'$) if and only if the syllable in the outer boundary label that corresponds to $\gamma$, say $w_j$, does not get inverted when shuffling past every other syllable in the outer boundary label of $D$.
    \end{claim}
    Every segment-like dual curve in $D$ crosses $C_i'$ an odd number of times as it intersects $\partial_{\inn}D$ and $\partial_{\out}D$ once. Every circle-like dual curve as well as any embedded circle in a dual curve of type (iii), (iv) or (v) intersects $C_i'$ an even number of times.
    
    With the same argument as before we see that the arcs linking the embedded circles in case (iv) and (v) have to be labeled by an even power of a generator. Finally, an odd labeled segment contained in a dual curve of type (iii) like above by the same argument also intersects $C_i'$ an odd number of times.
    
    In summary we get that the number of times $C_i'$ is crossed by any odd labeled arc of a fixed dual curve that corresponds to an odd labeled syllable of the outer boundary label of $D$ is odd,
    and the number of times $C_i'$ is crossed by any odd labeled arc of a fixed dual curve not satisfying the above condition is even. Now, consider only those dual curves such that there is an edge in $\Gamma$ between the label of $\gamma$ and the label of the dual curve, pointing at the latter. Then we get that the number of syllables of the outer boundary label that invert $w_j$ when it shuffles past them is odd if and only if the number of corresponding dual curves is odd which in turn is equivalent to the number of squares crossed by $C_i'$ whose edges crossed by $C_i'$ are not oriented the same relative to $C_i'$ being odd. So by Remark \ref{rempropertiesofphi} (i) the two edges of the new square (consisting of the two triangles) crossed by $C_i'$ are oriented in the same direction (relative to $C_i'$) if and only if $w_j$ does not get inverted when shuffling past every other syllable in the outer boundary label of $D$. 
    \\
    
    This observation implies that the two edges of the new square (consisting of the two triangles) crossed by $C_i'$ cannot be oriented in opposite direction (relative to $C_i'$): If the label of the edge in $\partial_{\out}D$ where $\gamma$ intersects has at least word length $3$, this would contradict the fact that the boundary labels of $D$ are cyclically reduced. If it has  length $1$ we have to do a few more steps.
    
    So assume the two edges of the new square crossed by $C_i'$ are oriented in opposite direction. Then there are four cases to consider. Indeed, the diagonal has four possible vertices it can point at, and the edge on the left has two possible orientations (See Figure \ref{fig:orientation cases new square} for a visualization and notions like 'edge on the left'.). The edge on the right is determined by the one on the left, as we assumed that they are not oriented the same. For either the top or the bottom edge there are also two possible orientations and for the other we have no choice. Indeed, as the edge on the left is not oriented the same as the one on the right, for one of the triangles the edges crossed by $C_i'$ are both oriented clockwise or anticlockwise, and for the other triangle one of the edges is oriented clockwise, the other anticlockwise. In the former triangle we cannot choose the orientation of the third edge, as in a triangle not all three edges can be oriented clockwise or anticlockwise, and in the latter triangle we can. 
    
    Hence, we have $16$ cases to consider, but we may assume that the diagonal is pointing to the top right, as otherwise we can mirror the square at the vertical or horizontal (or both) axes. This leaves us with four cases.
    
    Let $a$ be the exponent of the label of the two edges of the new square crossed by $C_i'$ and $b$ the exponent of the label of the diagonal of the new square. Then it follows from the case differentiation that $a < b$ if and only if the two remaining edges of the new square are oriented in the same direction (relative to the segment consisting of the two arcs that cross the two edges, the arc that crosses the diagonal of the new square and the midpoints of the two triangles) if and only if the label of the one edge differs from the label of the other edge by adding or subtracting $2a$ to the exponent. On the other hand we see that $a > b$ if and only if the two edges of the new square that are left are oriented in the opposite direction if and only if the label of the one edge differs from the label of the other edge by adding or subtracting $2b$ to the exponent. 
    
    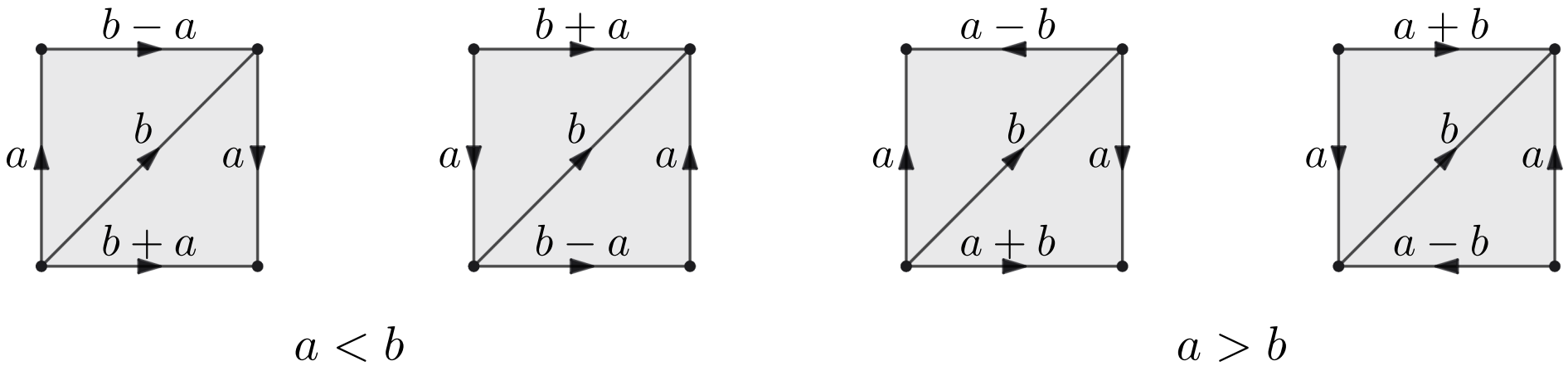
\begin{figure}[htbp]
        \centering
        \input{X_pictures/X32_orientation_cases_new_square}
        \vspace{0.6cm}
        \caption{If we assume that the edge on the left and on the right are oriented in opposite direction, then the new square can be labeled and oriented in four different ways (up to mirroring). For better readability we labeled the edges only by the exponents of the syllables.}
        \label{fig:orientation cases new square}
    \end{figure}
    
    Now consider the edge $e$ in $\partial_{\out}D$ that is crossed by $\gamma$. By assumption, the label of $e$ has exponent $1$. Let $a_1$ and $b_1$ denote the exponents of the labels of the two arcs contained in the outermost circle (one of them crossing no squares). Do so for all circles in $\gamma$ up to $a_n$ and $b_n$ for $n$ the number of embedded circles in $\gamma$. Notice that we may assume that the label of the edge in $\partial_{\inn}D$ where $\gamma$ intersects also has word length $1$, as otherwise this would again contradict the fact that the inner boundary label is cyclically reduced. Further, by the previous paragraph the word length of the label of the outermost arc (which is $1$) is the same as the word length of the label of the second outermost arc plus or minus $2 a_1$ or $2 b_1$. Iteratively, we see that
    $$
    1 + 2 a_{i_1} \pm \dots \pm 2 a_{i_m} \pm 2 b_{j_1} \pm \dots \pm 2 b_{j_{n-m}} = 1
    $$
    where $\{ i_1 \dots i_m \} \sqcup \{ j_1 \dots j_{n-m} \} = \{1, \dots, n\}$. This implies 
    $$
    a_{i_1} \pm \dots \pm a_{i_m} \pm b_{j_1} \pm \dots \pm b_{j_{n-m}} = 0
    $$
    and hence it follows that the number of new squares where the edges that are not crossed by a circle are oriented not the same (relative to the circle) (so $n-m$) has to be even.
    
    But this means that if we delete all $2$-cells in $\gamma$ that are crossed by an embedded circle, we can adjust the $2$-cells crossed by the new unique arc by setting the exponent of the label of the arc to $1$ and flipping the orientation of the edges crossed by the arc at exactly the same squares as before. The two edges in $\partial_{\inn}D$ and $\partial_{\out}D$ crossed by $\gamma$ are then oriented the same (relative to the new arc) if and only if they were before. Also, the labels of these two edges had word length $1$ before as well. As the arcs of $\gamma$ that are now contained in the new arc were also labeled by an odd power of a generator (just not necessarily $1$), the new diagram is well-defined and contains at most as many squares and fewer triangles as the one before, a contradiction. Hence, we might assume that the two edges of the new square crossed by $C_i'$ are oriented in the same direction.
    \\
    
    This and the fact that the label of an arc is well-defined implies (using the same arguments as in the case differentiation before) that there are three cases to consider regarding the orientation of the edges of the new square crossed by $C_i'$. Carrying out this case differentiation yields that the two edges of the new square not crossed by $C_i'$ are labeled the same and also oriented in the same direction. See Figure \ref{fig:orientation cases new square 2} for a visualization of the cases. This shows the second statement and hence finishes the proof of the first case.
    
    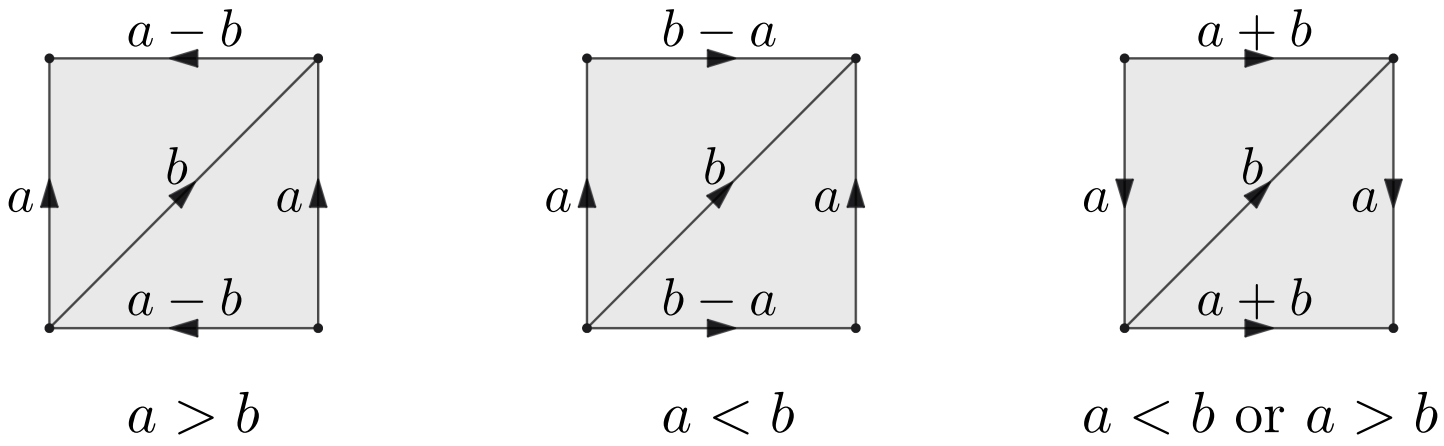
\begin{figure}[H]
        \centering
        \input{X_pictures/X33_orientation_cases_new_square_2}
        \vspace{0.6cm}
        \caption{If we assume that the edge on the left and on the right are oriented in the same direction, then the new square can be labeled and oriented in three different ways (up to mirroring). For better readability we labeled the edges only by the exponents of the syllables.}
        \label{fig:orientation cases new square 2}
    \end{figure}

    Now, consider the second case, so some of the embedded circles are labeled by an odd and some by an even power of a generator. The arcs linking the circles to each other are labeled by an even power. By exactly the same argumentation as above we can delete all squares and triangles crossed by the new embedded circles that are labeled by an even power of a generator. Hence, we are left with only odd labeled circles.
    
    Now, our proof idea is a bit different than before. We now do not want to delete a single circle at a time but we want to delete the outermost and the second outermost circle, say $C_1'$ and $C_2'$ at a time.
    
    The first thing to notice is that by the same argumentation as before, the opposite edges of the new squares in $C_1'$ and $C_2'$ are labeled the same and oriented in the same direction. Here we do not have to consider the case where the edges in the boundary crossed by $\gamma$ are labeled by $1$, as we know that they are labeled by an even power. But in contrast to the first case, the edges of the squares crossed by $C_1'$ and $C_2'$ that are not crossed by the circles, are labeled the same but are not necessarily oriented in the same direction, depending on the relation corresponding to the square in consideration. If all edges are oriented the same relative to the dual curve crossing them, we are in the situation as before and can delete the squares and triangles crossed by $C_1'$ and $C_2'$. If this is not the case we do the following. See Figure \ref{fig:deleting two circles} for an illustration.

    \begin{figure}[htbp]
        \centering
        \input{X_pictures/X43_deleting_two_circles_1}
        \input{X_pictures/X44_deleting_two_circles_2}
        \caption{Two dual curves $\delta_1$ and $\delta_2$ crossing $\gamma$ at the embedded circles $C_1'$ and $C_2'$. To delete $C_1'$ and $C_2'$ (and so the squares in dark grey) we have to flip the orientation of the red marked edges because there is a directed edge in $\Gamma$ connecting the label of $\gamma$ and the label of $\delta_1$ that ends at the former. For $\delta_2$ this is not the case, hence we do not have to flip orientations there.}
        \label{fig:deleting two circles}
    \end{figure}
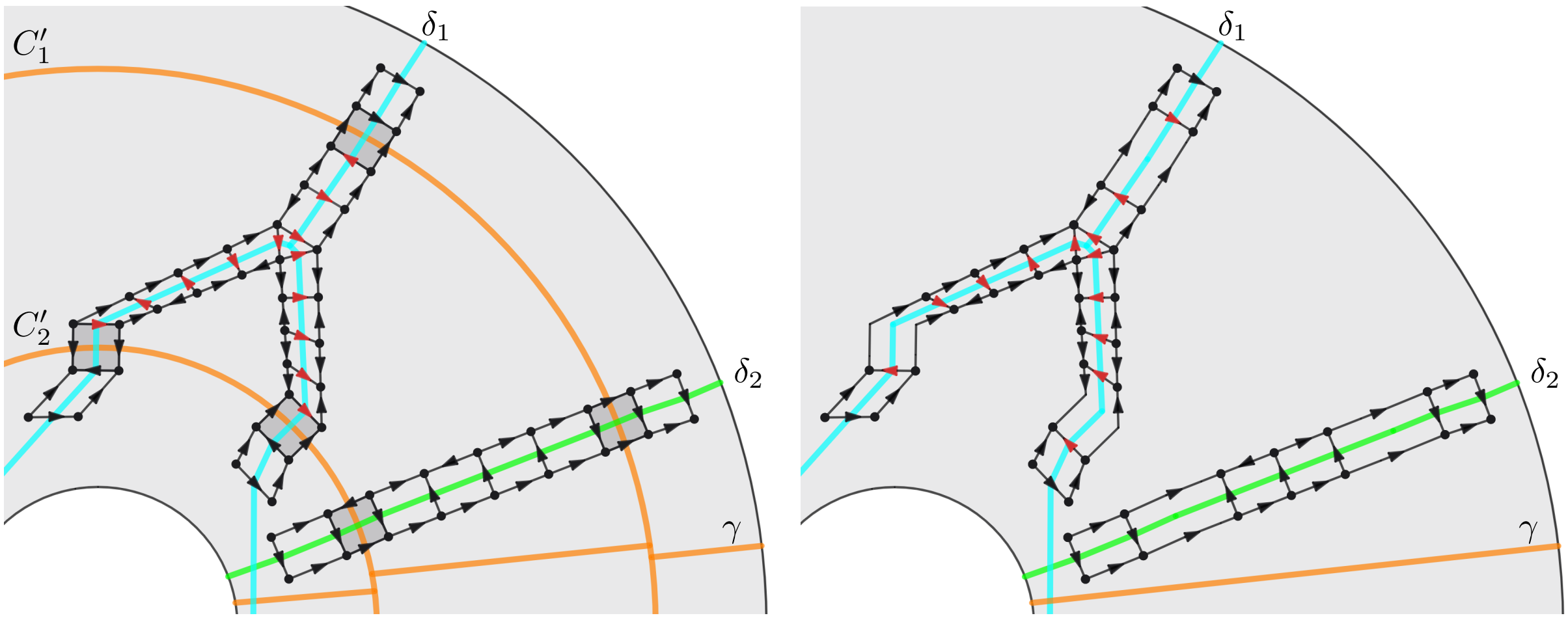
    
    Let $\delta$ be the dual curve crossing $C_1'$ at some square where the orientation of the edges (crossed by $\delta$) is not the same. This is the case if and only if there is a directed edge in $\Gamma$ between the label of $\delta$ and the label of $\gamma$, pointing at the latter. So in all other squares where $\gamma$ and $\delta$ cross, the orientation of the edges crossed by $\delta$ is not the same. We note that flipping the orientation of all edges in a triangle in a diagram over $\mathcal{Q}$ again yields a well-defined triangle and flipping the orientation of two opposite edges in a square in a diagram over $\mathcal{Q}$ also yields a well-defined square. So to correct the orientation of the edges in the squares where $\gamma$ and $\delta$ cross that are crossed by $\delta$ we can flip the orientation of every edge crossed by $\delta$ in the annular subdiagram of $D$ that consists of every $2$-cell that lies strictly between $C_1'$ and $C_2'$. As an edge is only crossed by one dual curve, we can perform this for every dual curve that crosses $C_1'$ or $C_2'$ and flips the edges while doing so. The boundary label of the resulting annular diagram by construction is the same as the boundary label of the annular diagram that consists of all $2$-cells crossed by $C_1'$ and $C_2'$ and every $2$-cell in between. Hence, we can replace the latter diagram with the former one and obtain a diagram with at most as many squares and fewer triangles. This finishes the proof of the second case and hence the proof of the lemma.
\end{proof}

\begin{definition}[Circular dual curve]
    A dual curve of type (iii) in Proposition \ref{propdualcurvesoverqwithminimalnumberoftriangles} that contains precisely one embedded circle is called \emph{circular dual curve}.
\end{definition}

We now want to use the methods used in the preceding lemma to show that under some assumptions case (iv) can actually not appear.

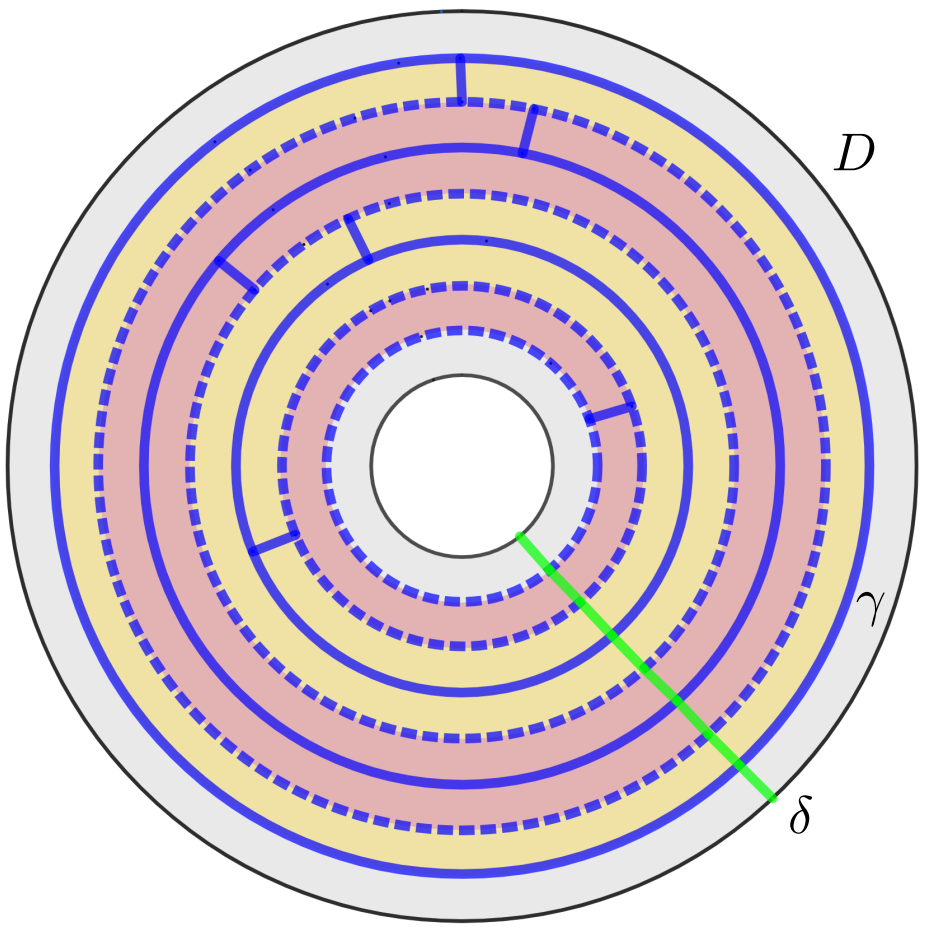
\begin{figure}[htbp]
    \centering
    \input{X_pictures/X45_dual_curve_type_iv}
    \caption{The dual curve $\gamma$ (in blue) in the annular diagram $D$ like in the proof of Lemma \ref{lemdualcurvesoftypeiv}. The dotted arcs are labeled by an odd, the others by an even power. The yellow and red areas are the two sets of $2$-cells like in the proof. If there is a directed edge in $\Gamma$ between the label of $\gamma$ and the label of another dual curve $\delta$, pointing at the former, then the orientation of all edges that get crossed by $\delta$ and are in the red area has to be flipped in order to delete $\gamma$. }
    \label{fig:dual curve of type iv}
\end{figure}

\begin{lemma}
\label{lemdualcurvesoftypeiv}
    Let $D$ contain a minimal number of triangles among all diagrams with the same boundary label such that the words labeling the boundary of $D$ are cyclically reduced. Then there does not exist a dual curve of type (iv) in Proposition \ref{propdualcurvesoverqwithminimalnumberoftriangles}.
\end{lemma}
\begin{proof}
    Assume there is such a dual curve $\gamma$. We again want to show that there is a new diagram $D'$ that has the same boundary label as $D$ but contains an equal amount or less squares and less triangles than $D$.
    
    As in Lemma \ref{lemdualcurvesoftypeiii} we note that it follows from Lemma \ref{lemnumberofoddedgelabelsinatriangle} that the arcs connecting the embedded circles are labeled by an even power of a generator and the circles are each either labeled by an even or an odd power of a generator.
    \begin{claim}
        The number of embedded circles in $\gamma$ that are labeled by an odd power of a generator is even.
    \end{claim}
    We first note that the two edges crossed by the outermost embedded circle that are also edges of a triangle have to be oriented in the opposite direction. Otherwise the third edge of the triangle has to be labeled by the identity which is not possible. Now it follows analogously to Claim \ref{clacircleinadualcurvevsshufflingaroundtheboundarylabel} that this implies that shuffling the generator that corresponds to the label of $\gamma$ past every syllable in the outer boundary label inverts the generator. Hence, also the two edges in every new square (consisting of two triangles) that are crossed by $\gamma$ cannot be oriented the same (relative to the corresponding embedded circle that crosses them). This means that there are four cases to consider, see Figure \ref{fig:orientation cases new square} for a visualization and the paragraph that precedes the figure for an explanation of why there are only four cases. The case differentiation yields that the label of one of the edges of the new square that is not crossed by the circle is equal to the label of the opposite edge in the new square plus two times the label of one of the arcs contained in the circle.
    
    Now consider one edge $e$ that is crossed by $\gamma$, say the first one (relative to the order of the circles) that is crossed by the arc linking the first to the second circle. We already know that $e$ is labeled by an even power of a generator, say with exponent $\lambda = 2 \lambda_1$. We also know that the label of the outermost circle is of power $\lambda_1$. Now let $\lambda_{2}^1$ and $\lambda_2^2$ denote the exponents of the labels of the two arcs contained in the second outermost circle (one of them crossing no squares). Do so for all circles and call the exponent of the label of the last circle $\lambda_n$ where $n$ denotes the number of embedded circles in $\gamma$. Then it follows as in the first case of the proof of Lemma \ref{lemdualcurvesoftypeiii} that
    $$
    2\lambda_n \pm 2 \lambda_{n-1}^{i_{n-1}} \pm  2\lambda_{n-2}^{i_{n-2}} \pm \dots \pm 2\lambda_{2}^{i_{2}} = \lambda
    $$
    where $i_{n-1} \dots i_{2} \in \{1,2\}$. But this means that 
    $$
    2\lambda_n \pm 2 \lambda_{n-1}^{i_{n-1}} \pm  2\lambda_{n-2}^{i_{n-2}} \pm \dots \pm 2\lambda_{2}^{i_{2}} = 2 \lambda_1
    $$
    and hence
    $$
    \lambda_n \pm  \lambda_{n-1}^{i_{n-1}} \pm  \lambda_{n-2}^{i_{n-2}} \pm \dots \pm \lambda_{2}^{i_{2}} - \lambda_1 = 0.
    $$
    But this implies that the number of labels that are odd has to be even, hence the claim follows. \\
    
    Now it follows from the claim that we can split the $2$-cells that lie in between the first and the last embedded circle and are not crossed by $\gamma$, into the set of $2$-cells that lie between the first and the second odd labeled circle or the third and the fourth odd labeled and so on, and the $2$-cells that do not. See Figure \ref{fig:dual curve of type iv} for a visualization. Now we proceed similarly to the proof of the second case of Lemma \ref{lemdualcurvesoftypeiii}. We flip every edge of a $2$-cell in the first set that is crossed by a dual curve such that there is a directed edge between the label of $\gamma$ and the other dual curve, pointing at the label of $\gamma$. Then we can delete all $2$-cells crossed by $\gamma$ and obtain a new diagram that has the same boundary label as $D$ but contains an equal amount or less squares and less triangles than $D$. This finishes the proof.
\end{proof}

Finally, we will see that under the same assumptions, case (v) can also not occur.

\begin{lemma}
\label{lemdualcurvesoftypev}
    Let $D$ contain a minimal number of triangles among all diagrams with the same boundary label such that the words labeling the boundary of $D$ are cyclically reduced. Then there does not exist a dual curve of type (v) in Proposition \ref{propdualcurvesoverqwithminimalnumberoftriangles}.
\end{lemma}
\begin{proof}
    Assume there is such a dual curve $\gamma$.
    Without loss of generality, assume that the arc linking one boundary component to one of the embedded circles is the outer one. Then consider the embedded circle with the highest index, so the one the farest away from $\partial_{\out}D$, so the only one crossing only one triangle, say $C_{max}$. Now either the two edges of the triangle that are crossed by $C_{max}$ are oriented the same (relative to $C_{max}$) or not. In the first case this implies that the third edge has to be labeled by the identity, a contradiction. In the second case, by Claim \ref{clacircleinadualcurvevsshufflingaroundtheboundarylabel}, this means that the label of $\partial_{\out}D$ contains a syllable that gets inverted if it is shuffled past every other syllable in the label of $\partial_{\out}D$, which contradicts the fact that the outer boundary label is cyclically reduced because by Lemma \ref{lemnumberofoddedgelabelsinatriangle} the exponent of the syllable corresponding to $\gamma$ has to be even. This finishes the proof.
\end{proof}

We summarize our recent results in the following proposition.
\begin{proposition}
\label{propcompleteclassificationofdualcurvesinsmalldiagramsoverq}
    Let $D$ be an annular diagram over $\mathcal{Q}$ that contains a minimal number of triangles among all annular diagrams having the same boundary label. Let $D$ also contain a minimal number of squares among all diagrams containing a minimal number of triangles and having the same boundary label. Let the boundary label further be cyclically reduced. Then any dual curve in $D$ is either
    \begin{enumerate}[label=(\roman*), font=\normalfont]
        \item a segment-like dual curve intersecting $\partial_{\inn}D$ and $\partial_{\out}D$ exactly once,
        \item a homotopically non-trivial circle-like dual curve that does not intersect any other circle-like dual curve or the circle of a circular dual curve, or
        \item a circular dual curve whose circle does not intersect any circle-like dual curve or the circle of another circular dual curve.
    \end{enumerate}
\end{proposition}
\begin{proof}
    As $D$ contains a minimal number of triangles and its boundary label is cyclically reduced, it follows from Proposition \ref{propdualcurvesoverqwithminimalnumberoftriangles} that any dual curve is of type (i), (ii), (iii), (iv) or (v) in Proposition \ref{propdualcurvesoverqwithminimalnumberoftriangles}. It also follows from Lemma \ref{lemdualcurvesoftypeiii} that a dual curve of type (iii) can only contain one embedded circle, hence it is a circular dual curve. Lemma \ref{lemdualcurvesoftypeiv} and \ref{lemdualcurvesoftypev} imply that dual curves of type (iv) and (v) cannot occur.
    
    Note that these observations together with the proof of Lemma \ref{lemdualcurvesoftypeiii} imply that every triangle in $D$ has to be intersected by a circular dual curve, hence it is part of a new square, so a square consisting of two triangles such that the opposite sides of the square are oriented the same with respect to the dual curve crossing them. The crucial observation now is that the moves as in Lemma \ref{lemmovesindiagrams} are also defined if we allow the squares to be new squares in the above sense. So if we view a circular dual curve as a circle-like dual curve together with a segment-like dual curve we can use Corollary \ref{corminimaldiagrams} to deduce from the assumptions that no two dual curves intersect twice and no circle-like dual curve can be homotopically trivial. Here it is important that the moves in Lemma \ref{lemmovesindiagrams} used in the proof of Corollary \ref{corminimaldiagrams} do not produce new triangles. As circles in circle-like or circular dual curves cannot intersect only once, the statement follows.
\end{proof}

\begin{remark}
    As the moves we used in Corollary \ref{cornohomtrivcircleoverq} and Lemma \ref{lemdualcurvesoftypeiii}, \ref{lemdualcurvesoftypeiv} and \ref{lemdualcurvesoftypev} to reduce the number of triangles in the diagram did not increase the number of squares, we could have also assumed in Proposition \ref{propcompleteclassificationofdualcurvesinsmalldiagramsoverq} that $D$ contains a minimal number of triangles among all diagrams having the same (cyclically reduced) boundary label and a minimal number of squares among all such diagrams.
\end{remark}

Now, we are finally able to prove the analogue of Theorem \ref{thmweakconjugacycriterion}. As described in the introduction, Theorem \ref{thmconjugacycriterion} was stated in an article by Crowe and Foniqi \cite[Proposition 3.4]{crowe2025conjugacyproblemtraags}, but we see issues in the proof that we are yet unsure of how to fix. Also, our proof is very different and gives a geometric perspective, rather than a combinatorial or algebraic one.

\begin{theorem}[Conjugacy criterion for words over $S$]
    \label{thmconjugacycriterion}
    Let $w,v \in S^*$ be cyclically reduced words. Then $w$ and $v$ represent conjugate elements in $T(\Gamma)$ if and only if there exists a finite sequence $w = \Tilde{w}_1,\Tilde{w}_2,\dots,\Tilde{w}_m = v$ of cyclically reduced words, such that each pair $(\Tilde{w}_i, \Tilde{w}_{i+1})$, for $1 \leq i \leq m-1$, is related via 
    \begin{enumerate}[label=(\roman*), font=\normalfont]
        \item syllable shuffling, or
        \item a cyclic permutation, or
        \item a full conjugate preserving $\varphi$-cyclic permutation.
    \end{enumerate}
    In particular, if this is the case, then $l(w) = l(v)$, $\lambda(w) = \lambda(v)$ and $\supp(w) = \supp(v)$.
\end{theorem}
\begin{proof}
    By the same argumentation as in Theorem \ref{thmweakconjugacycriterion} it follows that two words that differ by a sequence of syllable shuffles, cyclic permutations and FCP $\varphi$-cyclic permutations represent conjugate elements in $T(\Gamma)$.
    
    Now let $w$ and $v$ represent conjugate elements in $T(\Gamma)$. Then by Proposition \ref{propannulardiagramiffconjugate} there exists an annular diagram over $\mathcal{Q}$ that contains a minimal number of triangles among all annular diagrams having boundary label $(w,v)$ and a minimal number of squares among such diagrams. By Proposition \ref{propcompleteclassificationofdualcurvesinsmalldiagramsoverq} every dual curve in $D$ is either a segment-like dual curve intersecting both $\partial_{\out}D$ and $\partial_{\inn}D$, or a homotopically non-trivial circle-like dual curve that does not intersect any other circle-like dual curve or the circle of a circular dual curve, or a circular dual curve whose circle does not intersect any circle-like dual curve or the circle of another circular dual curve. Viewing the new squares that consist of two triangles as a square in $D$ where a segment- and circle-like dual curve meet, like in the proof of Proposition \ref{propcompleteclassificationofdualcurvesinsmalldiagramsoverq}, we can even assume that $D$ only contains segment-like dual curves intersecting both $\partial_{\out}D$ and $\partial_{\inn}D$, and homotopically non-trivial circle-like dual curves that do not intersect any other circle-like dual curve.
    
    Now, to obtain the sequence of words that differ by syllable shuffling, cyclic permutation or FCP $\varphi$-cyclic permutation we do the same as in the proof of Theorem \ref{thmweakconjugacycriterion}. The only difference is that a crossing of two dual curves now corresponds to a syllable shuffle (potentially together with two cyclic permutations) instead of a letter shuffle, and that a circle-like dual curve labeled $v^k$ for some $v \in V$ and $k \in \mathbb{N}$ corresponds to $k$ FCP $\varphi$-cyclic permutations instead of one.
\end{proof}

See Example \ref{exconcreteexample2} for a concrete example together with a visualization.

\begin{remark}
\label{remconvertingdiagrams}
    The fact that a circular dual curve can be interpreted as a circle-like dual curve together with a segment-like dual curve also has an interpretation on the level of words. There, splitting a syllable into two syllables, shuffling one of them past every other syllable in the word and joining them again is the same as performing $k$ FCP $\varphi$-cyclic permutations, where $k$ is the exponent of the syllable that was shuffled past every other syllable. Here it is important that the word is cyclically reduced as otherwise the exponent of the syllable might not be the same as after splitting it and shuffling one part past every other syllable.
    
    This observation also explains why circular dual curves cannot appear in minimal area annular diagrams over $\mathcal{Q}_{\std}$. On the one hand, there are no squares where all the edges are labeled by the same generator in a diagram over $\mathcal{Q}_{\std}$. On the other hand, we can still realize what happens on the word level, on the level of diagrams over $\mathcal{Q}_{\std}$. We see this by making the following observation: We can easily translate a diagram over $\mathcal{Q}$ into one over $\mathcal{Q}_{\std}$. A square whose sides are labeled by $a^n$ and $b^m$ can be translated into a rectangle of $nm$ squares whose sides are labeled by $a$ and $b$. A triangle whose sides are labeled by $a^n$, $a^m$ and $a^k$ such that $n+m = k$ can be translated into a diagram consisting of $k + 1$ vertices and and $k$ edges where the $i$-th edge connects the $i$-th and $(i+1)$-th vertex and points at the latter. The edges are labeled by $a$. Now one can just translate a diagram over $\mathcal{Q}$ that contains a circular dual curve into a diagram over $\mathcal{Q}_{\std}$ to see what happens on the word level, on the level of diagrams over $\mathcal{Q}_{\std}$.
\end{remark}

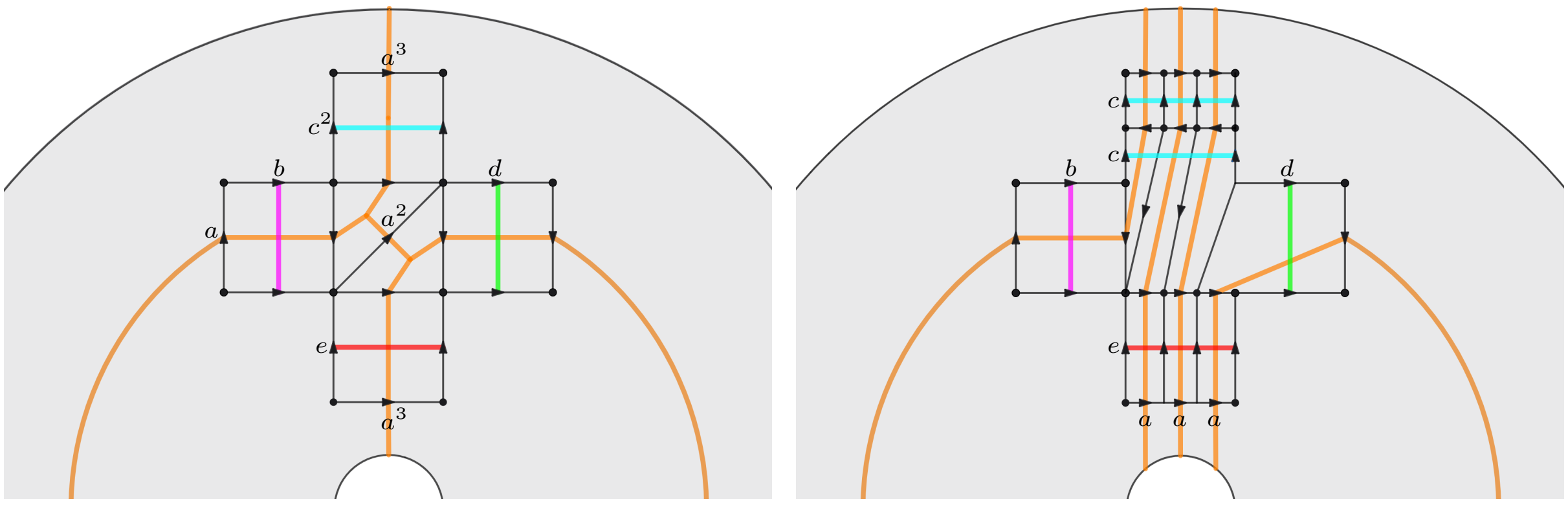
\begin{figure}[H]
    \centering
    \input{X_pictures/X35_converting_diagrams_1}
    \input{X_pictures/X36_converting_diagrams_2}
    \caption{A circular dual curve and four intersecting dual curves in an annular diagram over $\mathcal{Q}$ (on the left) and its equivalent (as in Remark \ref{remconvertingdiagrams}) in a diagram over $\mathcal{Q}_{\std}$ (on the right). For clarity we do not label every edge but only the arcs of the dual curves. Note that we can also see, by looking at the blue dual curve, why syllables with even exponents do not invert other syllables.}
    \label{fig:converting diagrams}
\end{figure}

\begin{corollary}
    The conjugacy problem in T-RAAGs is solvable.
\end{corollary}
\begin{proof}
    Given two words $w = w_1 \dots w_n,$ $v = v_1 \dots v_m \in S^*$, we can use the algorithm in the proof of Corollary \ref{corwordproblemintraags} to reduce them. We can now do the same for all cyclic permutations of $w$ and $v$ until they are cyclically reduced. As the syllable length decreases with each reduction step, this algorithm terminates at some point. We can now compute the (finite!) set of all words, that differ from $w$ by a sequence of syllable shuffles, cyclic permutations and FCP $\varphi$-cyclic permutations. If $v$ is contained in this set, $w$ and $v$ represent conjugate elements, if not, they do not.
\end{proof}

\begin{example}
    \label{exconcreteexample2}
    We consider the T-RAAG based on the following mixed graph:
    $$
    \begin{tikzpicture}
        \node[text width=2cm, anchor=west, right] at (-1.5,0)
        {$\Gamma =$};
        \draw (0,0) -- (1,0.25);
        \draw (0,0) -- (2,-0.5);
        \draw (2,-0.5) -- (4,0);
        \draw (2,-0.5) -- (4,-1);
        \draw [-{Stealth[length=2mm]}] (2,0.5) -- (0.9,0.225  );
        \filldraw (0,0) circle (2pt) node[anchor=south]{$b$};
        \filldraw (2,0.5) circle (2pt) node[anchor=south]{$a$};
        \filldraw (2,-0.5) circle (2pt) node[anchor=south]{$c$};
        \filldraw (4,0) circle (2pt) node[anchor=south]{$e$};
        \filldraw (4,-1) circle (2pt) node[anchor=south]{$d$};
        \filldraw (4,1) circle (2pt) node[anchor=south]{$f$};
    \end{tikzpicture}
    $$
    Now, consider the words $w_1 = a^2 b^2 a c^3 a^{-2}$ and $w_2 = a \mo d c^3 d\mo b^2 $. To check whether these two words represent conjugate elements, we first join syllables until we find a reduced word that represents the respective element:
    $$
    w_1 = a^2 b^2 a c^3 a^{-2} = _{T(\Gamma)} b^2 a^2 a c^3 a^{-2} =_{T(\Gamma)} b^2 a^3 c^3 a^{-2}
    $$
    and
    $$
    w_2 = a \mo d c^3 d\mo b^2 =_{T(\Gamma)} a \mo c^3 d d\mo b^2 =_{T(\Gamma)} a \mo c^3 b^2
    $$
    Note that here $a^2$ does not get inverted when shuffling past $b^2$ as the exponent of $b^2$ is even. Now we cyclically reduce them:
    $$
    w_1 =_{T(\Gamma)} b^2 a^3 c^3 a^{-2} =_{T(\Gamma)} a^3 b^2 c^3 a^{-2} \sim b^2 c^3 a^{-2} a^3 =_{T(\Gamma)} b^2 c^3 a
    $$
    and $w_2$ is already cyclically reduced. Now, we compare the words and check whether they differ by a sequence of syllable shuffling, cyclic permutation, and FCP $\varphi$-cyclic permutation. This is indeed the case, as $b$ can shuffle past every syllable in $a \mo b^2 c^3$, does not get inverted by doing so and inverts $a$. So we can perform first an FCP $\varphi$-cyclic permutation, then a cyclic permutation, a syllable shuffle and finally again a cyclic permutation. Hence, we have 
    $$
    b^2 c^3 a \sim b b^2 c^3 a b\mo =_{T(\Gamma)} b^2 c^3 a\mo b b\mo =_{T(\Gamma)} b^2 c^3 a \mo \sim a \mo b^2 c^3 =_{T(\Gamma)} b^2 a\mo c^3 \sim a\mo c^3 b^2.
    $$
    So $w_1$ and $w_2$ indeed represent conjugate elements in $T(\Gamma)$. See Figure \ref{fig:exampleannulardiagramoverQ} for the corresponding annular diagram. Note that as $b^2$ is a floating syllable we could have also performed several different sequences of moves that would have led to different annular diagrams.
    \begin{figure}[htbp]
        \centering
        \input{X_pictures/X28_concrete_example_annular_diagram}
        \caption{Two segment-like and one circular dual curve in the annular diagram that corresponds to the sequence of words above.}
        \label{fig:exampleannulardiagramoverQ}
    \end{figure}
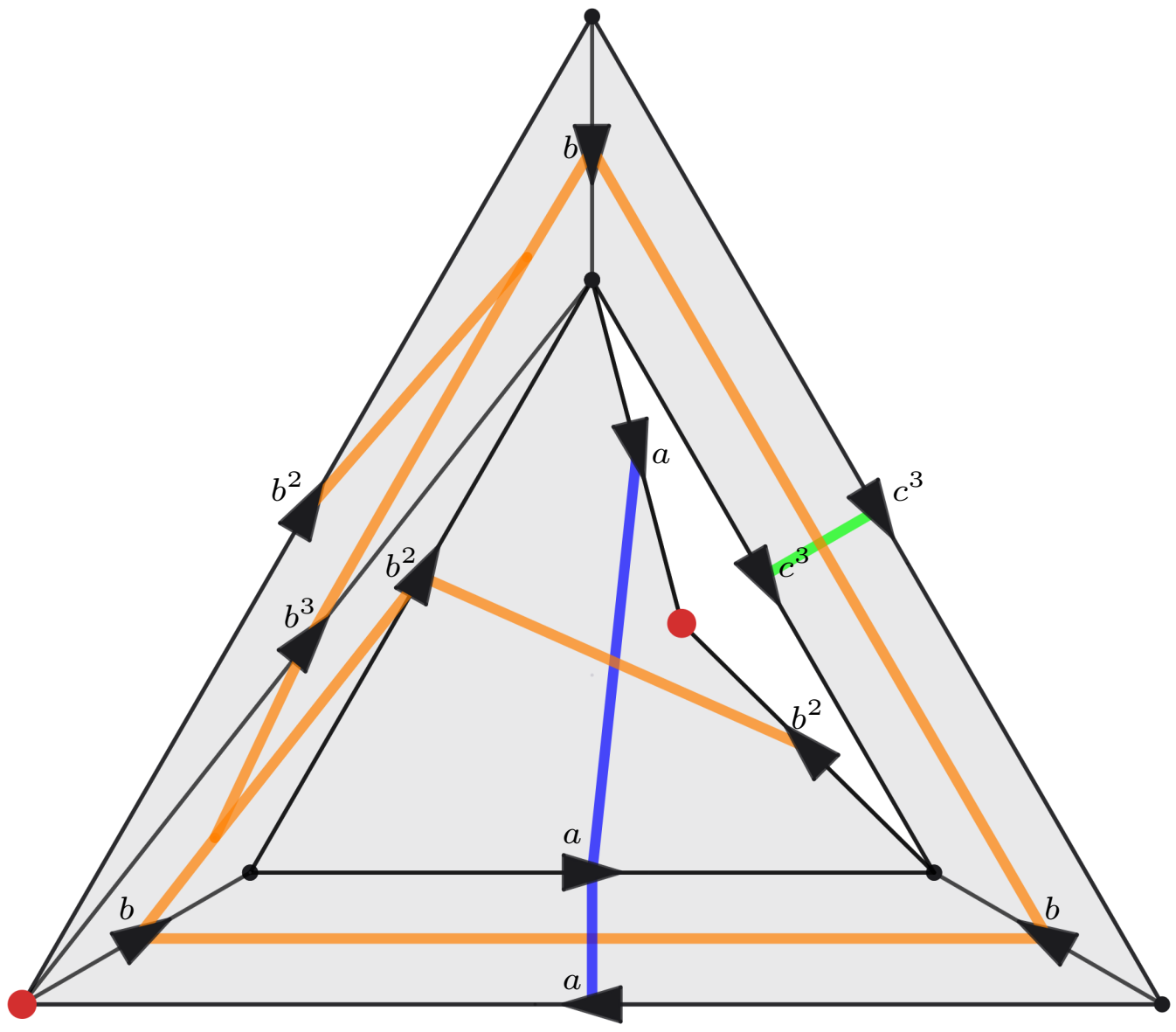
\end{example}

%% file: X_pictures/X24_cutting_a_diagram_a.tex
\begin{overpic}[width=0.3\textwidth]{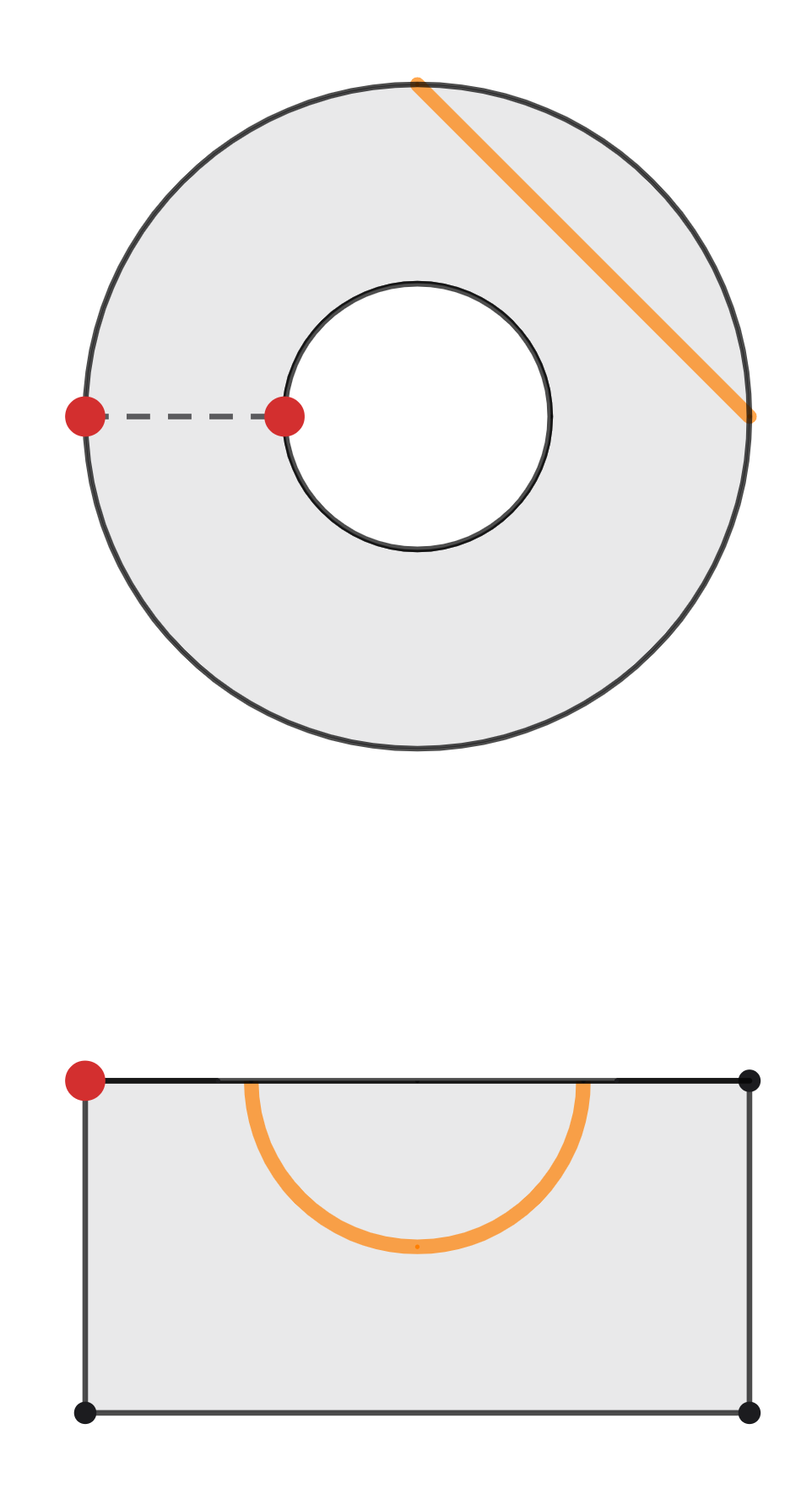}
        
        \put(40, 50){\small $D$}
        \put(30, 14){\small $\gamma$}
        \put(42, 82){\small $\gamma$}
        
        \put(8, 86){\small $v$}
        \put(22, 76){\small $w$}
        \put(12, 73){\small $u$}
        \put(26, 38){$\downarrow$}

        \put(43.2, 15){\small $u \mo$}
        \put(2, 15){\small $u$}
        \put(26, 29){\small $v$}
        \put(26, 7){\small $w$}

\end{overpic}

%% file: X_pictures/X25_cutting_a_diagram_b.tex
\begin{overpic}[width=0.3\textwidth]{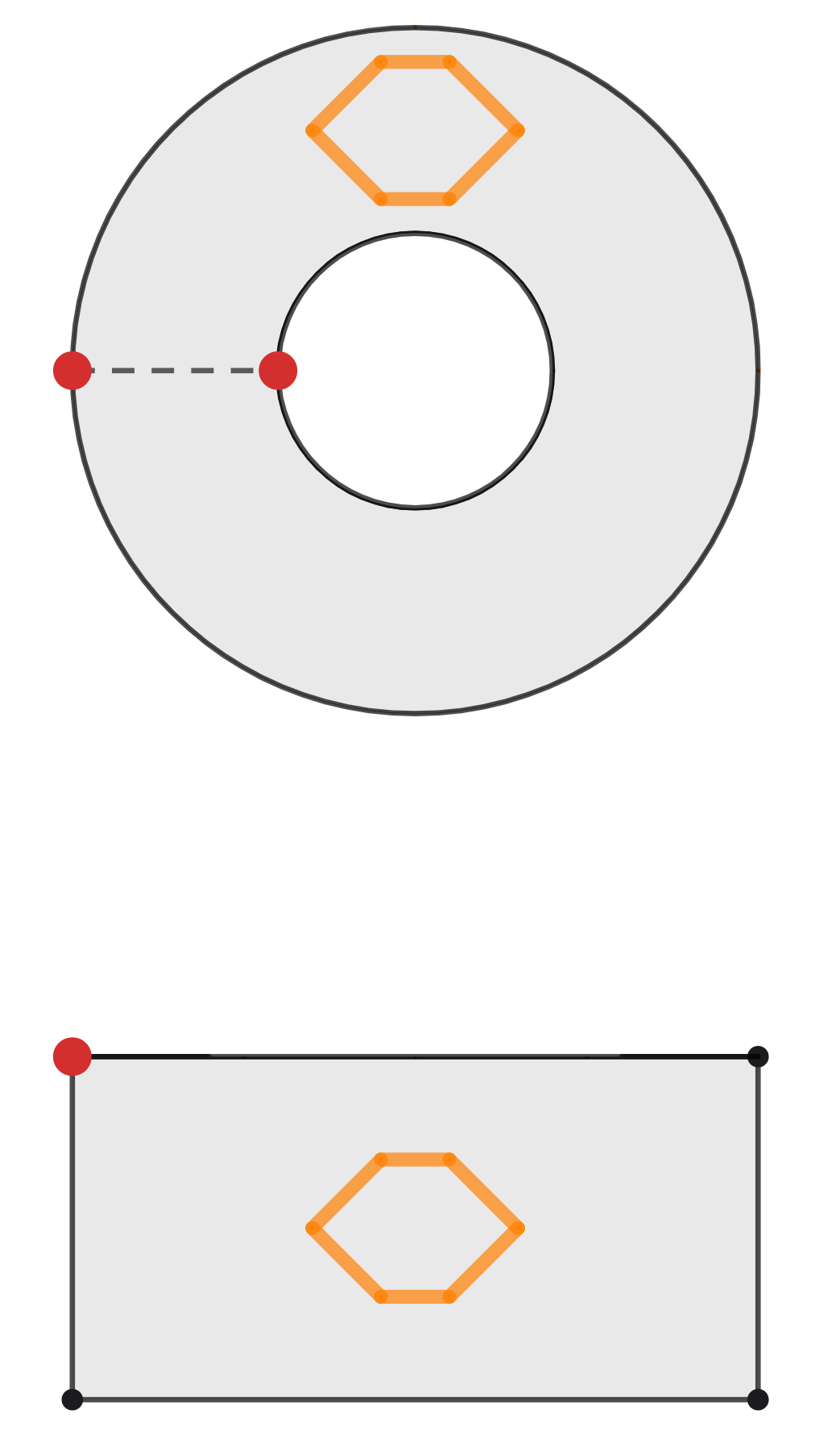}
        
        \put(43.5, 51){\small $D$}
        \put(34, 18){\small $\gamma$}
        \put(36, 86){\small $\gamma$}
        
        \put(8, 90){\small $v$}
        \put(22, 77){\small $w$}
        \put(11, 75){\small $u$}
        \put(27, 37){$\downarrow$}

        \put(45.5, 12){\small $u \mo$}
        \put(1, 12){\small $u$}
        \put(27, 27.5){\small $v$}
        \put(27, 3.5){\small $w$}

\end{overpic}

%% file: X_pictures/X26_cutting_a_diagram_c.tex
\begin{overpic}[width=0.314\textwidth]{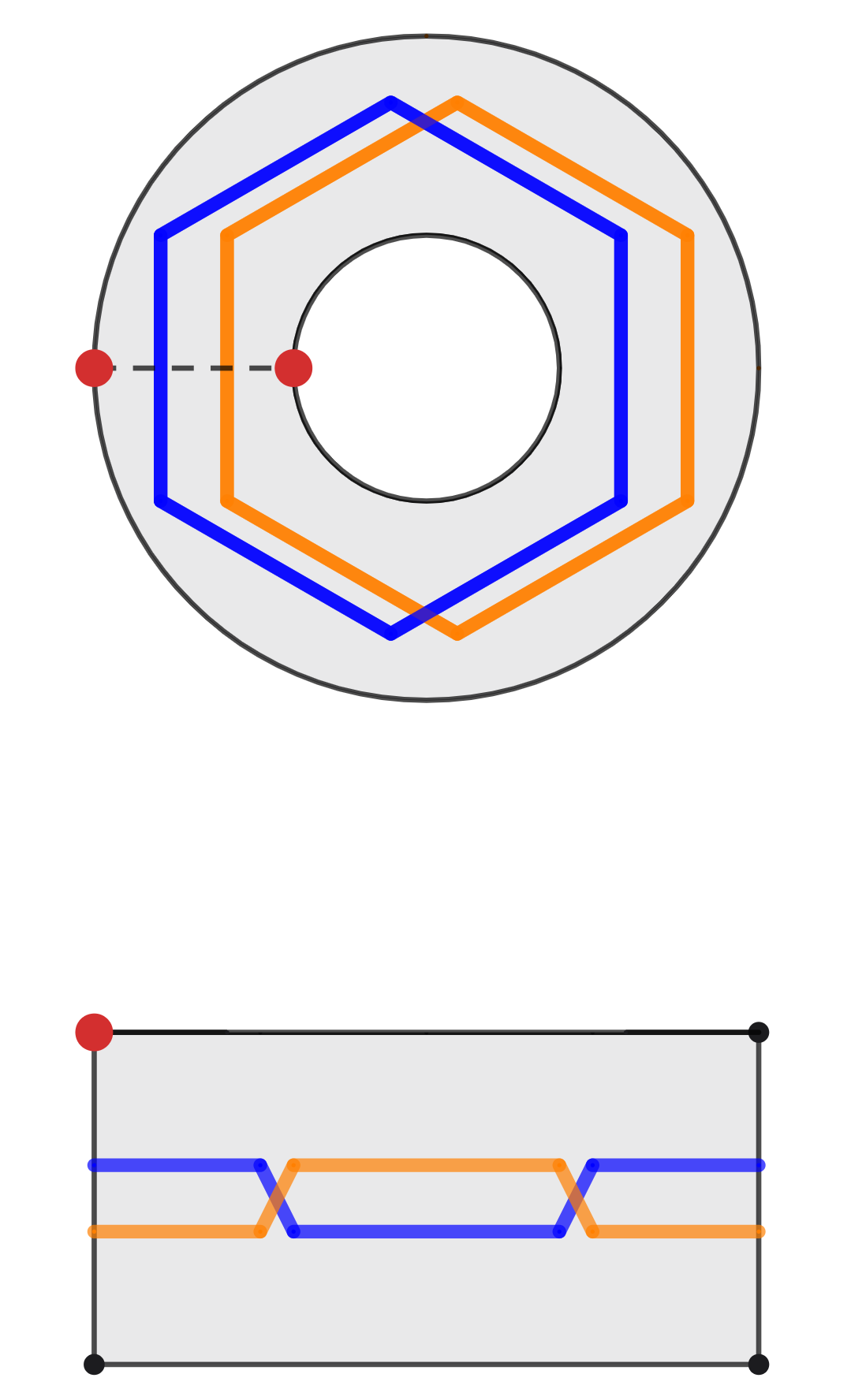}
        
        \put(45, 51){\small $D$}
        \put(34, 18){\small $\gamma$}
        \put(40, 89){\small $\gamma$}
        \put(34, 8){\small $\delta$}
        \put(34.5, 83.5){\small $\delta$}
        
        \put(9.5, 90){\small $v$}
        \put(23.5, 77){\small $w$}
        \put(12.5, 75){\small $u$}
        \put(29, 37){$\downarrow$}

        \put(47, 12){\small $u \mo$}
        \put(2.5, 12){\small $u$}
        \put(29, 27.5){\small $v$}
        \put(29, 3.5){\small $w$}

\end{overpic}

%% file: X_pictures/X29_types_of_dual_curves.tex
\begin{overpic}[width=0.78\textwidth]{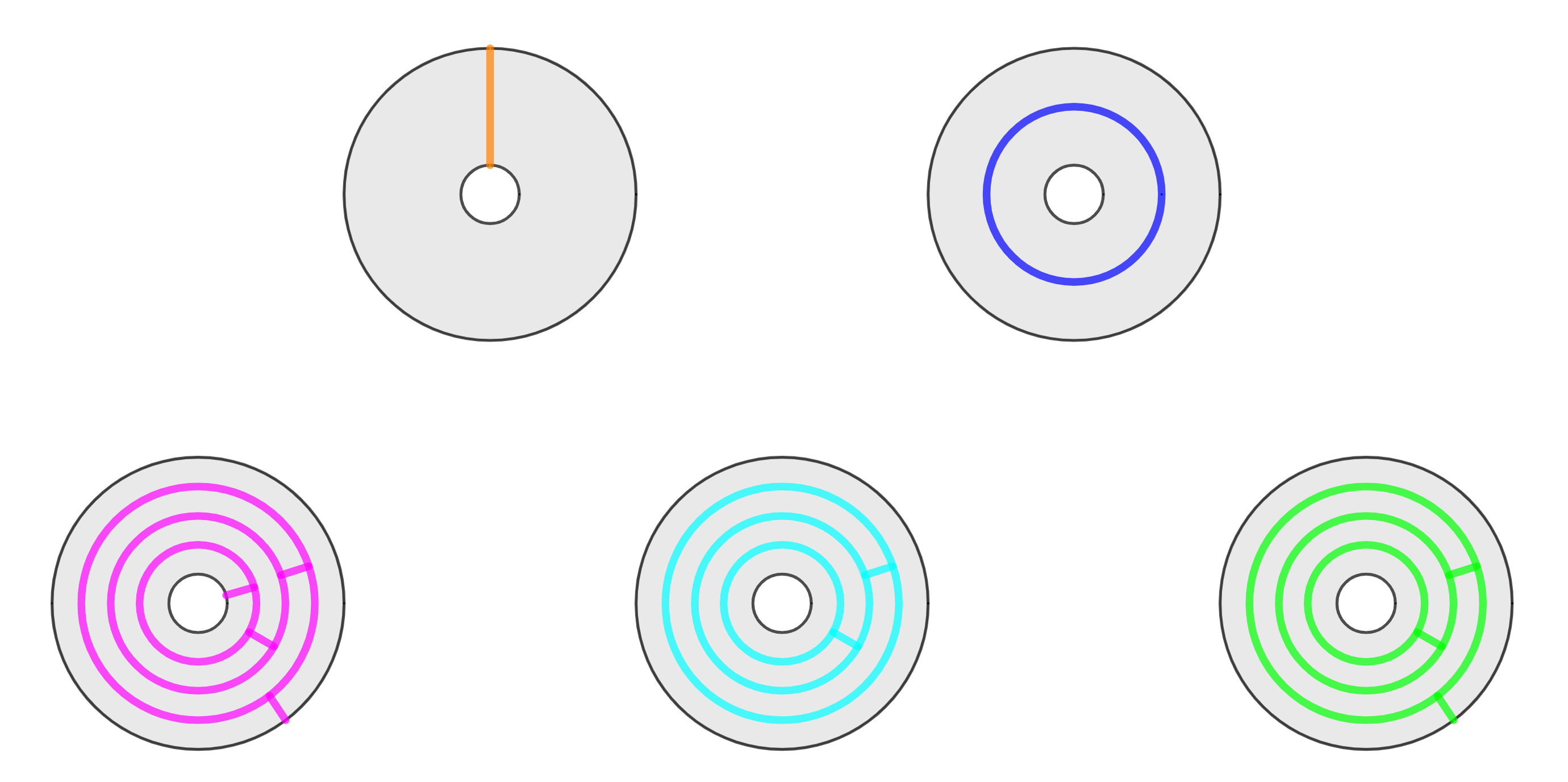}
        
        \put(16.5, 37){\small (i)}
        \put(52.5, 37){\small (ii)}
        \put(-4, 10){\small (iii)}
        \put(33, 10){\small (iv)}
        \put(71, 10){\small (v)}
        
\end{overpic}


%% file: X_pictures/X30_oriented_the_same_relative_to.tex
\begin{overpic}[width=0.9\textwidth]{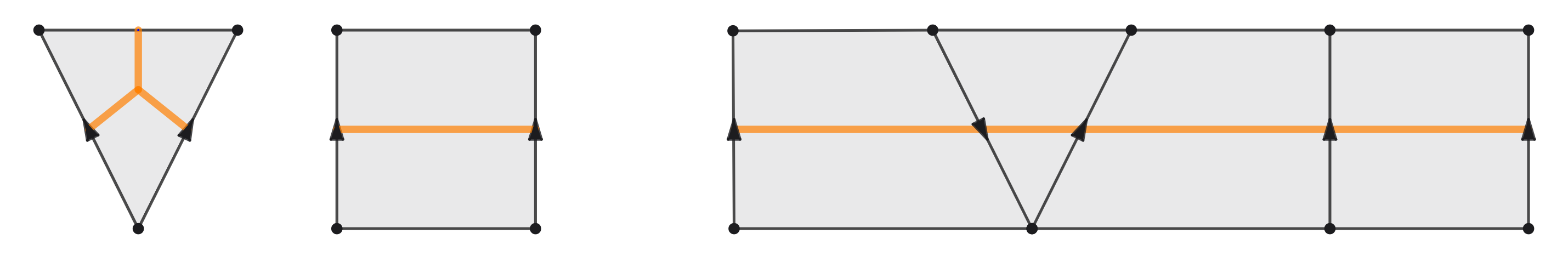}
        
        \put(-2, 7){\small (i)}
        \put(40, 7){\small (ii)}

        \put(2.5, 7){\small $e_1$}
        \put(13, 7){\small $e_2$}
        
        \put(18.5, 7){\small $e_1$}
        \put(35, 7){\small $e_2$}

        \put(44, 7){\small $e_1$}
        \put(98.3, 7){\small $e_2$}
        
\end{overpic}


%% file: X_pictures/X31_new_square.tex
\begin{overpic}[width=0.9\textwidth]{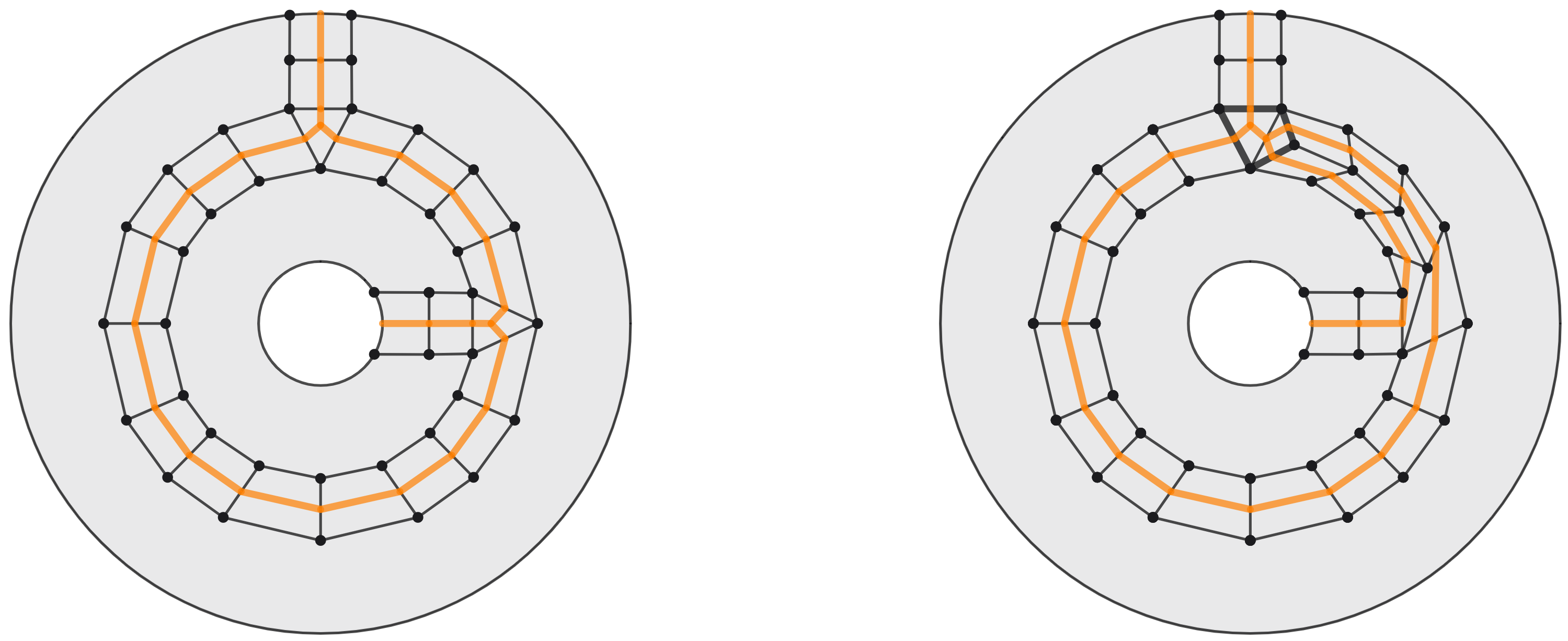}
        
        \put(48, 19){$\to$}
        \put(6, 16){$C_i$}
        \put(65, 16){$C_i'$}

\end{overpic}


%% file: X_pictures/X34_deleting_arcs.tex
\begin{overpic}[width=0.4\textwidth]{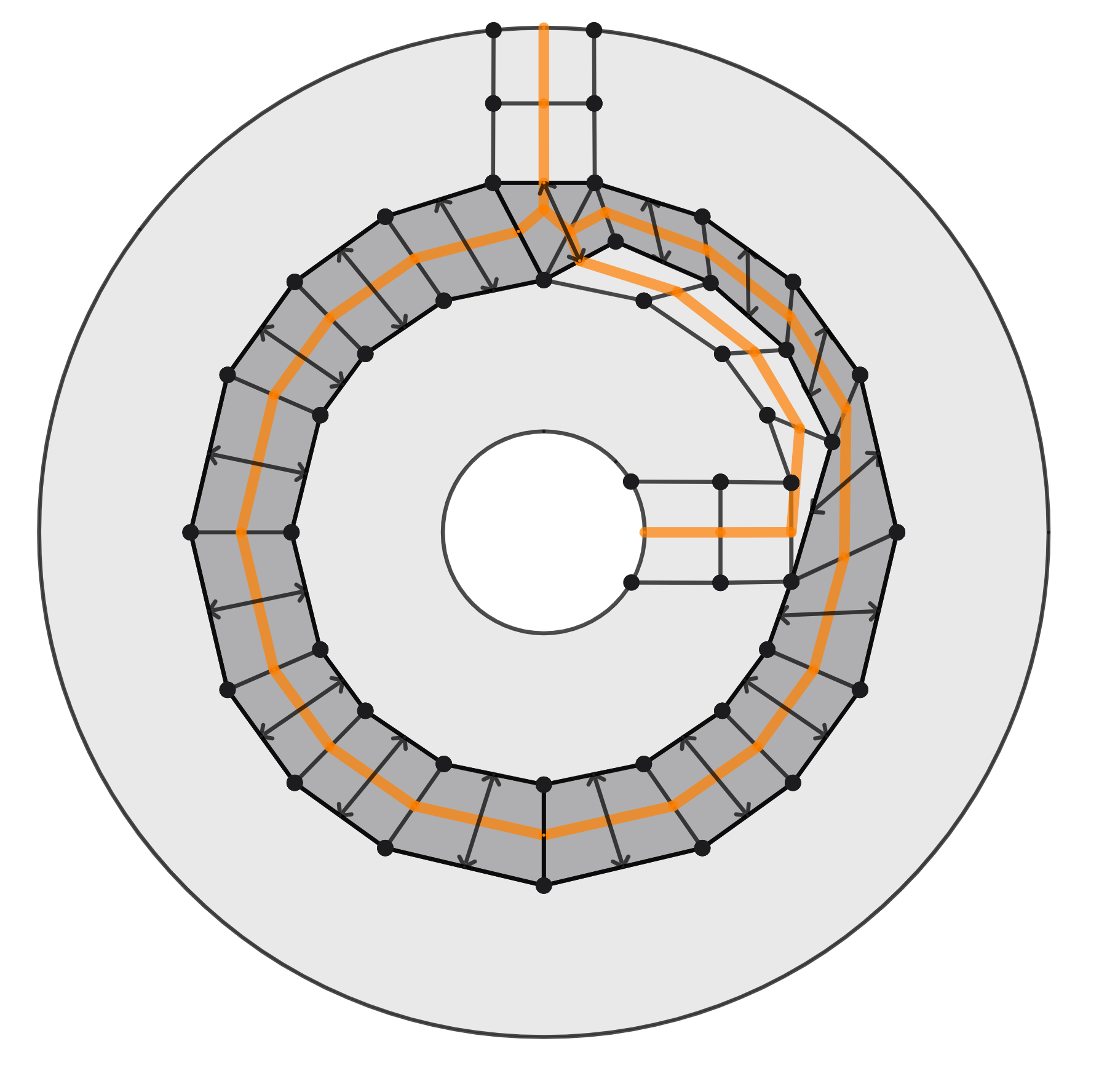}
        
        \put(11, 42){$C_i'$}

\end{overpic}

%% file: X_pictures/X32_orientation_cases_new_square.tex
\begin{overpic}[width=0.8\textwidth]{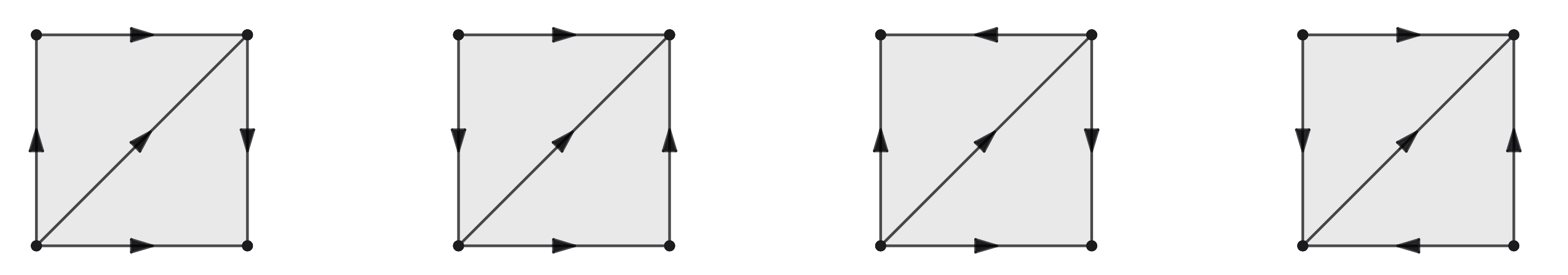}
        
        \put(18, -4){$a<b$}
        \put(73, -4){$a>b$}

        \put(0, 8){\small $a$}
        \put(13.5, 8){\small $a$}
        \put(27, 8){\small $a$}
        \put(40.5, 8){\small $a$}
        \put(54, 8){\small $a$}
        \put(67.5, 8){\small $a$}
        \put(81, 8){\small $a$}
        \put(94.5, 8){\small $a$}

        \put(8, 9.5){\small $b$}
        \put(35, 9.5){\small $b$}
        \put(62.4, 9.5){\small $b$}
        \put(89.4, 9.5){\small $b$}

        \put(6, 16){\small $b-a$}
        \put(33, 16){\small $b+a$}
        \put(59.5, 16){\small $a-b$}
        \put(86.5, 16){\small $a+b$}

        \put(6, 2.5){\small $b+a$}
        \put(33, 2.5){\small $b-a$}
        \put(59.5, 2.5){\small $a+b$}
        \put(86.5, 2.5){\small $a-b$}

\end{overpic}


%% file: X_pictures/X33_orientation_cases_new_square_2.tex
\begin{overpic}[width=0.57\textwidth]{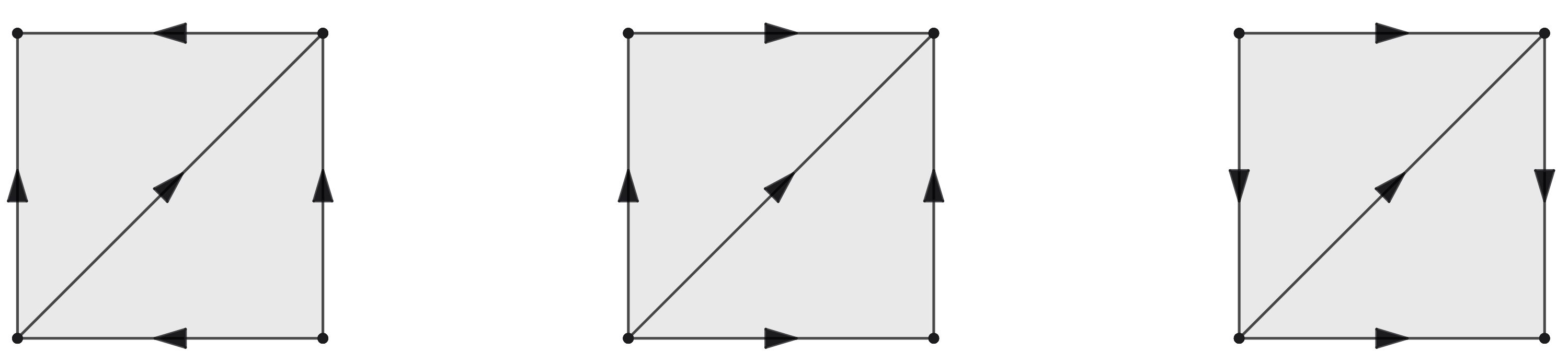}
        
        \put(6.7, -6){$a>b$}
        \put(45.5, -6){$a<b$}
        \put(76, -6){$a<b$ or $a>b$}

        \put(-2, 10){\small $a$}
        \put(17.5, 10){\small $a$}
        \put(37, 10){\small $a$}
        \put(56.5, 10){\small $a$}
        \put(76, 10){\small $a$}
        \put(95.5, 10){\small $a$}

        \put(9.5, 12){\small $b$}
        \put(48.5, 12){\small $b$}
        \put(87.5, 12){\small $b$}

        \put(6.7, 22){\small $a-b$}
        \put(45.5, 22){\small $b-a$}
        \put(84.3, 22){\small $a+b$}

        \put(6.7, 2.5){\small $a-b$}
        \put(45.5, 2.5){\small $b-a$}
        \put(84.3, 2.5){\small $a+b$}

\end{overpic}


%% file: X_pictures/X43_deleting_two_circles_1.tex
\begin{overpic}[width=0.49\textwidth]{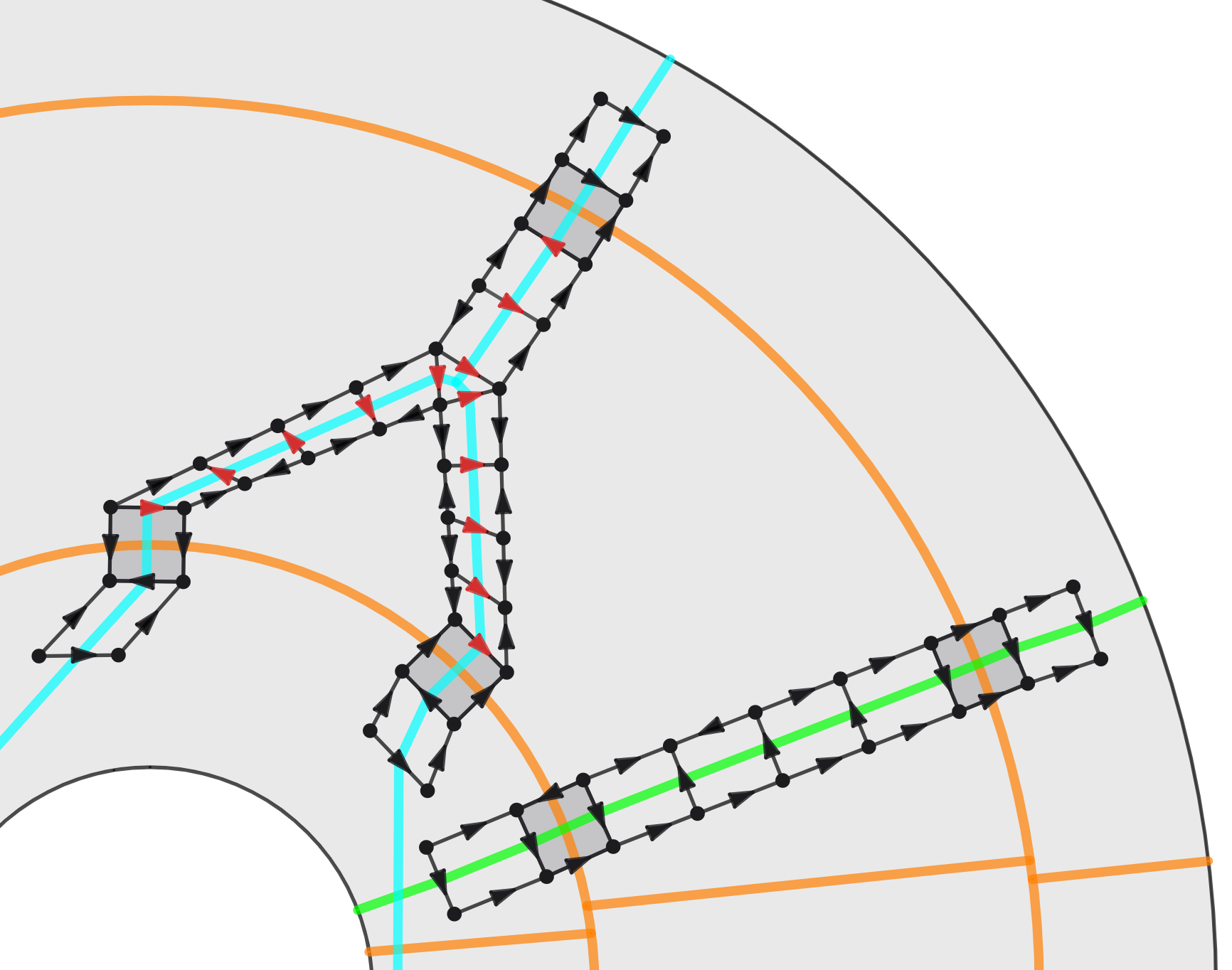}

        \put(1, 72.5){\small $C_1'$}
        \put(1, 36){\small $C_2'$}
        \put(93, 10){\small $\gamma$}
        \put(54, 75){\small $\delta_1$}
        \put(94.5, 30){\small $\delta_2$}
        
\end{overpic}

%% file: X_pictures/X44_deleting_two_circles_2.tex
\begin{overpic}[width=0.49\textwidth]{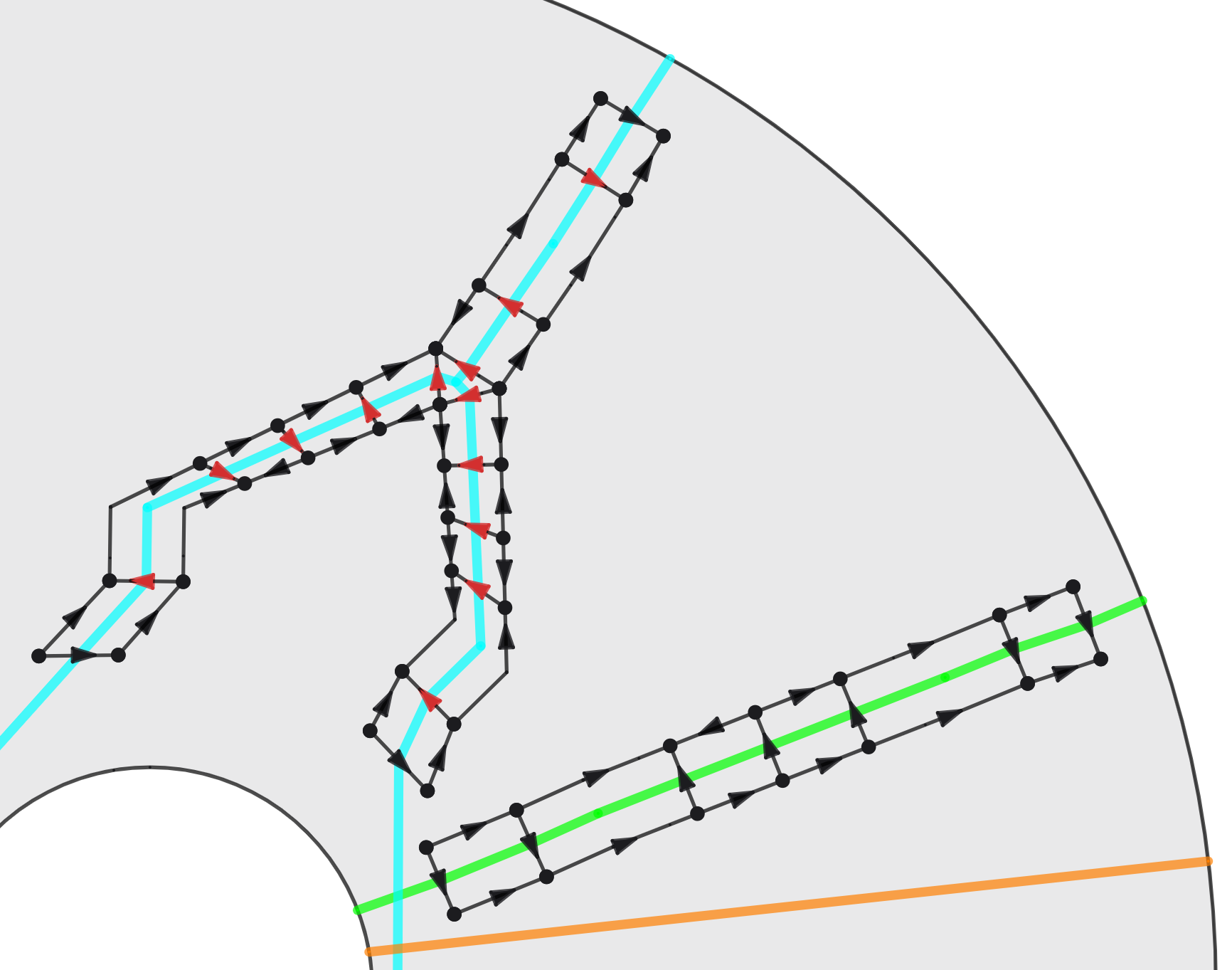}
        \put(93, 10){\small $\gamma$}
        \put(54, 75){\small $\delta_1$}
        \put(94.5, 30){\small $\delta_2$}

\end{overpic}

%% file: X_pictures/X45_dual_curve_type_iv.tex
\begin{overpic}[width=0.4\textwidth]{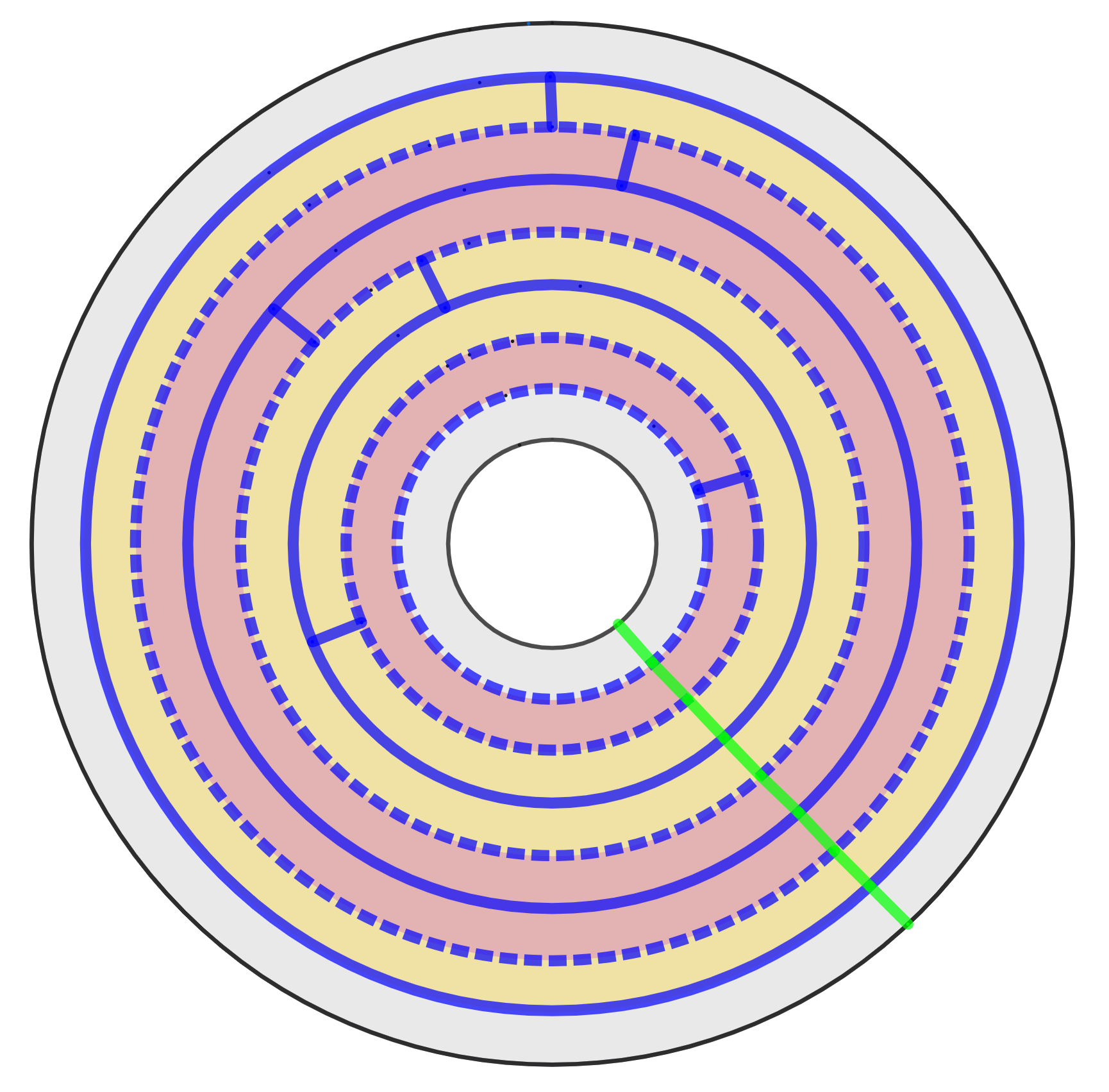}
        \put(90.5, 34){\small $\gamma$}
        \put(83.5, 11.5){\small $\delta$}
        \put(88, 80){\small $D$}

\end{overpic}

%% file: X_pictures/X35_converting_diagrams_1.tex
\begin{overpic}[width=0.49\textwidth]{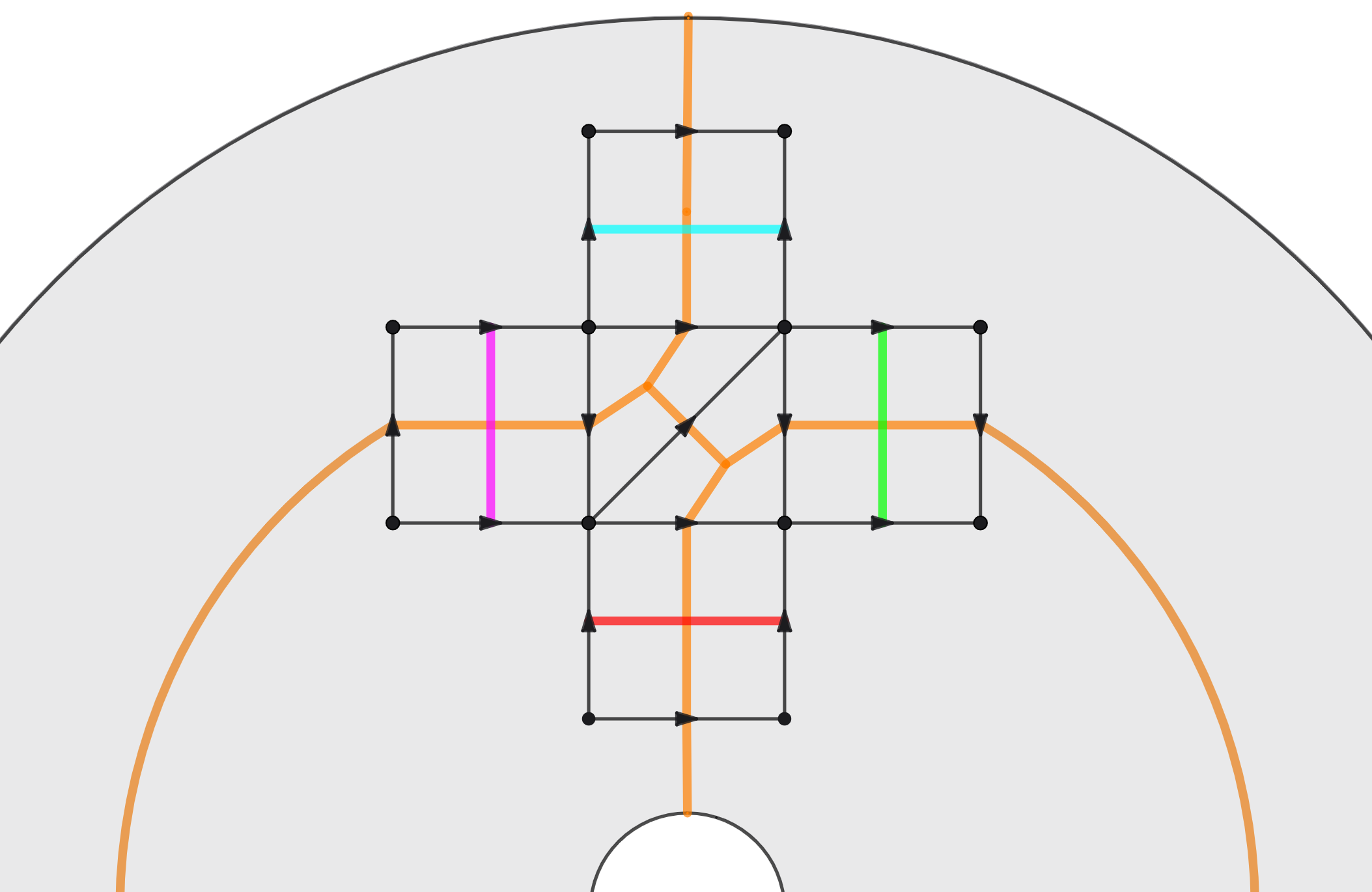}
        
        \put(49, 56.5){\tiny $a^3$}
        \put(49, 9){\tiny $a^3$}
        \put(49, 35.5){\tiny $a^2$}
        \put(26, 34){\tiny $a$}
        \put(35, 42){\tiny $b$}
        \put(39.5, 47.5){\tiny $c^2$}
        \put(63, 42){\tiny $d$}
        \put(40.5, 19){\tiny $e$}

\end{overpic}

%% file: X_pictures/X36_converting_diagrams_2.tex
\begin{overpic}[width=0.49\textwidth]{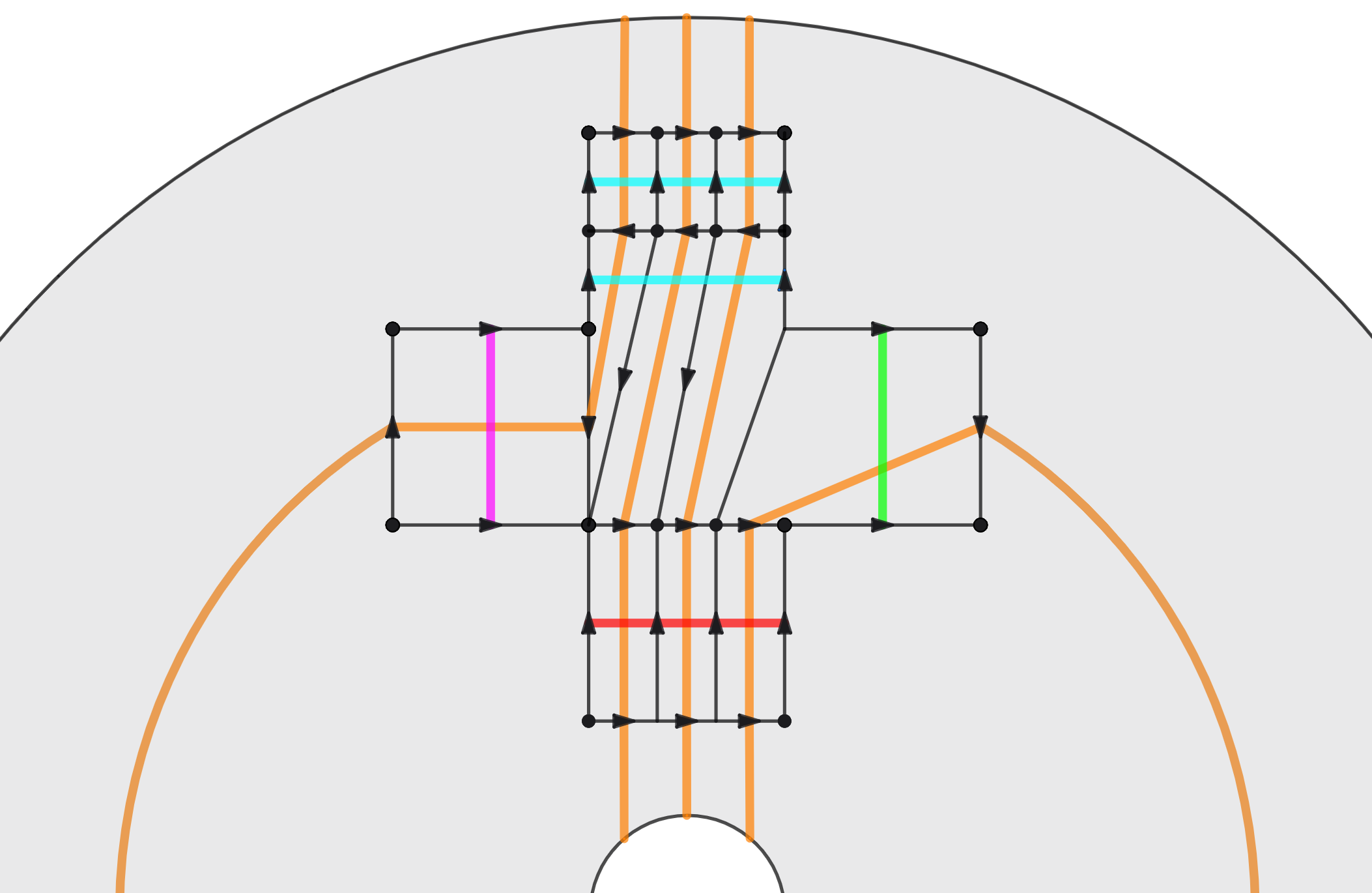}
        
        
        \put(44.5, 9.5){\tiny $a$}
        \put(49, 9.5){\tiny $a$}
        \put(53.5, 9.5){\tiny $a$}
        
        
        \put(35, 42){\tiny $b$}
        
        \put(40.5, 51){\tiny $c$}
        \put(40.5, 44){\tiny $c$}
        
        \put(63, 42){\tiny $d$}
        \put(40.5, 19){\tiny $e$}

\end{overpic}

%% file: X_pictures/X28_concrete_example_annular_diagram.tex
\begin{overpic}[width=0.6\textwidth]{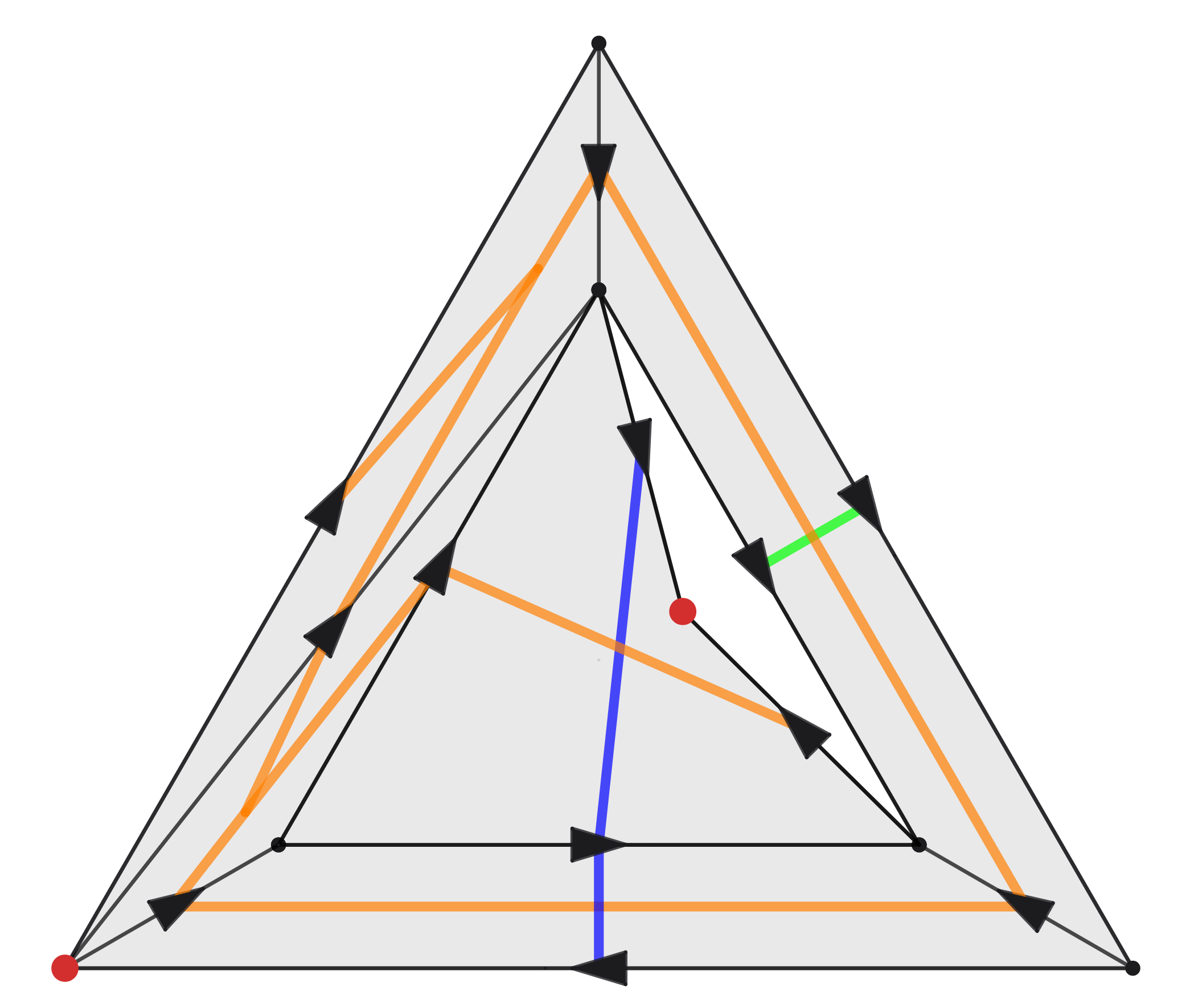}
        
        \put(25, 43){\tiny $b^2$}
        \put(34, 37){\tiny $b^2$}
        \put(66, 25){\tiny $b^2$}

        \put(48, 4.5){\tiny $a$}
        \put(48, 16){\tiny $a$}
        \put(55, 46){\tiny $a$}

        \put(13, 10){\tiny $b$}
        \put(86, 10){\tiny $b$}
        \put(48, 70){\tiny $b$}

        \put(74, 43){\tiny $c^3$}
        \put(65, 37){\tiny $c^3$}

        \put(26, 33){\tiny $b^3$}
        
\end{overpic}


%% file: 1.3_Conjugator_length_function.tex
In Section \ref{subsec1.3} we gave a solution to the conjugacy problem in T-RAAGs. In this section, we want to study the complexity of the conjugacy problem. More precisely, we want to compute the conjugator length function of T-RAAGs.

From now on, an annular diagram $D$ over $\mathcal{Q}$ will always contain a minimal number of triangles among all annular diagrams having the same boundary label. Let $D$ also contain a minimal number of squares among all diagrams containing a minimal number of triangles and having the same boundary label. Let the boundary label of $D$ further be cyclically reduced.

\subsection{Conjugator length functions}

\begin{definition}[Conjugator length function]
    Let $G$ be a group and $S \subset G$ a finite generating set. The \emph{conjugator length function} of $G$ (with respect to $S$) is
    $$
    \CLF_{G,S} : \mathbb{N} \to \mathbb{N}; \; n \mapsto \max_{a,b \in G, \; |a|_S + |b|_S \leq n} \quad \min_{c\in G, \; cac \mo = b} |c|_S.
    $$
\end{definition}

In words: The conjugator length function of a finitely generated group $G$ gives the optimal upper bound on the length of a shortest conjugator for any pair of conjugate elements as a function of the sum of the lengths of the elements.

\begin{remark}
    Geometrically, the conjugator length function gives an upper bound on the length of a shortest path from the outer to the inner fixed vertex in the $1$-skeleton of an annular diagram that corresponds to conjugate elements whose lengths add up to a natural number $n$.
    Another way to measure the complexity of the annular diagrams is via the annular Dehn function, which gives an upper bound on the \emph{area} of annular diagrams that correspond to conjugate elements whose lengths add up to a natural number $n$. More on annular Dehn functions and the relation to the conjugator length function can be found in the recent work of Gillis \cite{gillis2025annulardehnfunctions}.
\end{remark}

\begin{remark}
    Often, these functions are considered only up to the following equivalence relation: for $f, g : \mathbb{N} \to \mathbb{N}$, we say that $f \preccurlyeq g$ holds if there exists a constant $C \in \mathbb{N}$ such that
    $$
    f(n) \leq Cg(Cn+C)+Cn+C
    $$
    is satisfied for all $n \in \mathbb{N}$. Naturally, we define $f \sim g$ if both $f \preccurlyeq g$ and $g \preccurlyeq f$ hold.
    
    It is easy to show that $\CLF_{G,X} \sim \CLF_{G,Y}$ for any finite generating sets $X$ and $Y$ of $G$. Therefore, it is sensible to use the notation $\CLF_G$ for the equivalence class of $\CLF_{G,X}$ (with respect to an arbitrary finite generating set $X$).
    
    When we say that a function $f: \mathbb{N} \to \mathbb{N}$ is at most linear, this means that $f \preccurlyeq g$ for a function $g : \mathbb{N} \to \mathbb{N}$ of the form $n \mapsto Cn$ (for some suitable $C \in \mathbb{N}$). Apart from this, this equivalence relation plays no further role in our subsequent investigations.
    For further information, we refer to the recent work by Gillis \cite{gillis2026conjugatorlengthfinitelypresented}.
\end{remark}

\subsection{Reduction to a special case}

In order to show that T-RAAGs have at most linear conjugator length function (with respect to the standard generating set $V$) we want to find for every pair of conjugate elements $a,b$ in a T-RAAG, a conjugating element that has length (with respect to $V$) at most $C(|a|_V + |b|_V)$ for some constant $C \in \mathbb{N}$ that does not depend on the elements. For this, we want to study annular diagrams a bit more. The first step is to give an upper bound on the number of FCP $\varphi$-cyclic permutations one might need to conjugate one element to another. Therefore we need the following lemma.

\begin{figure}[htbp]
    \centering
    \input{X_pictures/X37_shuffling_FCP_cp_1}
    \hspace{0.8cm}\includegraphics[width=0.45\textwidth]{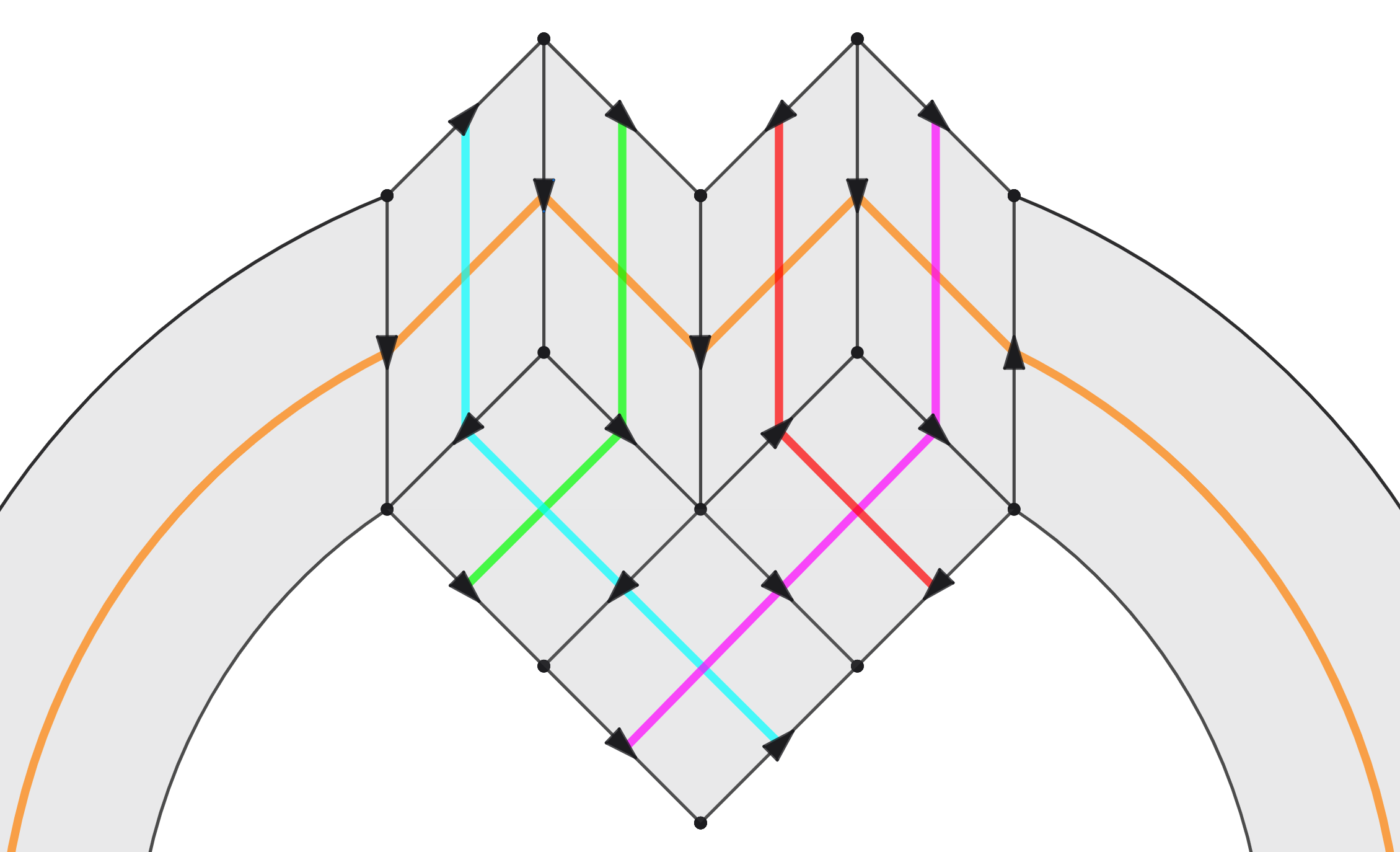}
    \caption{Swapping the annular subdiagrams like in Lemma \ref{lemorderoftheringsdoesntmatter}.}
    \label{fig:orderoftherings}
\end{figure}

\begin{lemma}
    \label{lemorderoftheringsdoesntmatter}
    Let $D$ contain precisely one circle-like dual curve such that the squares it crosses are precisely the ones that intersect $\partial_{\out}D$ non-trivially. Then there exists an annular diagram $D'$ over $\mathcal{Q}$ such that
    \begin{enumerate}[label=(\roman*), font=\normalfont]
        \item $D$ and $D'$ have the same boundary label,
        \item $D'$ contains precisely one circle-like dual curve and the squares it crosses are precisely the ones that intersect $\partial_{\inn}D'$ non-trivially,
        \item the subdiagram $D_c$ of $D$ that consists of all squares where the circle-like and some segment-like dual curve cross is (up to orientation and order of the squares in $D_c$) the same as $D_c'$ in $D'$ (where $D_c'$ consists of all squares where the circle-like and some segment-like dual curve cross) and
        \item the subdiagram $D_s$ of $D$ that consists of all squares not contained in $D_c$ is (up to orientation of the squares in $D_s$) the same as $D_s'$ in $D'$ (where $D_s'$ consists of all squares not contained in $D_c'$).
    \end{enumerate}
\end{lemma}
\begin{proof}
    There are two ways to prove this. The first is to consider the operations on the words. Recall that $D_c$ corresponds to an FCP $\varphi$-cyclic permutation. Then the statement of the lemma is that it does not matter whether we first perform an FCP $\varphi$-cyclic permutation and then perform a sequence of syllable shuffles (and cyclic permutations) or the other way around. But this follows easily from the fact that the value of $\varphi$ of a syllable does not depend on the position of the syllable in the word and $\varphi$ is commuting with itself in the sense of the third property in Remark \ref{rempropertiesofphi}.
    
    The second way to prove the lemma is to consider the diagrams itself. For an illustration, see Figure \ref{fig:orderoftherings}. We construct the new diagram step by step. First, we remove the squares contained in $D_c$ from $\partial_{\out}D_s$ and put them back at $\partial_{\inn}D_s$, taking the new order and orientation of the squares into account. We do this square by square. This is possible because if a square does not fit into the diagram, we can flip it at two different axes to make the orientations match. It is of course also important that the number of squares in $D_c$ where the orientation of the edges crossed by the circle-like dual curve get flipped, is still even (as it is necessary for an FCP $\varphi$-cyclic permutation). We obtain a diagram, where the inner and outer boundary labels match the inner and outer boundary labels of $D$ up to the signs of the exponents. To fix this, we define the orientation of the edges in $\partial_{\inn}D_c$ in the new diagram to be the same as the orientation of the edges in $\partial_{\inn}D_s$ in $D$. To keep this consistent, we trace out each segment-like dual curve and flip the orientation of the edges crossed by the dual curve if necessary, just like we did for the dual curves between two odd labeled circles in the proof of Lemma \ref{lemdualcurvesoftypeiii}. One easily convinces oneself that this is possible without changing anything else in the diagram. This finishes the construction of the new diagram.
\end{proof}

\begin{remark}
\label{remorderoftheringsdoesntmatter}
    Notice that this also works for the case where $D$ contains precisely two circle-like dual curves and no square where two segment-like dual curves cross. Then the lemma states that it does not matter in which order we perform FCP $\varphi$-cyclic permutations. The proof is essentially the same as for the preceding lemma. Furthermore, the proof also works exactly the same if $D_c$ consists of the $2$-cells crossed by the embedded circle in a circular dual curve. Hence, we again consider a circular dual curve as a circle-like dual curve together with a segment-like dual curve.
\end{remark}

\begin{corollary}
\label{corcircle-likedualcurvescanbeshuffledaround}
    Let $\alpha_1 \dots \alpha_k$ be a decomposition of $D$ into $k$ annular subdiagrams like in Theorem \ref{thmconjugacycriterion} or Theorem \ref{thmweakconjugacycriterion}. Then for each permutation of $\alpha_1 \dots \alpha_k$ that maintains the order of the annular subdiagrams that contain crossings of two segment-like dual curves, there is an annular diagram $D'$ over $\mathcal{Q}$ with the same boundary as $D$ and (up to order of the squares and orientation) precisely the same annular subdiagrams but in the order given by the permutation.
\end{corollary}
\begin{proof}
    It follows directly from Lemma \ref{lemorderoftheringsdoesntmatter} and Remark \ref{remorderoftheringsdoesntmatter} that if $\alpha_i$ is a annular subdiagram that contains a circle-like dual curve, we can shuffle it at every position in the sequence of annular subdiagrams.
\end{proof}

\begin{remark}
    Let $D$ contain exactly one circle-like dual curve $\gamma$ and no square where two segment-like dual curves cross. If $\gamma$ is labeled by an even power of a generator, there is a new diagram $D'$ with the same boundary label as $D$ but containing no squares. This follows directly from the fact that shuffling a syllable of even power past some other syllable does not invert the other syllable, so $\partial_{\inn}D$ and $\partial_{\out}D$ are labeled by the same word. So by Remark \ref{remdeletesubdiagramswithlabelw1...wnwn^-1...w1^-1} and the minimal number of squares in $D$ this case cannot occur.
    
    If $\gamma$ is labeled by an odd power of a generator, we might assume without loss of generality that the exponent of the syllable is $1$. This follows from Remark \ref{rempropertiesofphi} (ii). 
    Hence, we might assume that every circle-like dual curve in $D$ is labeled by a syllable of word length $1$.
\end{remark}

\begin{lemma}
\label{lemthereisatmostonecircle-likedualcurvepergenerator}
    There is at most one circle-like dual curve in $D$ that is labeled by $s \in V$.
\end{lemma}
\begin{proof}
    Assume for a contradiction that there are two circle-like dual curves in $D$ that are labeled by $s$. By Lemma \ref{lemorderoftheringsdoesntmatter} and Remark \ref{remorderoftheringsdoesntmatter} we may assume that one is a direct successor of the other. This corresponds to two FCP $\varphi$-cyclic permutations using the same generator $s$, that are performed directly in succession. But then it follows from Remark \ref{rempropertiesofphi} that these two FCP $\varphi$-cyclic permutations do not change the word at all, hence the inner and outer boundary of the annular subdiagram $D'$ that consists of exactly the squares where a segment-like dual curve and one of the two dual curves we are considering are crossing, are identical. Thus, by Remark \ref{remdeletesubdiagramswithlabelw1...wnwn^-1...w1^-1} we can decrease the area of $D$ by deleting the squares contained in $D'$, a contradiction to the fact that $D$ contains a minimal number of squares.
\end{proof}


We now want to see that we do not have to search for a shortest conjugator among all pairs of conjugate elements but it suffices to consider the cyclically reduced ones. For this, we show that we can cyclically reduce an element $a \in T(\Gamma)$ by conjugating it with an element of length at most $C|a|_V$ for some $C \in \mathbb{N}$ that does not depend on $a$. From now on, the length of an element in $T(\Gamma)$ will always be measured with respect to $V^\pm$, hence we will write $|g|$ instead of $|g|_V$ for $g \in T(\Gamma)$. The first half of the proof of the following proposition is inspired by a proof by Genevois \cite[Proposition 6.4]{genevois2019geometryvankampendiagrams} for graph products.

\begin{proposition}
\label{proplengthofconjugatortocyclredelt}
    For every $a \in T(\Gamma)$, there exist $b,g \in T(\Gamma)$ such that $a = gbg\mo$, $b$ is cyclically reduced, and such that $|b| \leq |a|$ and $|g| \leq |a|$.
\end{proposition}
\begin{proof}
    First, write $a$ as a reduced word
    $$
    g_1 \dots g_p \underbrace{c_1 \dots c_q}_{=: a'} g_p^{-1} \dots g_1^{-1}
    $$ 
    over $S$, where $a'$ is \emph{weakly cyclically reduced}; that is, $a'$ is reduced, and if there exist indices $1 \leq i < j \leq q$ such that $\supp(c_i) = \supp(c_j) = \{v\}$ and $v \in \St(c_1 \dots c_{i-1}) \cap \St(c_{j+1} \dots c_q)$, \\ then $\varphi_{c_1 \dots c_{i-1}}(c_i) \neq \varphi_{c_{j+1} \dots c_{q}}(c_j)^{-1}$. Note that $l(a) = l(a') + 2 \sum_{i=1}^p l(g_i)$.
    
    Now write $a'$ as a reduced word 
    $$
    a_1 \dots a_s x_1 \dots x_r  b_s \dots b_1
    $$
    over $S$, such that the following conditions hold:
    \begin{enumerate}[label=(\roman*), font=\normalfont]
        \item for each $1 \leq i \leq s$, we have $\supp(a_i) = \supp(b_i) = \{u_i\}$ for some $u_i \in V$,
        \item the vertices $u_1, \dots, u_s$ are pairwise adjacent in $\Gamma$, and
        \item there are no indices $1 \leq i < j \leq r$ such that $\supp(x_i) = \supp(x_j) = \{w\}$ for some $w \in V$, where $w \in \St(a_1 \dots a_s) \cap \St(x_1 \dots x_{i-1}) \cap \St(x_{j+1} \dots x_r)$.
    \end{enumerate}
    We have 
    $$
    l(a') = \sum_{i=1}^r l(x_i) + \sum_{i=1}^s (l(a_i) + l(b_i)).
    $$
    Note that either $\sum_{i=1}^s l(a_i) \leq l(a')/2$ or $\sum_{i=1}^s l(b_i) \leq l(a')/2$ holds. In the first case we consider
    \begin{equation*}
    \begin{split}
        a' &=_{T(\Gamma)} (a_1 \dots a_s)[x_1 \dots x_r(b_s \dots b_1)(a_1 \dots a_s)] (a_1 \dots a_s)^{-1} \\
        &=_{T(\Gamma)} (a_1 \dots a_s)\underbrace{[x_1 \dots x_r(b_s \varphi_{b_{s-1}\dots b_1a_1 \dots a_{s-1}}(a_s)) \dots (\varphi_{a_2 \dots a_s}(b_1a_1))]}_{=:\tilde{b}}(a_1 \dots a_s)^{-1};
    \end{split}
    \end{equation*}
    in the second case
    \begin{equation*}
    \begin{split}
        a' &=_{T(\Gamma)} (b_s \dots b_1)^{-1} [(b_s \dots b_1)(a_1 \dots a_s)x_1 \dots x_r](b_s \dots b_1) \\
        &=_{T(\Gamma)} (b_s \dots b_1)^{-1} \underbrace{[(\varphi_{b_s \dots b_2}(b_1a_1)) \dots (\varphi_{b_{s-1} \dots b_1 a_1 \dots a_{s-1}}(b_s) a_s)x_1 \dots x_r]}_{=:\tilde{b}}(b_s \dots b_1)^{-1}.
    \end{split}
    \end{equation*}
    In the following, we assume that the first case holds; the second case can be treated analogously. We claim that for any cyclic permutation of $\tilde{b}$, no two syllables can be joined together.
    
    First, notice that all the syllables of $\tilde{b}$ must be non-trivial since $a'$ is weakly cyclically reduced.
    Next, $x_1 \dots x_r$ must be reduced since it is a subword of the reduced word $a_1 \dots a_s x_1 \dots x_r b_s \dots b_1$; and $(b_s \varphi_{b_{s-1}\dots b_1a_1 \dots a_{s-1}}(a_s)) \dots (\varphi_{a_2 \dots a_s}(b_1a_1))$ must be reduced as well because the $u_i$ are pairwise distinct. Consequently, the only possibility for $x_1 \dots x_r(b_s \varphi_{b_{s-1}\dots b_1a_1 \dots a_{s-1}}(a_s)) \dots (\varphi_{a_2 \dots a_s}(b_1a_1))$ not to be reduced is that there exists some $i \in \{1,\dots,r\}$ such that $\supp(x_i) = \{u_j\}$ for some $j\in \{1,\dots, s\}$ and $x_i$ shuffles to the end in $x_1 \dots x_r$. But this is impossible since $x_1 \dots x_r b_s \dots b_1$ is reduced. Thus, we have proved that $\tilde{b}$ is reduced.
    
    Now, suppose there exists a cyclic permutation of $\tilde{b}$ (other than the identity) in which two syllables can be joined. Since the $u_i$ are pairwise distinct, only two cases need to be considered:
    \begin{enumerate}[label=(\roman*), font=\normalfont]
        \item Either there exists an $i \in \{1,\dots, r\}$ such that $\supp(x_i) = \{u_j\}$ for some $j \in \{1,\dots,s\}$, where $x_i$ can be shuffled to the beginning within the word $x_1 \dots x_r$; however, this is impossible, as it would mean that $a_1 \dots a_s x_1 \dots x_r$ is not reduced.
        \item Or there exist $1 \leq i < j \leq r$ such that $\supp(x_i) = \supp(x_j) = \{w\}$ for some $w \in V$, where $w$ is adjacent to all $u_k$ as well as to $\supp(x_k)$ for all $k > j$ and all $k < i$; however, this is impossible, as it would mean that $a_1 \dots a_s x_1 \dots x_r b_s \dots b_1$ fails to satisfy the third property mentioned above.
    \end{enumerate}
    Thus, our claim is proven: in no cyclic permutation of $\tilde{b}$ can two syllables be joined. Since
    $$
    a =_{T(\Gamma)} \underbrace{(g_1 \dots g_p a_1 \dots a_s)}_{=:\tilde{g}} \tilde{b} (g_1 \dots g_p a_1 \dots a_s)
    $$
    holds, it remains to estimate the lengths of $\tilde{b}$ and $\tilde{g}$ in order to complete the first part of the proof of our statement. We have
    \begin{align*}
        \begin{split}
            l(\tilde{b}) &= \sum_{i=1}^{r} l(x_i) + l(b_s \varphi_{b_{s-1}\dots b_1a_1 \dots a_{s-1}}(a_s)) + \dots + l(\varphi_{a_2 \dots a_s}(b_1a_1)) \\ &\leq \sum_{i=1}^{r} l(x_i) + \sum_{i=1}^{s} (l(b_i) + l(a_i)) = l(a') \leq l(a)
        \end{split}
    \end{align*}
    as well as
    $$
    l(\tilde{g}) \leq \sum_{i=1}^{p} l(g_i) + \sum_{i=1}^{s} l(a_i) \leq \sum_{i=1}^{p} l(g_i) + l(a')/2 = l(a)/2.
    $$
    The only thing left now is to manipulate $\tilde{b}$ a bit such we obtain a cyclically reduced word $b$. For better readability, write $\tilde{b} = w_1 \dots w_n$. As there is no cyclic permutation of $\tilde{b}$ in which two syllables can be joined, it remains to transform every floating syllable $w_i = v_{w_i}^{ k_i}$ of $\tilde{b}$ for $\{v_{w_i}\} = \supp(w_i)$ and $k_i \in \mathbb{Z} \setminus \{-1,0,1\}$ such that $\varphi_{w_1 \dots w_{i-1} w_{i+1} \dots w_n}(v) = v \mo$ in such a way that either $|k_i| = 1$ or $w_i$ disappears.
    
    To do so, start with the first floating syllable $w_i = v_{w_i}^{ k_i}$ in $\tilde{b}$ that satisfies the conditions above. Two cases can happen:
    
    Either $l(w_i)$ is odd, say $k_i = 2l_i+1$ for $l_i \in \mathbb{Z} \setminus \{0,-1\}$. We assume $l_i > 0$ here, the case where $l_i < 0$ follows analogously. Now split $w_i$ into two syllables, one of length $l_i$, the other of length $l_i+1$, shuffle the former past every syllable in $w_i$ besides the one with the same support and join the two syllables with the same support again and freely reduce to obtain one of length $1$. So we transformed $w$ into 
    $$
    \varphi_{v_{w_i}^{l_i}}(w_1) \dots \varphi_{v_{w_i}^{l_i}}(w_{i-1}) v_{w_i}^{(l_i+1)} \varphi_{w_1 \dots w_{i-1} w_{i+1} \dots w_n}(v_{w_i}^{l_i}) \varphi_{v_{w_i}^{l_i}}(w_{i+1}) \dots \varphi_{v_{w_i}^{ l_i}}(w_n)
    $$
    which is the same as
    $$
    \varphi_{v_{w_i}^{l_i}}(w_1) \dots \varphi_{v_{w_i}^{l_i}}(w_{i-1}) v_{w_i}^{1} \varphi_{v_{w_i}^{l_i}}(w_{i+1}) \dots \varphi_{v_{w_i}^{l_i}}(w_n),
    $$
    as we assumed $\varphi_{w_1 \dots w_{i-1} w_{i+1} \dots w_n}(v_{w_i}^{l_i}) = v_{w_i}^{-l_i}$. Notice that as we do so, we only flip the signs of the other syllables, hence it remains true that every cyclic permutation of the resulting word is reduced and that the second property of being cyclically reduced holds for all floating syllables before $v_{w_i}^{\pm 1}$.
    
    The second case is if $l(w_i)$ is even, say $k = 2l_i$ for $l_i \in \mathbb{Z}_{\neq 0}$. In this case, split $w_i$ into two syllables, both of length $l_i$, shuffle the former past every syllable in $w_i$ besides the one with the same support and join the two syllables with the same support again and freely reduce to delete $w_i$. So we transformed $w$ into 
    $$
    \varphi_{v_{w_i}^{l_i}}(w_1) \dots \varphi_{v_{w_i}^{l_i}}(w_{i-1}) v_{w_i}^{l_i} \varphi_{w_1 \dots w_{i-1} w_{i+1} \dots w_n}(v_{w_i}^{l_i}) \varphi_{v_{w_i}^{l_i}}(w_{i+1}) \dots \varphi_{v_{w_i}^{l_i}}(w_n)
    $$
    which is, by the same reason as before, equal to
    $$
    \varphi_{v_{w_i}^{l_i}}(w_1) \dots \varphi_{v_{w_i}^{l_i}}(w_{i-1}) \varphi_{v_{w_i}^{l_i}}(w_{i+1}) \dots \varphi_{v_{w_i}^{l_i}}(w_n).
    $$
    Notice that also in this case, as we do so, we only flip the signs of the other syllables and delete one floating syllable, hence it remains true that every cyclic permutation of the resulting word is reduced and that the second property of being cyclically reduced holds for all floating syllables before $\varphi_{v_{w_i}^{l_i}}(w_{i-1})$ (including $\varphi_{v_{w_i}^{l_i}}(w_{i-1})$). Hence, we can proceed like this until we reach the last syllable and obtain a cyclically reduced word $b$ that represents a cyclically reduced element.
    
    It now only remains to compute the length of the additional conjugator. For every floating syllable $w_i = v_{w_i}^{k_i}$ in $\tilde{b}$ (which might be every syllable in $\tilde{b}$) we conjugate $\tilde{b}$ by $v_{w_i}^{\lfloor k_i/2 \rfloor}$ to perform one cyclic permutation. Hence, we obtain 
    $$
    (v_{w_i}^{\lfloor k_i/2 \rfloor} \dots v_{w_j}^{\lfloor k_j/2 \rfloor}) \mo \tilde{b} (v_{w_i}^{\lfloor k_i/2 \rfloor} \dots v_{w_j}^{\lfloor k_j/2 \rfloor}) =_{T(\Gamma)} b
    $$
    for $w_i,\dots, w_j$ the floating syllables of $w$ such that the second property of being cyclically reduced does not hold. So, we obtain
    $$
    a =_{T(\Gamma)} \underbrace{(g_1 \dots g_p a_1 \dots a_s v_{w_i}^{\lfloor k_i/2 \rfloor} \dots v_{w_j}^{\lfloor k_j/2 \rfloor)})}_{=:g} b (g_1 \dots g_p a_1 \dots a_s v_{w_i}^{\lfloor k_i/2 \rfloor} \dots v_{w_j}^{\lfloor k_j/2 \rfloor}) \mo.
    $$
    We also see that 
    $$
    |b| = l(b) \leq l(\tilde{b}) \leq l(a) = |a| \quad \text{ and }
    $$ 
    $$
    |g| \leq l(g) = l(\tilde{g}) + l(v_{w_j}^{\lfloor k_j/2 \rfloor}) + \dots + l(v_{w_i}^{\lfloor k_i/2 \rfloor}) \leq l(\tilde{g}) + l(\tilde{b})/2 \leq l(a)/2 + l(a)/2 = l(a) = |a|.
    $$
    We write $|a|,|b|,|g|$ for the length of the elements represented by $a,b,g$. This finishes the proof.
\end{proof}

\subsection{The conjugator length function of T-RAAGs}

We now use the two reductions we did in the second subsection and the fact that the conjugator length function of RAAGs is already known to compute the conjugator length function of T-RAAGs. We start by constructing a conjugator of linear length in a very special case.

\begin{proposition}
\label{propboundonconjugatorinspecialcase}
    If two cyclically reduced words $w,v \in S^*$ that represent conjugate elements in $T(\Gamma)$ satisfy $w = v_1 ^{\epsilon_1} \dots v_n ^{\epsilon_n}$ for $v = v_1 \dots v_n$ and $\epsilon_1, \dots, \epsilon_n \in \{-1,1\}$, there exists an element $c \in T(\Gamma)$ satisfying $cvc \mo = w$ and a constant $C \in \mathbb{N}$ such that 
    $$|c| \leq l(w) + C = l(v) + C$$
    where $C \leq |V|$ and $C$ is independent of $l(w) =l(v)$.
\end{proposition}
\begin{proof}
    We know by Theorem \ref{thmconjugacycriterion} that there is an annular diagram $D$ over $\mathcal{Q}$ that contains a minimal number of triangles among all annular diagrams having the boundary label $(w,v)$ and a minimal number of squares among all diagrams containing a minimal number of triangles and having this boundary label. We also know by Theorem \ref{thmconjugacycriterion} that this diagram corresponds to a sequence of syllable shuffles, cyclic permutations and FCP $\varphi$-cyclic permutations that transform $v$ into $w$, and vice versa.
    
    We now study this diagram in more detail, as it will turn out that due to the special structure of $v$ and $w$, the diagram also has a special structure.
    
    First, it follows from Corollary \ref{corcircle-likedualcurvescanbeshuffledaround} and Lemma \ref{lemthereisatmostonecircle-likedualcurvepergenerator} that there is at most one circle-like dual curve per generator $s \in V$ and that we can assume that in the sequence of moves on words we first do all FCP $\varphi$-cyclic permutations and then the syllable shuffles and cyclic permutations. Let $D'$ be the subdiagram of $D$ consisting of all squares in $D$ that do not get crossed by some circle-like dual curve. Consequently, all dual curves in $D'$ are segment-like dual curves corresponding to one syllable of $v$ (and $w$). For better readability we assume that there were no FCP $\varphi$-cyclic permutations beforehand, so the outer boundary label of $D'$ is still $v = v_1 \dots v_n$. We now sort the dual curves by the number of times they cross the dual curve that corresponds to the first syllable in $v$ (which is, up to inversion, the same as the first syllable in $w$ by assumption). Let $\gamma$ be this dual curve. We also want to keep track of the 'direction' in which the other dual curves intersect $\gamma$. We say a dual curve crosses $\gamma$ in \emph{negative direction} if the syllable shuffle in the transformation of $v$ into $w$ that corresponds to the crossing of the two dual curves is of the form $v_1 v_i \to \varphi_{v_1}(v_i) \varphi_{v_i}(v_1)$. We say a dual curve crosses $\gamma$ in \emph{positive direction} if the syllable shuffle corresponding to the crossing of the two dual curves is of the form $v_i v_1 \to \varphi_{v_i}(v_1) \varphi_{v_1}(v_i)$. To shorten notation, we write $v_1$ and $v_i$ here, even though there might have been inversions due to the FCP $\varphi$-cyclic permutations or some earlier crossings of two segment-like dual curves.
    We define $DC_k$ to be the set of dual curves that cross $\gamma$ exactly $k$ times, where $k \in \mathbb{Z}$ and $k$ is negative if and only if the dual curves in $DC_k$ cross $\gamma$ exactly $k$ times in negative direction. We also set $\gamma \in DC_0$.
    \begin{claim}
        $DC_k$ is well-defined for all $k \in \mathbb{Z}$.
    \end{claim}
    To prove this, we have to show that a dual curve $\gamma'$ cannot cross $\gamma$ in both positive, and in negative direction. Assume this is the case. Index the crossings by the order they appear on $\gamma$ starting with the one that is nearest to $\partial_{\out}D'$ (without loss of generality labeled by $v$). Then there exist two consecutive crossings of different direction. But this means that $\gamma'$ intersects $\gamma$ twice such that the subdiagram bounded by the two segments contained in $\gamma$ and $\gamma'$ that connect the two crossings, is simply connected. This is a contradiction to Corollary \ref{corminimaldiagrams} as we could find a path in the $1$-skeleton of $D'$ along which we could cut the diagram to obtain a van Kampen diagram in which two dual curves intersect twice analogously to the proof of Proposition \ref{propcompleteclassificationofdualcurvesinsmalldiagramsoverq}. Hence, the claim follows. \\
    
    Now the key observation is the following:
    \begin{claim}
        A dual curve in $DC_k$ intersects any dual curve in $DC_l$ exactly $|k-l|$ times, for any $k,l \in \mathbb{Z}$.
    \end{claim}
    To prove this, consider the van Kampen diagram $D'_{vK}$ we obtain when we cut $D'$ along the shortest path in the $1$-skeleton of $D'$ that travels only in the squares that are crossed by $\gamma$, does not cross $\gamma$ and starts at the outer fixed vertex of $D'$. See also Figure \ref{fig:CLF construction} for a visualization. Let $\gamma_k$ and $\gamma_l$ be some dual curves in $DC_k$ and $DC_l$, respectively. 
    Without loss of generality we might assume, that the syllable that corresponds to $\gamma_l$ comes after the syllable corresponding to $\gamma_k$ in $v$. We call the union of the dual curves in $D_{vK}'$ that were $\gamma_k$ or $\gamma_l$ in $D'$ also $\gamma_k$ and $\gamma_l$, respectively.
    
    Now there are nine cases to consider, as $k$ and $l$ can both be either positive, zero, or negative.
    
    Let us first consider the case where both are zero. Then $\gamma_k$ and $\gamma_l$ both do not intersect $\gamma$, hence they also cannot intersect the boundary of $D_{vK}'$ along which we cut earlier. But if they intersect each other once, they also have to intersect a second time, as by assumption they both have to start and end at the same position on the inner and outer boundary. This contradicts Corollary \ref{corminimaldiagrams} again, so they cannot intersect, which is what we wanted to show.
    
    Now consider the case where exactly one of them is zero, say $k$, and $l > 0$. Then $\gamma_k$ splits $D_{vK}'$ into two connected components, so $\gamma_l$ cannot cross $\gamma_k$ first and then $\gamma$, as $\gamma_l$ had to intersect $\gamma_k$ twice, enclosing a simply connected subdiagram, which contradicts Corollary \ref{corminimaldiagrams} again. So $\gamma_l$ has to intersect $\gamma$ first. Then $\gamma_l$ cannot intersect $\gamma$ a second time, for the same reason. So $\gamma_l$ then has to intersect $\gamma_k$. Then the argument starts again, doing this precisely $l$ times, as $\gamma_l$ has to intersect $\gamma$ exactly $l$ times and $\gamma_l$ cannot intersect itself. Once $\gamma_l$ crossed $\gamma_k$ exactly $l$ times, $\gamma_l$ cannot cross $\gamma_k$ another time by Corollary \ref{corminimaldiagrams} and it also cannot cross $\gamma$ another time, as it already crossed it $l$ times. So as $\gamma_l$ cannot cross itself, it has to cross the inner boundary of $D_{vK}'$. This shows the claim in this case.
    
    Finally, let us consider the case $l > 0$ and $k < 0$. Then, as $DC_k$ is well-defined and $\gamma_k$ crosses $\gamma$ exactly $k$ times in one direction, $D_{vK}' \setminus \{ \gamma_k \}$ has $|k|+1$ connected components. Let us also index them from $1$ to $k+1$ accordingly to the indexing of the intersections of $\gamma$ with $\gamma_k$ and call the $i$-th connected component the $i$-th \emph{level}. Then the intersection of $\gamma_l$ with $\partial_{\out}D'$ lies in the second level. From there we iteratively choose a sequence of squares that $\gamma_l$ could cross. So in the beginning, $\gamma_l$ can either cross $\gamma_k$ to end up in the first level, or cross $\gamma_k$ to end up in the third level, or cross the boundary of $D_{vK}'$ to end up in the first level. After that it also holds that at each level $\gamma_l$ can either cross $\gamma_k$ and increase or decrease the level $\gamma_l$ is currently in by $1$ (as long as $\gamma_l$ is not in the first or last level) or it can cross the boundary of $D_{vK}'$ and decrease the level by $1$. But notice that $\gamma_l$ can never both cross $\gamma_k$ to reach a lower level and cross $\gamma_k$ to reach a higher level. If it would do both at some point, $\gamma_l$ would at some point cross $\gamma_k$ to reach a (without loss of generality) lower level, then only cross the boundary of $D_{vK}'$ and then cross $\gamma_k$ again to reach a higher level. But then the diagram enclosed by the segments contained in $\gamma_l$ and $\gamma_k$ that connect the two crossings, would bound a simply connected diagram. This would again contradict Corollary \ref{corminimaldiagrams}. So as $\gamma_l$ can only go down the levels by crossing the boundary of $D_{vK}'$ it has to cross $\gamma_k$ such that it reaches a higher level, every time it crosses $\gamma_k$. This is because $\gamma_l$ has to intersect $\partial_{\inn}D'$ at some point. So we can deduce that the number of times $\gamma_l$ crosses $\gamma_k$ minus the number of times $\gamma_l$ crosses the boundary of $D_{vK}'$ (which is equal to $l$) has to be equal to the levels that $\gamma_l$ has to cross (which is $|k|+1-1 = |k|$, as $\gamma_l$ starts at the second level.). So we have that the number of times $\gamma_l$ crosses $\gamma_k$ is equal to $l + |k|$ which is the same as $|k - l|$ as $k < 0$ and $l > 0$ by assumption.
    
    Now, the other cases where $k$ or $l$ are zero follow analogously to the second case, and the cases where they both are non-zero also follow by an argument very similar to the third case.
    \begin{figure}[htbp]
        \centering
        \input{X_pictures/X39_CLF_construction}
        \caption{The dual curve $\gamma$, a dual curve $\gamma_{-1} \in DC_{-1}$ and $\gamma_2 \in DC_2$, contained in $D'_{vK}$ in two different ways. Note that the number of crossings of $\gamma_{-1}$ and $\gamma_2$ is $|2-(-1)| = 3$ in both cases.}
        \label{fig:CLF construction}
    \end{figure}
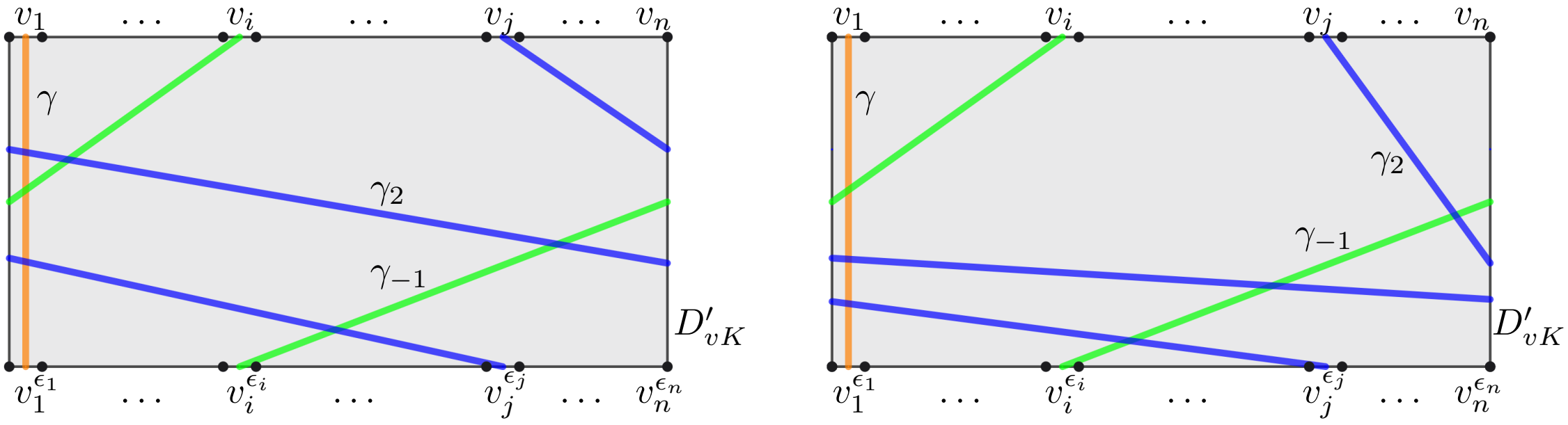
    
    Note that the claim implies that if two dual curves are in $DC_k$ and $DC_l$ for $k \neq l$, then there has to be an edge between the corresponding generators in $\Gamma$. 
    Let $k_i$ for $i = 1,...,n$ be the number of times, the dual curve corresponding to $v_i$ crosses $\gamma$. Then it follows from the claim, that the inner boundary label of $D'$ reads
    $$
    \varphi_{v_2^{|k_1 - k_2|} \dots v_n^{|k_1 - k_n|}}(v_1^{}) \dots 
    \varphi_{v_1^{|k_n - k_1|} \dots v_{n-1}^{|k_{n} - k_{n-1}|}}(v_n) = v_1^{\epsilon_1} \dots v_n^{\epsilon_n}
    $$
    so a syllable $v_i$ shuffles past a syllable $v_j$ exactly $|k_i - k_j|$ times.
    Now let 
    $$
    DC_{even} = \bigcup_{\text{k even}} DC_k, \quad DC_+ = \bigcup_{\text{k odd and k > 0}} DC_k \quad \text{and} \quad DC_- = \bigcup_{\text{k odd and k < 0}} DC_k.
    $$
    We might speak of a 'syllable in $DC_-$' for example and mean a syllable that corresponds to a dual curve that is in $DC_-$. Now consider the following sequence of syllable shuffles and cyclic permutations of $v$. 
    \begin{enumerate}[label=(\roman*), font=\normalfont]
        \item Shuffle all syllables in $DC_-$ to the beginning of $v$, without shuffling past each other.
        \item Cyclically permute all these syllables to the end of $v$.
        \item Shuffle all of these syllables back to the places where they have been before.
        \item Shuffle all syllables in $DC_+$ to the end of $v$, without shuffling past each other.
        \item Cyclically permute all these syllables to the beginning of $v$.
        \item Shuffle all of these syllables back to the places where they have been before.
    \end{enumerate}
    This is possible because while we are doing this, we only shuffle syllables past each other that are in different sets $DC_k$ and $DC_l$.

    Now it remains to count how many times which syllables shuffle past each other. In the first three steps, every syllable in $DC_-$ shuffles past every other syllable that is not in $DC_-$ exactly once. Analogously, in the last three steps, every syllable in $DC_+$ shuffles past every other syllable that is not in $DC_+$ exactly once. Hence, syllables in $DC_-$ shuffle past syllables in $DC_{even}$ one time, syllables in $DC_-$ shuffle past syllables in $DC_+$ two times, syllables in $DC_+$ shuffle past syllables in $DC_{even}$ one time, and syllables that are in the same set do not shuffle past each other.
    
    Now remember that in the sequence of syllable shuffles and cyclic permutations corresponding to $D'$, a syllable $v_i$ shuffles past a syllable $v_j$ exactly $|k_i - k_j|$ times. So if $k_i$ is negative and odd and $k_j$ is even, they shuffle past each other an odd number of times; if $k_i$ is negative and odd and $k_j$ is positive and odd, they shuffle past each other an even number of times; if $k_i$ is positive and odd and $k_j$ is even, they shuffle past each other an odd number of times and if $k_i = k_j$ they shuffle past each other $0$ times.
    
    This observation, together with the analogous observation we made in the preceding paragraph and Remark \ref{rempropertiesofphi} (ii) show that the word we obtain by performing (i)--(vi) is precisely $v_1^{\epsilon_1} \dots v_n^{\epsilon_n}$. So to transform $v = v_1 \dots v_n$ into $w = v_1^{\epsilon_1} \dots v_n^{\epsilon_n}$, we might as well perform the moves described in (i)--(vi). But for these moves, we know the length of the conjugator. We cyclically permute twice and in the first time we cyclically permute different syllables than in the second time. Hence, the length of a conjugator to perform these moves is at most of word length $l(w) = l(v)$. Thus, in total, we need a conjugator of length at most $|V| + l(w)$, where $|V|$ is an upper bound on the length of the conjugator we need to perform the FCP $\varphi$-cyclic permutations in the beginning.
\end{proof}

For right-angled Artin groups the conjugator length function has already been computed:

\begin{theorem}[{\cite[Corollary 6.5]{genevois2019geometryvankampendiagrams}}]
    \label{thmCLFforRAAGs}
    Let $\Gamma = (V,E)$ be a finite simple graph and $A(\Gamma)$ the corresponding right-angled Artin group. Then
    $$\CLF_{A(\Gamma)}(n) \leq (|V|+1)n$$
    for every $n \in \mathbb{N}$. Furthermore, for two cyclically reduced conjugate elements $a,b \in A(\Gamma)$, there exists a conjugator $c \in A(\Gamma)$ that satisfies $|c| \leq (|V|/2)(|a| + |b|)$ such that a word representing $c$ is given by performing at most $|V|$ cyclic permutations on a word representing $a$ (and some syllable shuffles) to obtain a word representing $b$. 
\end{theorem}

Finally, we can put together all the results we proved in the preceding sections to find a conjugator of linear length for two arbitrary conjugate elements in the T-RAAG $T(\Gamma)$.

\begin{theorem}[Length of a shortest conjugator]
    \label{thmshortestconjugatorintraags}
    If two elements $a,b \in T(\Gamma)$ are conjugate, there exists an element $c \in T(\Gamma)$ satisfying $cac \mo = b$ such that 
    $$|c| \leq (3/2 + |V|/2) (|a| + |b|) + |V|.$$
\end{theorem}
\begin{proof}
     Let $a,b \in T(\Gamma)$ be two conjugate elements. According to Proposition \ref{proplengthofconjugatortocyclredelt}, there exist $a',b',g,h \in T(\Gamma)$ such that $a'$ and $b'$ are cyclically reduced, such that 
     $$
     a = ga'g \mo \; \text{ and } \; b = hb'h\mo,
     \quad
     \text{ and such that }
     \quad
     |a'| \leq |a|, \; |g| \leq |a|, \; |b'| \leq |b| \; \text{ and } \; |h| \leq |b|.
     $$
     We also write $a'$ and $b'$ for two cyclically reduced words representing the elements $a'$ and $b'$. Then by Theorem \ref{thmconjugacycriterion} we know that $a'$ and $b'$ differ by a sequence of syllable shuffles, cyclic permutations and FCP $\varphi$-cyclic permutations.
     Now, we ignore the signs of the exponents of all the syllables (e.g. set them all to plus). Note that this does not change that the words are cyclically reduced. So we can consider the two resulting words $\Bar{a}'$ and $\Bar{b}'$ as words in the underlying RAAG $A(\Bar{\Gamma})$ and deduce that they differ by a sequence of syllable shuffles and cyclic permutations. Here, a syllable shuffle, of course, cannot invert any syllable. So in particular $\Bar{a}'$ and $\Bar{b}'$ are conjugate in the RAAG (for example, by Theorem \ref{thmconjugacycriterion}). So by Theorem \ref{thmCLFforRAAGs} there exists an element $\Bar{c}_1 \in A(\Bar{\Gamma})$ such that 
     $$
     \Bar{c}_1\Bar{a}'\Bar{c}_1\mo = \Bar{b}' \quad \text{ and } \quad |\Bar{c}_1| \leq (|V|/2)(|\Bar{a}'| + |\Bar{b}'|),
     $$
     where $\Bar{c}_1$ is given by performing at most $|V|$ cyclic permutations (and some syllable shuffles).
     Of course, we can also perform these (syllable shuffles and) cyclic permutations on the word $a'$, say by a conjugator $c_1$ (here the syllable shuffles might invert some syllables again) that also satisfies $|c_1| \leq (|V|/2)(|a'|+|b'|)$. The latter follows from the fact that $l(a') = l(b') = l(\Bar{b}') = l(\Bar{a}')$ and that we still perform at most $|V|$ cyclic permutations. We might not obtain $b'$, but a word $a''$ where the syllables are in the same order as in $b'$ but the exponents of the syllables might not be the same as in $b'$.
     However, as we know that $a'' \sim a' \sim b'$ as elements, we can deduce by Proposition \ref{propboundonconjugatorinspecialcase} that there exists a $c_2 \in T(\Gamma)$ such that
     $$
     c_2 a'' c_2 \mo = b' \quad \text{and} \quad |c_2| \leq l(a'') + |V|.
     $$
     Now let us summarize what we have seen so far. If we set $c = h c_2 c_1 g \mo$, we obtain
     \begin{equation*}
        \begin{split}
            c a c\mo &= (h c_2 c_1 g \mo) a (h c_2 c_1 g \mo)\mo  
            = h c_2 c_1 g \mo a g c_1 \mo c_2 \mo h \mo
            = h c_2 c_1 a' c_1 \mo c_2 \mo h \mo 
            = h c_2 a'' c_2 \mo h \mo \\
            &= h b' h \mo
            = b
        \end{split}
     \end{equation*}
     Where these equations denote equality of group elements. We also have
     \begin{equation*}
        \begin{split}
            |c| &= |h c_2 c_1 g \mo| \leq |h| + |c_2| + |c_1| + |g \mo| \\ 
            &\leq |b| + (|a''| + |V|) + (|V|/2)(|\Bar{a}'| + |\Bar{b}'|) + |a| \\
            &= |b| + |a'| + |V| + (|V|/2)(|a'| + |b'|) + |a| \\
            &= |b| + |a'|/2 + |b'|/2 + |V| + (|V|/2)(|a'| + |b'|) + |a| \\
            &\leq |b| + |a|/2 + |b|/2 + |V| + (|V|/2)(|a| + |b|) + |a| \\
            & = (3/2 + |V|/2) (|a| + |b|) + |V|,
        \end{split}
     \end{equation*}
     where we write $|a'|,|b'|,|a''|,|b''|$ for the length of the elements represented by $a',b',a'',b''$.
     Here we used the inequalities we deduced above and $|a''| = |a'| = |\Bar{a}'| = |\Bar{b}'| = |b'|$ which also follows from the above argument. This finishes the proof.
\end{proof}

\begin{corollary}
    The conjugator length function of T-RAAGs is at most linear. More precisely,
    $$\CLF_{T(\Gamma),V}(n) \leq (3/2 + |V|/2) n + |V|$$
    for every $n \in \mathbb{N}$. 
\end{corollary}
\begin{proof}
    This follows immediately from Theorem \ref{thmshortestconjugatorintraags}.
\end{proof}

\begin{remark}
    It is not hard to see that T-RAAGs generally do not have a conjugator length function that is less than linear. Consider, for example, for a given $n \in \mathbb{N}$ the words $a^{\lfloor n/2 \rfloor} b^{\lfloor n/2 \rfloor}$ and $b^{\lfloor n/2 \rfloor} a^{\lfloor n/2 \rfloor}$ in the free group on two generators $a$ and $b$. Here, the shortest conjugator is of length $\lfloor n/2 \rfloor$, hence linear in $n$. On the other hand, in free abelian groups, the shortest conjugator always has length $0$.
\end{remark}

%% file: X_pictures/X37_shuffling_FCP_cp_1.tex
\begin{overpic}[width=0.45\textwidth]{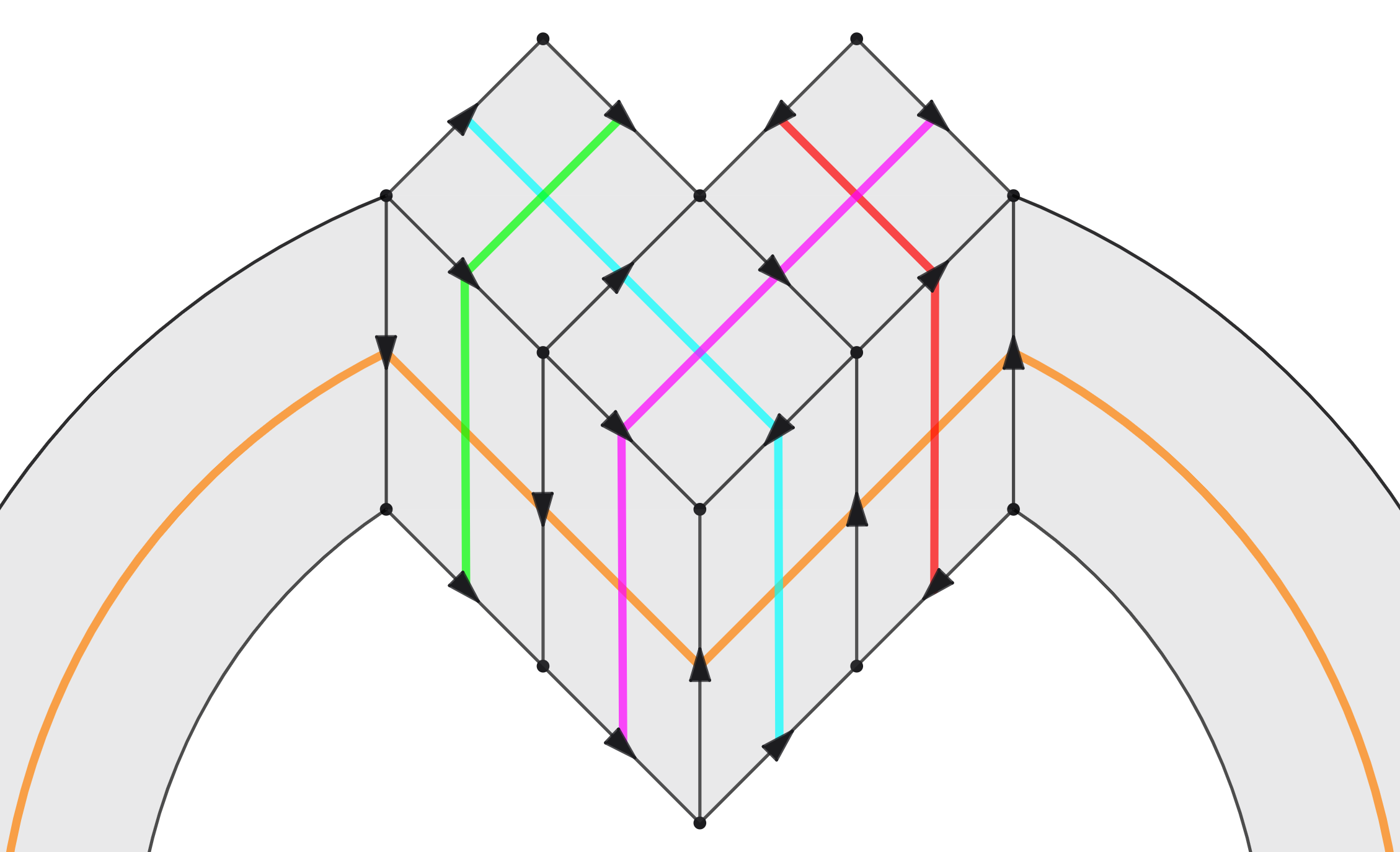}

        \put(102.3, 29){$\longleftrightarrow$}
        
\end{overpic}

%% file: X_pictures/X39_CLF_construction.tex
\begin{overpic}[width=0.9\textwidth]{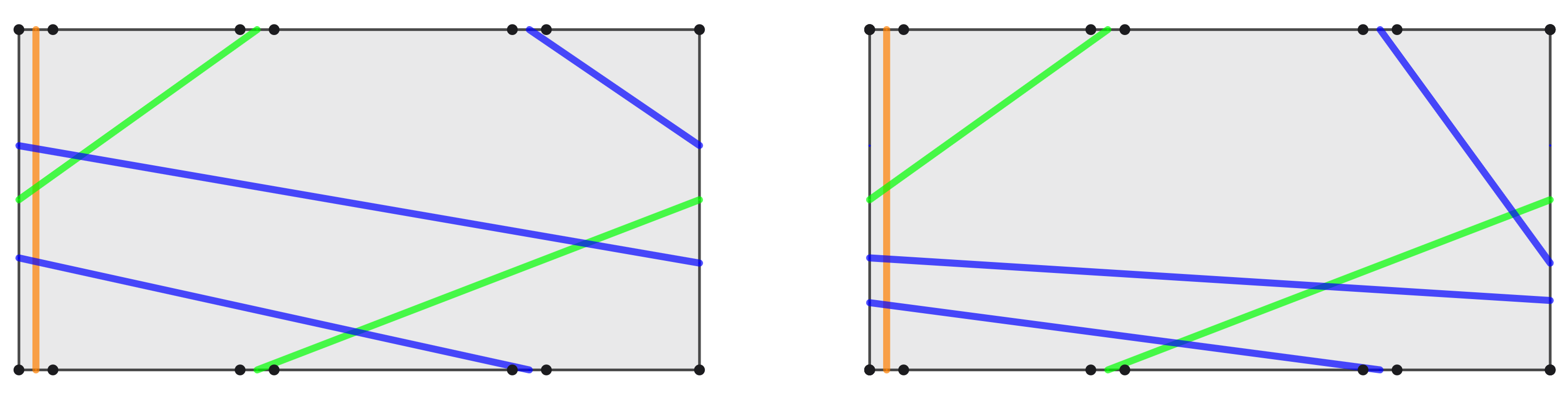}

        \put(3, 19){\small $\gamma$}
        \put(25, 7.5){\small $\gamma_{-1}$}
        \put(25, 13){\small $\gamma_2$}

        \put(57, 19){\small $\gamma$}
        \put(86, 10){\small $\gamma_{-1}$}
        \put(91, 15){\small $\gamma_2$}

        \put(45, 4){\small $D'_{vK}$}
        \put(99, 4){\small $D'_{vK}$}

        \put(1.5, 24.5){\small $v_1$}
        \put(8.5, 24.5){\small $\dots$}
        \put(15.5, 24.5){\small $v_i$}
        \put(23.5, 24.5){\small $\dots$}
        \put(32.5, 24.5){\small $v_j$}
        \put(37.5, 24.5){\small $\dots$}
        \put(42.5, 24.5){\small $v_n$}

        \put(55.5, 24.5){\small $v_1$}
        \put(62.5, 24.5){\small $\dots$}
        \put(69.5, 24.5){\small $v_i$}
        \put(77.5, 24.5){\small $\dots$}
        \put(86.5, 24.5){\small $v_j$}
        \put(91.5, 24.5){\small $\dots$}
        \put(96.5, 24.5){\small $v_n$}
        
        \put(1.5, -0.5){\small $v_1^{\epsilon_1}$}
        \put(8.5, -0.5){\small $\dots$}
        \put(15.5, -0.5){\small $v_i^{\epsilon_i}$}
        \put(22.5, -0.5){\small $\dots$}
        \put(32.5, -0.5){\small $v_j^{\epsilon_j}$}
        \put(37.5, -0.5){\small $\dots$}
        \put(42.5, -0.5){\small $v_n^{\epsilon_n}$}

        \put(55.5, -0.5){\small $v_1^{\epsilon_1}$}
        \put(62.5, -0.5){\small $\dots$}
        \put(69.5, -0.5){\small $v_i^{\epsilon_i}$}
        \put(77.5, -0.5){\small $\dots$}
        \put(86.5, -0.5){\small $v_j^{\epsilon_j}$}
        \put(91.5, -0.5){\small $\dots$}
        \put(96.5, -0.5){\small $v_n^{\epsilon_n}$}
        
\end{overpic}